\documentclass[final,onefignum,onetabnum]{siamart251216}

\usepackage{amsmath,amsfonts,amssymb}
\usepackage{subeqnarray} 
\usepackage{graphicx,pict2e}
\usepackage[caption=false]{subfig}
\usepackage{multirow,relsize,makecell,diagbox}
\usepackage{booktabs,array}
\ifpdf
\DeclareGraphicsExtensions{.eps,.pdf,.png,.jpg}
\else
\DeclareGraphicsExtensions{.eps}
\fi
\usepackage[shortlabels]{enumitem}

\numberwithin{theorem}{section}
\newsiamremark{remark}{Remark}
\newsiamremark{example}{Example}
\newsiamremark{assumption}{Assumption}
\crefname{remark}{Remark}{Remarks}
\crefname{appendix}{Appendix}{Appendices}
\Crefname{appendix}{Appendix}{Appendices}
\crefname{example}{Example}{Examples}
\Crefname{example}{Example}{Examples}
\crefname{assumption}{Assumption}{Assumptions}

\usepackage{color,etoolbox}

\headers{Discrete kernels in elasticity and Stokes flow}{Young-Ju Lee and Jongho Park}

\title{Discrete Kernels in Mixed Finite Elements\\ for Elasticity and Stokes Flow:\\ Stability, Locking, and Multigrid Convergence\thanks{Submitted to arXiv.
\funding{Young-Ju Lee's work was supported by NSF-DMS 2208499.
Jongho Park's work was supported by the University Development Fund from The Chinese University of Hong Kong, Shenzhen (UDF01004630).}
}}

\author{
Young-Ju Lee\thanks{Department of Mathematics, Texas State University, San Marcos, TX 78666, USA (\email{yjlee@txstate.edu}).}
\and
Jongho Park\thanks{School of Science and Engineering, The Chinese University of Hong Kong, Shenzhen, Guangdong 518172, China (\email{jonghopark@cuhk.edu.cn}).}
}

\ifpdf
\hypersetup{
  pdftitle={Discrete Kernels in Mixed Finite Elements for Elasticity and Stokes Flow: Stability, Locking, and Multigrid Convergence},
  pdfauthor={Young-Ju Lee and Jongho Park}
}
\fi

\begin{document}

\maketitle
\begin{abstract}
We investigate how finite element discretizations inherit the stability properties associated with continuous kernels, and how this affects mixed stability, locking, and multigrid convergence.
In particular, we compare the lowest-order Brezzi--Douglas--Marini and Raviart--Thomas spaces, the Raviart--Thomas space of order one, and PEERS for weakly symmetric elasticity and pseudostress Stokes on triangles and tetrahedra.
We provide a unified view of how the kernels of the discrete operators affect mixed stability and locking-free approximation.
We also construct a finite element that retains the piecewise constant displacement and rotation spaces and adds only the facet moments needed to represent continuous piecewise linear multiples of the identity.
To investigate their effect on multigrid convergence, we derive a common stress problem for the two mixed formulations by constructing block preconditioners based on divergence augmentation.
Using a framework of subspace correction methods for sums of singular operators, we show how the approximation of the continuous deviatoric kernel by its discrete counterpart affects the effectiveness of the multigrid smoother and hence the robustness of multigrid convergence.
On quasi-uniform meshes, the new element is stable and locking free, and its multigrid method converges uniformly in the mesh size, the number of levels, and the parameter in the stress problem.
This work thus establishes a fundamental connection between the design of mixed finite element discretizations and that of their iterative solvers through the properties of discrete kernels.
\end{abstract}



\section{Introduction}
\label{Sec:Introduction}

We investigate how finite element discretizations inherit the stability properties associated with continuous kernels, and how this affects mixed stability, locking, and multigrid convergence.
As model problems, we consider weakly symmetric linear elasticity~\cite{ABD:1984,AFW:2007} and the pseudostress Stokes problem~\cite{CLW:2004,CW:2007}.
We examine the role of discrete kernels by comparing the lowest-order Brezzi--Douglas--Marini~\cite{BDM:1985} and Raviart--Thomas~\cite{RT:1977} discretizations with the Raviart--Thomas space of order one~\cite{Lee:2016} and PEERS~\cite{ABD:1984,BBF:2013} on triangles and tetrahedra.
This comparison leads us to construct a new element by enriching only the normal component of the traction on each facet.
\Cref{Tab:KernelCriteria} summarizes the role of the kernels in the comparison.

\begin{table}
\caption{Kernel properties used in the analysis of stability, locking, and multigrid convergence.
Here $\Sigma_h$ denotes the discrete stress space, and $\operatorname{skw}_h$ is the $L^2(\Omega)$-projection of the skew part onto the discrete rotation space.}
\label{Tab:KernelCriteria}
\centering
\small
\begin{tabular}{@{}>{\raggedright\arraybackslash}p{0.22\linewidth}>{\raggedright\arraybackslash}p{0.40\linewidth}>{\raggedright\arraybackslash}p{0.30\linewidth}@{}}
\toprule
Property & Relevant kernel condition & Intuition \\
\midrule
Pseudostress stability &
Stable surjectivity of $\operatorname{div}$ on $\Sigma_h/\mathcal N(\operatorname{div})$. &
Can every divergence datum be represented stably? \\
Weakly symmetric elasticity stability &
Stable surjectivity of $\operatorname{skw}_h$ on $\mathcal N(\operatorname{div})$. &
Can every rotation be represented without changing divergence? \\
Locking-free approximation &
Uniform coercivity of $\operatorname{dev}$ on $\mathcal N(\operatorname{div})$. &
Does divergence control the compliance near-kernel? \\
Uniform multigrid convergence &
Stable patch decompositions of $\mathcal N(\operatorname{dev})$, $\mathcal N(\operatorname{div})$, and their complement. &
Can kernel and near-kernel components be decomposed locally without losing their small energy? \\
\bottomrule
\end{tabular}
\end{table}

The stability and locking-free approximation mechanisms considered here are largely established in the mixed finite element literature.
The relation between mixed stability and compatible differential operators underlies the construction of mixed finite elements~\cite{AFW:2006,BBF:2013}.
For weakly symmetric elasticity, the choice of stress and multiplier spaces determines whether divergence-free stresses can represent all discrete rotations~\cite{ABD:1984,AFW:2007,CGG:2010,Lee:2016}.
Uniform approximation in the nearly incompressible limit also requires control of the compliance form~\cite{AFW:2007,LS:2024}.
Stable pseudostress approximations of the Stokes problem are developed in~\cite{CLW:2004,CW:2007}.
For primal planar elasticity, the analysis in~\cite{AP:2022} relates locking to the discrete inf--sup constant and mesh topology and distinguishes displacement energy errors from stress errors.

On the other hand, efficient numerical methods for these finite element discretizations have also received considerable attention.
Block preconditioners for weakly symmetric elasticity are studied in~\cite{BLMW:2017,KS:2004}; the general operator preconditioning approach is developed in~\cite{MW:2011}.
Multilevel decompositions have been constructed in $H(\operatorname{div})$ and $H(\operatorname{curl})$~\cite{AFW:2000,HX:2007}, in plane elasticity~\cite{LWC:2009}, and in nearly semicoercive flow formulations~\cite{PH:2026}.
Uniform multigrid estimates for appropriate W-cycles and variable V-cycles in primal variables were proved in~\cite{Schoeberl:1999}, while additive Schwarz estimates uniform in the mesh size, polynomial degree, and incompressibility parameter were obtained for high order planar elasticity under the mesh assumptions of~\cite{AP:2024}.
Multigrid methods for the weakly symmetric elasticity saddle point system are studied numerically in the incompressible limit in~\cite{RK:2021}.
For the planar pseudostress problem, the multigrid estimates in~\cite{CW:2007} are independent of the mesh size and number of levels for both lowest-order families, but deteriorate as the coefficient $\gamma$ of the divergence term tends to zero.
The distinction between mixed stability and stable local decompositions also appears in~\cite{FMS:2024}, where the conjectured degrees for inf--sup stability and for a stable local decomposition of the divergence kernel on three-dimensional Freudenthal meshes differ.

In the first part of this paper, we compare these discretizations to provide a unified view of how their discrete kernels affect mixed stability and locking-free approximation.
Both lowest-order stress spaces can represent every discrete divergence datum with a uniformly bounded stress, giving stable pseudostress approximations.
For weakly symmetric elasticity, the Brezzi--Douglas--Marini divergence kernel can also represent every piecewise constant rotation, whereas the lowest-order Raviart--Thomas divergence kernel can fail to do so.
We illustrate this failure on four triangles and four tetrahedra; the planar example is related to the singular-vertex obstruction in~\cite{SV:1985}.
We then discuss two nonexclusive ways to recover stability: enriching the stress space and changing the rotation space, which changes the discrete skew operator.
The Raviart--Thomas space of order one~\cite{Lee:2016} and PEERS~\cite{ABD:1984,BBF:2013} illustrate these choices.
For the resulting stable triples, conformity transfers the continuous estimate controlling stresses in the divergence kernel by their deviatoric parts and yields locking-free approximation.
In particular, PEERS remains locking free despite having a trivial discrete deviatoric kernel.

We then ask whether one can recover stability and retain the discrete deviatoric kernel of the Brezzi--Douglas--Marini space without changing either multiplier space.
We show that it suffices to add one stress unknown per edge in two dimensions and two per face in three dimensions to the lowest-order Raviart--Thomas space.
The resulting traction space is the smallest one on each facet that contains both the constant tractions and the tractions of continuous piecewise linear multiples of the identity.
We prove the stability of this element on shape regular, quasi-uniform meshes by the same argument in both dimensions.

Furthermore, in the second part, we connect the design of finite element discretizations with that of their iterative solvers by studying multigrid methods for the model problems.
These two questions are often considered separately, but the discrete kernels provide a common basis for their analysis.
We first construct block preconditioners based on divergence augmentation and derive a common parameter-dependent stress problem involving the deviatoric and divergence operators.
The block preconditioners require this stress solver for $\gamma\ge1$, and we study its multigrid convergence for every $\gamma>0$.
As an analytical tool, we use a framework of subspace correction methods~\cite{Xu:1992,XZ:2002} for sums of singular operators, building on~\cite{LP:2025,LWXZ:2007,WZ:2014}.
We show how the discrete deviatoric kernel affects the effectiveness of the vertex patch Gauss--Seidel smoother.
For the Brezzi--Douglas--Marini, order-one Raviart--Thomas, and facet-enriched discretizations, stable local decompositions of the discrete kernels and a common decomposition of their complement for the two seminorms yield multigrid convergence uniform in $\gamma$, the mesh size, and the number of levels.
For the lowest-order Raviart--Thomas and PEERS discretizations, the same choice of smoother can lead to a loss of uniform convergence in a joint mesh and parameter limit; for PEERS, we use a specified intergrid transfer and Galerkin coarse operators.
In particular, the PEERS element illustrates that a locking-free discretization may require a different choice of smoother for robust multigrid convergence.
The design of multigrid smoothers should therefore take into account the discrete kernels of the finite element spaces.
The analysis also gives a rigorous explanation of the contrasting behavior reported in~\cite{CW:2007}.

The rest of this paper is organized as follows.
\Cref{Sec:Models} introduces the mixed formulations and their lowest-order discrete kernels.
\Cref{Sec:Stability} examines inf--sup stability, and \cref{Sec:EnrichmentLocking} discusses three modifications of the Raviart--Thomas discretization and their locking-free error estimates.
\Cref{Sec:CommonStress} derives the common stress problem, and \cref{Sec:SubspaceCorrection} gives the subspace correction estimates used in its multigrid analysis.
\Cref{Sec:BDM} proves uniform convergence for the Brezzi--Douglas--Marini, order-one Raviart--Thomas, and facet-enriched methods, while \cref{Sec:RT} explains the loss of uniform convergence for the lowest-order Raviart--Thomas and PEERS methods.
\Cref{Sec:Conclusion} concludes the paper.

\subsection{Notation}
\label{Subsec:Notation}

Throughout the paper, $|\cdot|$ denotes the Lebesgue measure of a set, as in $|\Omega|$.

We denote by $\mathbb R^{d\times d}$ the space of real $d\times d$ matrices with the Frobenius inner product $\mathsf A:\mathsf B=\operatorname{tr}(\mathsf A^{\mathsf T}\mathsf B)$, where $\operatorname{tr}$ is the trace and the superscript $\mathsf T$ denotes the transpose.
We write $\mathsf I$ for the identity matrix and $\mathbb R_{\mathrm{skw}}^{d\times d}=\{\mathsf M\in\mathbb R^{d\times d}:\mathsf M^{\mathsf T}=-\mathsf M\}$ for the subspace of skew-symmetric matrices.
For a matrix field $\tau$, its deviatoric and skew-symmetric parts are
\begin{equation}
\label{eq:dev-skw}
    \operatorname{dev}\tau=\tau-\frac1d(\operatorname{tr}\tau)\mathsf I,
    \quad
    \operatorname{skw}\tau=\frac12(\tau-\tau^{\mathsf T}).
\end{equation}

Following~\cite{AFW:2007}, we write the range space of vector- and matrix-valued functions after a semicolon, as in $L^2(\Omega;\mathbb R^d)$.
The spaces $H^m(\Omega)$ are the usual Sobolev spaces with norm $\|\cdot\|_{H^m(\Omega)}$ and seminorm $|\cdot|_{H^m(\Omega)}$, and $\mathbb P_k(T;X)$ denotes the polynomials of degree at most $k$ on a simplex $T$ with values in $X$; we omit $X$ when $X=\mathbb R$.
The inner product $(\cdot,\cdot)_{L^2(\Omega)}$ uses the Frobenius product pointwise for matrix fields, and $\mathsf n$ denotes the outward unit normal.
The divergence of a matrix field is the vector field of the divergences of its rows.
For $d=2$, we define $\operatorname{curl}z=(\partial_2z,-\partial_1z)$ for a scalar function $z$, and the curl of a vector field $z$ is the matrix field whose $i$th row is $\operatorname{curl}z_i$.
For $d=3$, the curl of a matrix field is taken row-wise.
The gradient $\nabla v$ of a vector field $v$ is the matrix field whose $i$th row is $\nabla v_i$, so that $\operatorname{tr}\nabla v=\operatorname{div}v$.
Accordingly,
\begin{equation*}
H(\operatorname{div},\Omega;\mathbb R^{d\times d})
    =\left\{ \tau\in L^2(\Omega;\mathbb R^{d\times d}):\operatorname{div}\tau\in L^2(\Omega;\mathbb R^d) \right \},
\end{equation*}
with $\|\tau\|_{H(\operatorname{div},\Omega)}^2=\|\tau\|_{L^2(\Omega)}^2+\|\operatorname{div}\tau\|_{L^2(\Omega)}^2$, and $H(\operatorname{curl},\Omega;\mathbb R^{3\times3})$ is defined in the same way with the row-wise curl.
For a linear operator $L$, $\mathcal N(L)$ denotes its kernel in the space on which $L$ acts; this space is specified in each context.

We abbreviate symmetric positive definite and symmetric positive semidefinite by SPD and semi-SPD, respectively.
The superscript $t$ denotes the adjoint with respect to the underlying inner products, which are the $L^2(\Omega)$-inner products on the finite element spaces.
For a semi-SPD operator $A$, we write $|v|_A^2=(Av,v)$, where $(\cdot,\cdot)$ is the underlying inner product.
When $A$ is SPD, we also use $(v,w)_A=(Av,w)$ and $\|v\|_A^2=(Av,v)$; the same subscript denotes the induced operator norm.

For nonnegative quantities $X$ and $Y$, we write $X\lesssim Y$ or $Y\gtrsim X$ if $X\le CY$ for a constant $C>0$, and $X\eqsim Y$ if both hold.
The parameters on which $C$ may depend are specified in each section or result.
For quotients, we adopt the conventions $0/0=0$ under a supremum and $0/0=+\infty$ under an infimum; when an infimum over decompositions is nested inside a supremum, the convention of the outer supremum applies.

For an ordered family $v_1,\ldots,v_J$ in a vector space, we define the ordered tails by
\begin{equation}
\label{eq:abstract-ordered-tails}
    v_i^{\succeq}=\sum_{j=i}^Jv_j,\quad i=1,\ldots,J.
\end{equation}

\section{Mixed formulations, discretizations, and kernels}
\label{Sec:Models}

In this section, we introduce the two model problems, the stress formulation of linear elasticity with weakly imposed symmetry~\cite{ABD:1984,AFW:2007} and the pseudostress formulation of the Stokes problem~\cite{CLW:2004,CW:2007}.
Both problems seek a stress in the same matrix-valued $H(\operatorname{div})$ space, so their discretizations can share the same stress spaces.
We use the lowest-order Brezzi--Douglas--Marini~\cite{BDM:1985} and Raviart--Thomas~\cite{RT:1977} spaces~(see also~\cite{BBF:2013}) as the building blocks for both problems.

\subsection{Continuous problems}
\label{Subsec:ContinuousProblems}

We first state the two problems in mixed form and then describe the kernels of the operators acting on the stress.

\subsubsection{Mixed formulations}
\label{Subsec:MixedFormulations}

Let $\Omega\subset\mathbb R^d$, $d\in\{2,3\}$, be a bounded convex polygonal ($d=2$) or polyhedral ($d=3$) domain.
For a matrix field $\tau\colon\Omega\to\mathbb R^{d\times d}$, we define the compliance operator by
\begin{equation}
\label{eq:elasticity-compliance}
    \mathcal A_{\lambda,\mu}\tau
    =\frac{1}{2\mu}\operatorname{dev}\tau
       +\frac{1}{d(2\mu+d\lambda)}(\operatorname{tr}\tau)\mathsf I,
\end{equation}
where $\mu>0$ and $\lambda\ge0$ are the Lam\'e coefficients.
As $\lambda\to\infty$ with $\mu$ fixed, the compliance tends to the singular operator
\begin{equation}
\label{eq:limiting-compliance}
    \mathcal A_{\infty,\mu}=\frac{1}{2\mu}\operatorname{dev},
\end{equation}
which we use for incompressible elasticity, $\lambda=\infty$.
The operators $\mathcal A_{\lambda,\mu}$, $\operatorname{dev}$, and $\operatorname{skw}$ act pointwise on matrix fields.
For simplicity, we impose homogeneous displacement boundary conditions on all of $\partial\Omega$ in both problems, as in~\cite{AFW:2007}.

The elasticity problem is formulated as follows. For a given load $f\in L^2(\Omega;\mathbb R^d)$, the strong formulation of linear elasticity with weakly imposed symmetry~\cite{AFW:2007,LS:2024} reads
\begin{subequations}
\label{eq:elasticity}
\begin{alignat}{2}
    \mathcal A_{\lambda,\mu}\sigma+r-\nabla u&=0 &&\quad \text{in }\Omega,\label{eq:elasticity-constitutive}\\
    \operatorname{div}\sigma&=f &&\quad \text{in }\Omega,\label{eq:elasticity-equilibrium}\\
    \operatorname{skw}\sigma&=0 &&\quad \text{in }\Omega,\label{eq:elasticity-symmetry}\\
    u&=0 &&\quad \text{on }\partial\Omega.\label{eq:elasticity-boundary}
\end{alignat}
\end{subequations}
Here $\sigma$, $u$, and $r$ denote the stress, displacement, and infinitesimal rotation, respectively.
Equation~\eqref{eq:elasticity-constitutive} is the constitutive relation; by~\eqref{eq:elasticity-symmetry}, its skew-symmetric part gives $r=\operatorname{skw}\nabla u$.
Equations~\eqref{eq:elasticity-equilibrium} and~\eqref{eq:elasticity-symmetry} express force equilibrium and angular momentum balance, respectively.

The pseudostress Stokes problem is formulated as follows. With viscosity normalized to one, the pseudostress is $\sigma=\nabla u-p\mathsf I$, where $u$ and $p$ denote the velocity and pressure, respectively~\cite{CLW:2004}.
For a given $f\in L^2(\Omega;\mathbb R^d)$, the strong formulation reads
\begin{subequations}
\label{eq:stokes}
\begin{alignat}{2}
    \operatorname{dev}\sigma-\nabla u&=0 &&\quad \text{in }\Omega,\label{eq:stokes-constitutive}\\
    \operatorname{div}\sigma&=f &&\quad \text{in }\Omega,\label{eq:stokes-equilibrium}\\
    u&=0 &&\quad \text{on }\partial\Omega.\label{eq:stokes-boundary}
\end{alignat}
\end{subequations}
Since $\operatorname{tr}\operatorname{dev}\sigma=0$, the trace of~\eqref{eq:stokes-constitutive} gives the incompressibility condition $\operatorname{div}u=0$, and the pressure is recovered as $p=-\frac1d\operatorname{tr}\sigma$.
Equation~\eqref{eq:stokes-equilibrium} expresses momentum balance, and~\eqref{eq:stokes-boundary} is the no-slip condition.

For incompressible elasticity ($\lambda=\infty$) and pseudostress Stokes, the stress is determined only up to an additive constant multiple of $\mathsf I$.
We therefore impose $\int_\Omega\operatorname{tr}\sigma\,dx=0$~\cite{BBF:2013,CLW:2004}, which also follows from~\eqref{eq:elasticity-constitutive} and~\eqref{eq:elasticity-boundary} for finite $\lambda$.
We define the trace normalization operator by
\begin{equation}
\label{eq:trace-normalization}
    P_*\tau=\tau-\frac{1}{d|\Omega|}
    \left(\int_\Omega\operatorname{tr}\tau\,dx\right)\mathsf I.
\end{equation}
Then we have
\begin{equation}
\label{eq:trace-normalization-invariances}
    \operatorname{div}P_*\tau=\operatorname{div}\tau,\quad
    \operatorname{skw}P_*\tau=\operatorname{skw}\tau,\quad
    \operatorname{dev}P_*\tau=\operatorname{dev}\tau.
\end{equation}

We are now ready to introduce the mixed variational formulations. We define
\begin{equation}
\label{eq:elasticity-spaces}
    \Sigma=\left\{\tau\in H(\operatorname{div},\Omega;\mathbb R^{d\times d}):
       \int_\Omega\operatorname{tr}\tau\,dx=0\right\},\quad
    V=L^2(\Omega;\mathbb R^d),\quad
    Q=L^2(\Omega;\mathbb R_{\mathrm{skw}}^{d\times d}).
\end{equation}
Integrating by parts, we obtain the weakly symmetric formulation of elasticity~\cite{AFW:2007}, which seeks $(\sigma,u,r)\in\Sigma\times V\times Q$ satisfying
\begin{equation}
\label{eq:weak-elasticity}
\begin{alignedat}{2}
    (\mathcal A_{\lambda,\mu}\sigma,\tau)_{L^2(\Omega)}+(\operatorname{div}\tau,u)_{L^2(\Omega)}
        +(\operatorname{skw}\tau,r)_{L^2(\Omega)}&=0, &&\quad \tau\in\Sigma,\\
    (\operatorname{div}\sigma,v)_{L^2(\Omega)}&=(f,v)_{L^2(\Omega)}, &&\quad v\in V,\\
    (\operatorname{skw}\sigma,s)_{L^2(\Omega)}&=0, &&\quad s\in Q.
\end{alignedat}
\end{equation}
The pseudostress formulation of the Stokes problem seeks $(\sigma,u)\in\Sigma\times V$ satisfying
\begin{equation}
\label{eq:pseudostress-mixed}
\begin{alignedat}{2}
    (\operatorname{dev}\sigma,\tau)_{L^2(\Omega)}+(\operatorname{div}\tau,u)_{L^2(\Omega)}&=0, &&\quad \tau\in\Sigma,\\
    (\operatorname{div}\sigma,v)_{L^2(\Omega)}&=(f,v)_{L^2(\Omega)}, &&\quad v\in V.
\end{alignedat}
\end{equation}

\subsubsection{Continuous kernels}
\label{Subsec:ContinuousKernels}

We first describe the kernels on the stress space $\Sigma$ in~\eqref{eq:elasticity-spaces}.
Since $\Omega$ is convex, the following row-wise de Rham sequences are exact at the matrix-valued $H(\operatorname{div})$ space and at $V$~\cite{AFW:2006,BBF:2013}:
\begin{equation}
\label{eq:continuous-rowwise-exact-sequence}
\begin{alignedat}{2}
    H^1(\Omega;\mathbb R^2)
    &\xrightarrow{\operatorname{curl}}
    H(\operatorname{div},\Omega;\mathbb R^{2\times2})
    \xrightarrow{\operatorname{div}}V\longrightarrow0,
    &&\quad d=2,\\
    H(\operatorname{curl},\Omega;\mathbb R^{3\times3})
    &\xrightarrow{\operatorname{curl}}
    H(\operatorname{div},\Omega;\mathbb R^{3\times3})
    \xrightarrow{\operatorname{div}}V\longrightarrow0,
    &&\quad d=3.
\end{alignedat}
\end{equation}
Using~\eqref{eq:continuous-rowwise-exact-sequence} and the trace normalization~\eqref{eq:trace-normalization}, we obtain the divergence kernel on $\Sigma$ and the joint constraint kernel of elasticity:
\begin{align*}
    \mathcal N(\operatorname{div})
    &=\begin{cases}
      P_*\operatorname{curl}H^1(\Omega;\mathbb R^2),&d=2\\
      P_*\operatorname{curl}H(\operatorname{curl},\Omega;\mathbb R^{3\times3}),&d=3
    \end{cases},\\
    \mathcal N(\operatorname{div})\cap\mathcal N(\operatorname{skw})
    &=\{\tau\in\Sigma:\operatorname{div}\tau=0,\ \tau=\tau^{\mathsf T}\}.
\end{align*}
The divergence map admits a bounded lifting~\cite{BBF:2013}: for every $v\in V$, there exists $\tau\in\Sigma$ satisfying
\begin{equation}
\label{eq:continuous-divergence-lifting}
    \operatorname{div}\tau=v,\quad \|\tau\|_{H(\operatorname{div},\Omega)}\lesssim\|v\|_{L^2(\Omega)}.
\end{equation}
Moreover, rotations can be lifted within the divergence kernel~\cite{AFW:2007,BBF:2013}: for every $s\in Q$, there exists $\tau\in\mathcal N(\operatorname{div})$ satisfying
\begin{equation}
\label{eq:continuous-rotation-lifting}
    \operatorname{skw}\tau=s,\quad \|\tau\|_{L^2(\Omega)}\lesssim\|s\|_{L^2(\Omega)}.
\end{equation}
The lifting~\eqref{eq:continuous-divergence-lifting} underlies the stability of the pseudostress problem~\eqref{eq:stokes}, and~\eqref{eq:continuous-rotation-lifting}, which imposes symmetry without changing the divergence, underlies that of the weakly symmetric problem~\eqref{eq:elasticity}.

The rotation lifting is connected with the Stokes problem through the skew part of the row-wise curl~\cite{BBF:2009,Guzman:2010}.
Let $s = [s_{ij}]_{i,j=1}^d \in Q$.
For $d=2$ and $z\in H^1(\Omega;\mathbb R^2)$, the definition of the row-wise curl gives
\begin{equation}
\label{eq:planar-curl-rotation}
    (\operatorname{skw}\operatorname{curl}z,s)_{L^2(\Omega)}
    =(\operatorname{div}z,s_{21})_{L^2(\Omega)}.
\end{equation}
For $d=3$ and $z\in H^1(\Omega;\mathbb R^{3\times3})$, the corresponding identity is given by~\cite{AFW:2007}
\begin{equation}
\label{eq:spatial-curl-rotation}
    \left(\operatorname{skw}\operatorname{curl}
    \left(z^{\mathsf T}-\frac{1}{2}(\operatorname{tr}z)\mathsf I\right),s\right)_{L^2(\Omega)}
    =(\operatorname{div}z,(s_{32},s_{13},s_{21})^{\mathsf T})_{L^2(\Omega)}.
\end{equation}

The compliance operator~\eqref{eq:elasticity-compliance} is positive definite for finite $\lambda$, whereas the limiting compliance~\eqref{eq:limiting-compliance} is singular, with kernel
\begin{equation*}
    \mathcal N(\operatorname{dev})
    =\left\{q\mathsf I:q\in H^1(\Omega),\ \int_\Omega q\,dx=0\right\}.
\end{equation*}
Indeed, $\operatorname{dev}\tau=0$ implies $\tau=q\mathsf I$, and the conditions $\operatorname{div}(q\mathsf I)=\nabla q\in L^2(\Omega;\mathbb R^d)$ and $\int_\Omega\operatorname{tr}\tau\,dx=0$ give precisely the stated conditions on $q$.
By~\eqref{eq:elasticity-compliance}, the compliance acts on this kernel by multiplication by $(2\mu+d\lambda)^{-1}$, so these fields form its near-kernel for large $\lambda$.

For any $q\mathsf I\in\mathcal N(\operatorname{dev})$, the Poincar\'e inequality and $\operatorname{div}(q\mathsf I)=\nabla q$ give
\begin{equation}
\label{eq:trace-divergence-control}
    \|q\mathsf I\|_{L^2(\Omega)}\lesssim\|\nabla q\|_{L^2(\Omega)}
    =\|\operatorname{div}(q\mathsf I)\|_{L^2(\Omega)}.
\end{equation}
The implicit constant depends only on $\Omega$ and $d$.
If $\operatorname{div}(q\mathsf I)=0$, the estimate~\eqref{eq:trace-divergence-control} gives $q=0$.
Also, every $q\mathsf I$ is symmetric. We therefore have
\begin{equation}
\label{eq:continuous-kernel-relations}
    \mathcal N(\operatorname{div})\cap\mathcal N(\operatorname{dev})=\{0\},
    \quad \mathcal N(\operatorname{dev})\subset\mathcal N(\operatorname{skw}).
\end{equation}

The deviatoric--divergence estimate~\cite[Proposition~9.1.1]{BBF:2013} gives
\begin{equation}
\label{eq:dev-div-global}
    \|\tau\|_{L^2(\Omega)}\lesssim\|\operatorname{dev}\tau\|_{L^2(\Omega)}+\|\operatorname{div}\tau\|_{L^2(\Omega)},
    \quad \tau\in\Sigma,
\end{equation}
where the implicit constant depends only on $\Omega$ and $d$.
The zero-mean trace condition is essential here: on $H(\operatorname{div},\Omega;\mathbb R^{d\times d})$, the estimate fails for $\tau=\mathsf I$.
On $\mathcal N(\operatorname{div})$, the $H(\operatorname{div},\Omega)$- and $L^2(\Omega)$-norms coincide.
Consequently, the deviatoric form is coercive on the divergence kernel.

\begin{remark}
\label{Rem:dev-div-global}
The following stronger version of~\eqref{eq:dev-div-global} holds~\cite[equation~(2.10)]{CTVW:2010}:
\begin{equation*}
    \|\tau\|_{L^2(\Omega)}
    \lesssim \|\operatorname{dev}\tau\|_{L^2(\Omega)}
    +\|\operatorname{div}\tau\|_{H^{-1}(\Omega)},
    \quad \tau\in\Sigma.
\end{equation*}
\end{remark}

\subsection{Discrete problems}
\label{Subsec:DiscreteProblems}

We now turn to the discretizations, first introducing the finite element spaces and then identifying their kernels.

\subsubsection{Finite element discretizations}
\label{Subsec:Discretizations}

We introduce conforming discretizations built from the Brezzi--Douglas--Marini and Raviart--Thomas spaces, together with the discrete de Rham sequences that mirror~\eqref{eq:continuous-rowwise-exact-sequence}.
On a simplex $T\subset\mathbb R^d$, we define the row-wise Brezzi--Douglas--Marini and Raviart--Thomas spaces~\cite[Section~2.3.1]{BBF:2013} by
\begin{subequations}
\begin{align}
    \operatorname{BDM}_1(T;\mathbb R^{d\times d})
    &=\mathbb P_1(T;\mathbb R^{d\times d}),
    \label{eq:local-BDM-space}\\
    \operatorname{RT}_0(T;\mathbb R^{d\times d})
    &=\{\mathsf C_T+\mathsf a_T\mathsf x^{\mathsf T}:
       \mathsf C_T\in\mathbb R^{d\times d},\ \mathsf a_T\in\mathbb R^d\},
    \label{eq:local-RT-space}
\end{align}
\end{subequations}
where $\mathsf x=(x_1,\ldots,x_d)^{\mathsf T}$.
\Cref{Fig:ReferenceElements}(a) and~(b) show the corresponding degrees of freedom on a reference triangle.

\newcommand{\ReferenceTriangle}{%
    \put(0,0){\line(1,0){50}}%
    \put(0,0){\line(2,3){25}}%
    \put(50,0){\line(-2,3){25}}%
}
\newcommand{\ReferenceConstantTrace}{%
    \put(25,0){\vector(0,-1){10}}%
    \put(12.5,18.75){\vector(-3,2){8}}%
    \put(37.5,18.75){\vector(3,2){8}}%
}

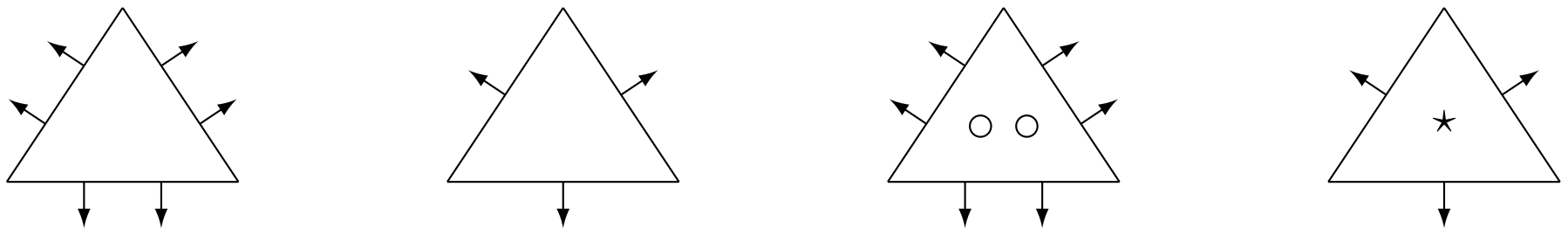
\begin{figure}
\centering
\begingroup
\setlength{\unitlength}{1pt}
\newcommand{\ReferenceLinearTrace}{%
    \put(16.667,0){\vector(0,-1){10}}%
    \put(33.333,0){\vector(0,-1){10}}%
    \put(8.333,12.5){\vector(-3,2){8}}%
    \put(16.667,25){\vector(-3,2){8}}%
    \put(41.667,12.5){\vector(3,2){8}}%
    \put(33.333,25){\vector(3,2){8}}%
}
\subfloat[$\operatorname{BDM}_1$ in~\eqref{eq:local-BDM-space}]{%
    \begin{minipage}{0.23\linewidth}
    \centering
    \begin{picture}(80,60)(-15,-15)
        \ReferenceTriangle\ReferenceLinearTrace
    \end{picture}
    \end{minipage}%
}\hfill
\subfloat[$\operatorname{RT}_0$ in~\eqref{eq:local-RT-space}]{%
    \begin{minipage}{0.23\linewidth}
    \centering
    \begin{picture}(80,60)(-15,-15)
        \ReferenceTriangle\ReferenceConstantTrace
    \end{picture}
    \end{minipage}%
}\hfill
\subfloat[$\operatorname{RT}_1$ in~\eqref{eq:RT-enriched-spaces}]{%
    \begin{minipage}{0.23\linewidth}
    \centering
    \begin{picture}(80,60)(-15,-15)
        \ReferenceTriangle\ReferenceLinearTrace
        \put(20,12){\circle{4.6}}
        \put(30,12){\circle{4.6}}
    \end{picture}
    \end{minipage}%
}\hfill
\subfloat[PEERS in~\eqref{eq:PEERS-spaces}]{%
    \begin{minipage}{0.23\linewidth}
    \centering
    \begin{picture}(80,60)(-15,-15)
        \ReferenceTriangle\ReferenceConstantTrace
        \put(25,13){\makebox(0,0){$\star$}}
    \end{picture}
    \end{minipage}%
}
\endgroup
\caption{Degrees of freedom for one row of each stress space on a reference triangle.
Each arrow represents one moment of the normal component on an edge; one and two arrows correspond to moments against $\mathbb P_0$ and $\mathbb P_1$, respectively.
Open circles denote the two constant vector moments in the element interior, and the star denotes the coefficient of the bubble curl.
The global trace normalization is imposed separately.}
\label{Fig:ReferenceElements}
\end{figure}

Let $\mathcal T_h$ be a conforming, shape-regular simplicial triangulation of $\Omega$ with mesh size $h$.
We define the unnormalized stress spaces by
\begin{equation}
\label{eq:unnormalized-stress-spaces}
\begin{aligned}
    \widehat\Sigma_h^{\mathrm{BDM}}
    &=\{\tau\in H(\operatorname{div},\Omega;\mathbb R^{d\times d}):
       \tau|_T\in\operatorname{BDM}_1(T;\mathbb R^{d\times d}),\quad T\in\mathcal T_h\},\\
    \widehat\Sigma_h^{\mathrm{RT}}
    &=\{\tau\in H(\operatorname{div},\Omega;\mathbb R^{d\times d}):
       \tau|_T\in\operatorname{RT}_0(T;\mathbb R^{d\times d}),\quad T\in\mathcal T_h\}.
\end{aligned}
\end{equation}
Since both unnormalized spaces contain $\mathsf I$, applying the trace normalization operator~\eqref{eq:trace-normalization} gives the normalized spaces
\begin{subequations}
\begin{align}
    \Sigma_h^{\mathrm{BDM}}
    &=P_*\widehat\Sigma_h^{\mathrm{BDM}}
      =\widehat\Sigma_h^{\mathrm{BDM}}\cap\Sigma,
      \label{eq:BDM-discrete-spaces}\\
    \Sigma_h^{\mathrm{RT}}
    &=P_*\widehat\Sigma_h^{\mathrm{RT}}
      =\widehat\Sigma_h^{\mathrm{RT}}\cap\Sigma.
      \label{eq:RT-spaces}
\end{align}
\end{subequations}
We define the scalar finite element spaces and the piecewise constant displacement or velocity space by
\begin{equation}
\label{eq:scalar-vector-spaces}
\begin{aligned}
    S_h^k
    &=\{q\in C^0(\overline\Omega):q|_T\in\mathbb P_k(T),
       \quad T\in\mathcal T_h\},\quad k\ge1,\\
    V_h
    &=\{v\in V:v|_T\in\mathbb P_0(T;\mathbb R^d),
       \quad T\in\mathcal T_h\}.
\end{aligned}
\end{equation}
To characterize the discrete divergence kernels, we use finite element analogues of the de Rham sequences in~\eqref{eq:continuous-rowwise-exact-sequence}.
For $d=3$, we use the local lowest-order N\'ed\'elec space of the first family~\cite[Example~2.3.3]{BBF:2013}, given by
\begin{equation*}
    \operatorname{ND}_0(T)=\mathbb P_0(T;\mathbb R^3)+\mathsf x\times\mathbb P_0(T;\mathbb R^3).
\end{equation*}
We define the corresponding domains of the discrete curl by
\begin{equation}
\label{eq:curl-predecessor-spaces}
\begin{aligned}
    \widehat U_h^{\mathrm{BDM}}
    &=\begin{cases}
      (S_h^2)^2,&d=2\\
      \{z\in H(\operatorname{curl},\Omega;\mathbb R^{3\times3}):
      z|_T\in\mathbb P_2(T;\mathbb R^{3\times3}),\ T\in\mathcal T_h\},&d=3
    \end{cases},\\
    \widehat U_h^{\mathrm{RT}}
    &=\begin{cases}
      (S_h^1)^2,&d=2\\
      \{z\in H(\operatorname{curl},\Omega;\mathbb R^{3\times3}):
      z|_T\in\operatorname{ND}_0(T)^3,\ T\in\mathcal T_h\},&d=3
    \end{cases}.
\end{aligned}
\end{equation}
In three dimensions, these are row-wise N\'ed\'elec spaces of the second family with full quadratic polynomials and of the lowest-order first family, respectively~\cite{AFW:2006,BBF:2013}; in particular, each row of $z\in\widehat U_h^{\mathrm{RT}}$ lies in $\operatorname{ND}_0(T)$ on every $T\in\mathcal T_h$.
The resulting discrete de Rham sequences~\cite{AFW:2006,BBF:2013} are exact at the stress and displacement or velocity spaces after trace normalization:
\begin{subequations}
\begin{align}
    \widehat U_h^{\mathrm{BDM}}
    \xrightarrow{P_*\operatorname{curl}}
    \Sigma_h^{\mathrm{BDM}}
    \xrightarrow{\operatorname{div}}V_h\longrightarrow0,
    \label{eq:BDM-exact-sequence}\\
    \widehat U_h^{\mathrm{RT}}
    \xrightarrow{P_*\operatorname{curl}}
    \Sigma_h^{\mathrm{RT}}
    \xrightarrow{\operatorname{div}}V_h\longrightarrow0.
    \label{eq:RT-exact-sequence}
\end{align}
\end{subequations}
The discrete sequences are linked to the continuous one by bounded commuting projections.
For either stress space in~\eqref{eq:BDM-discrete-spaces} or~\eqref{eq:RT-spaces}, the commuting projections of~\cite{AFW:2006,CW:2008}, followed by trace normalization~\eqref{eq:trace-normalization-invariances}, give projections $\Pi_h\colon\Sigma\to\Sigma_h$ and $\pi_h\colon V\to V_h$ satisfying
\begin{equation}
\label{eq:commuting-projection-stability}
    \operatorname{div}\Pi_h\tau=\pi_h\operatorname{div}\tau,\quad
    \|\Pi_h\tau\|_{H(\operatorname{div},\Omega)}\lesssim\|\tau\|_{H(\operatorname{div},\Omega)},\quad \tau\in\Sigma.
\end{equation}
In particular, the commuting relation maps the continuous divergence kernel into the discrete divergence kernel.

Let $\Sigma_h$ denote either normalized stress space in~\eqref{eq:BDM-discrete-spaces} or~\eqref{eq:RT-spaces}.
The rotation space and the operator $\operatorname{skw}_h$ below are needed only for the elasticity formulation~\eqref{eq:weak-elasticity}.
We take the discrete rotation space to be
\begin{equation}
\label{eq:rotation-space}
    Q_h=\{s\in Q:s|_T\in\mathbb P_0(T;\mathbb R_{\mathrm{skw}}^{d\times d}),\quad T\in\mathcal T_h\}.
\end{equation}
Using the $L^2(\Omega)$-inner product, we define $\operatorname{skw}_h\colon\Sigma_h\to Q_h$ by
\begin{equation}
\label{eq:discrete-skew-projection}
    (\operatorname{skw}_h\tau_h,s_h)_{L^2(\Omega)}=(\operatorname{skw}\tau_h,s_h)_{L^2(\Omega)},\quad s_h\in Q_h.
\end{equation}
If $\operatorname{skw}\tau_h=0$, then $\operatorname{skw}_h\tau_h=0$ by~\eqref{eq:discrete-skew-projection}.
The converse fails in general, since $\operatorname{skw}_h\tau_h=0$ requires only that $\operatorname{skw}\tau_h$ be $L^2(\Omega)$-orthogonal to $Q_h$; thus the discrete symmetry constraint is weaker than exact symmetry.
Note that the definition of $\operatorname{skw}_h$ depends on the choice of the rotation space.
The conforming discretizations of~\eqref{eq:weak-elasticity} and~\eqref{eq:pseudostress-mixed} are obtained by replacing $\Sigma\times V\times Q$ and $\Sigma\times V$ by $\Sigma_h\times V_h\times Q_h$ and $\Sigma_h\times V_h$, respectively, in both the trial and test spaces.
We refer to $(\Sigma_h,V_h,Q_h)$ as a triple for elasticity and to $(\Sigma_h,V_h)$ as a pair for pseudostress Stokes.

\subsubsection{Discrete kernels}
\label{Subsec:DiscreteKernels}

We now identify the discrete kernels.
With a slight abuse of notation, we use $\mathcal N(\operatorname{div})$, $\mathcal N(\operatorname{skw}_h)$, and $\mathcal N(\operatorname{dev})$ for the kernels on the stress space of the discretization under consideration.
\Cref{Prop:BDMKernels,Prop:RTKernels} describe the divergence and deviatoric kernels of the Brezzi--Douglas--Marini and Raviart--Thomas spaces, respectively.
For either stress space, the intersection in~\eqref{eq:continuous-kernel-relations} remains trivial since $\Sigma_h\subset\Sigma$.
Moreover, every $\tau_h\in\mathcal N(\operatorname{dev})$ is a scalar multiple of $\mathsf I$ and hence symmetric, so $\operatorname{skw}\tau_h=0$ and, by~\eqref{eq:discrete-skew-projection}, $\mathcal N(\operatorname{dev})\subset\mathcal N(\operatorname{skw}_h)$.

\begin{proposition}
\label{Prop:BDMKernels}
On the stress space $\Sigma_h^{\mathrm{BDM}}$ in~\eqref{eq:BDM-discrete-spaces}, the divergence and deviatoric kernels are given by
\begin{align*}
    \mathcal N(\operatorname{div})&=P_*\operatorname{curl}\widehat U_h^{\mathrm{BDM}},\\
    \mathcal N(\operatorname{dev})&=\{P_*(q_h\mathsf I):q_h\in S_h^1\},
\end{align*}
where $\widehat U_h^{\mathrm{BDM}}$ and $S_h^1$ are defined in~\eqref{eq:curl-predecessor-spaces} and~\eqref{eq:scalar-vector-spaces}, respectively.
\end{proposition}

\begin{proof}
By the exact sequence~\eqref{eq:BDM-exact-sequence}, we have $\mathcal N(\operatorname{div})=P_*\operatorname{curl}\widehat U_h^{\mathrm{BDM}}$.
By~\eqref{eq:dev-skw}, $\operatorname{dev}\tau_h=0$ is equivalent to $\tau_h=q_h\mathsf I$ for some scalar function $q_h$.
On each simplex, $q_h$ is affine, and normal continuity of $q_h\mathsf I$ is equivalent to continuity of $q_h$ across the element facets, that is, edges for $d=2$ and faces for $d=3$.
Trace normalization then gives the characterization of $\mathcal N(\operatorname{dev})$.
\end{proof}

\begin{proposition}
\label{Prop:RTKernels}
On the stress space $\Sigma_h^{\mathrm{RT}}$ in~\eqref{eq:RT-spaces}, the divergence and deviatoric kernels are given by
\begin{align*}
    \mathcal N(\operatorname{div})
    &=\left\{\tau_h\in\Sigma_h^{\mathrm{RT}}:
      \tau_h|_T\in\mathbb P_0(T;\mathbb R^{d\times d}),\quad T\in\mathcal T_h\right\}
      =P_*\operatorname{curl}\widehat U_h^{\mathrm{RT}},\\
    \mathcal N(\operatorname{dev})&=\{0\},
\end{align*}
where $\widehat U_h^{\mathrm{RT}}$ is defined in~\eqref{eq:curl-predecessor-spaces}.
\end{proposition}
\begin{proof}
The local form~\eqref{eq:local-RT-space} gives $\operatorname{div}\tau_h|_T=d\mathsf a_T$.
Therefore $\operatorname{div}\tau_h=0$ if and only if $\tau_h$ is constant on every simplex.
The exact sequence~\eqref{eq:RT-exact-sequence} gives the normalized curl representation.

If $\operatorname{dev}\tau_h=0$, then $\tau_h=q_h\mathsf I$ for some scalar function $q_h$.
Since $d\ge2$, each row $i$ has an off-diagonal entry with column $\ell\ne i$, and~\eqref{eq:local-RT-space} gives $(\mathsf a_T)_i x_\ell+(\mathsf C_T)_{i\ell}=0$, so $(\mathsf a_T)_i=0$ and $q_h|_T\in\mathbb P_0(T)$.
Normal continuity makes these constants equal on adjacent simplices; the zero-mean trace condition then gives $q_h=0$.
\end{proof}

We next compare how the two spaces approximate the continuous deviatoric kernel.
The two elements differ in how they represent scalar multiples of $\mathsf I$~\cite[Remark~4.6]{MMR:2015}: \cref{Prop:BDMKernels,Prop:RTKernels} show that the Brezzi--Douglas--Marini kernel contains the normalized continuous piecewise linear multiples, whereas the lowest-order Raviart--Thomas kernel is trivial after trace normalization.
For $q\in H^1(\Omega)$ with $\int_\Omega q\,dx=0$, let $q_h$ be the $L^2(\Omega)$-projection of $q$ onto $S_h^1$, and let $I_h^{\mathrm{RT}}$ be the row-wise Raviart--Thomas interpolant.
The corresponding approximations satisfy
\begin{equation}
\label{eq:trace-approximation}
\begin{aligned}
    \tau_h^{\mathrm{BDM}}&=q_h\mathsf I,
    &\quad \|q\mathsf I-\tau_h^{\mathrm{BDM}}\|_{L^2(\Omega)}&\lesssim h\|q\|_{H^1(\Omega)},\\
    \tau_h^{\mathrm{RT}}&=P_*I_h^{\mathrm{RT}}(q\mathsf I),
    &\quad \|q\mathsf I-\tau_h^{\mathrm{RT}}\|_{L^2(\Omega)}&\lesssim h\|q\|_{H^1(\Omega)}.
\end{aligned}
\end{equation}
Since $S_h^1$ contains the constants, $\int_\Omega q_h\,dx=\int_\Omega q\,dx=0$, so $\tau_h^{\mathrm{BDM}}\in\Sigma_h^{\mathrm{BDM}}$ without further normalization.
The bounds follow from the scalar approximation and Raviart--Thomas interpolation estimates~\cite{BBF:2013,BS:2008}; for the second, we also use $q\mathsf I\in\Sigma$ and the $L^2(\Omega)$-contractivity of $P_*$.
The first approximation belongs to the exact discrete deviatoric kernel.
For the second, $\operatorname{dev}(q\mathsf I)=0$ gives
\begin{equation*}
    \|\operatorname{dev}\tau_h^{\mathrm{RT}}\|_{L^2(\Omega)}
    \le\|q\mathsf I-\tau_h^{\mathrm{RT}}\|_{L^2(\Omega)}
    \lesssim h\|q\|_{H^1(\Omega)}.
\end{equation*}
Thus a trivial discrete deviatoric kernel can coexist with a discrete near-kernel, namely approximations of the continuous deviatoric kernel whose deviatoric energy tends to zero under refinement.

\section{Inf--sup stability of the mixed discretizations}
\label{Sec:Stability}

Weakly symmetric elasticity~\eqref{eq:weak-elasticity} and the pseudostress Stokes problem~\eqref{eq:pseudostress-mixed} have the same divergence constraint.
Elasticity also imposes a weak symmetry constraint.
We examine how the ability of the two stress spaces to enforce these constraints affects the stability of the mixed discretizations.
By conformity and $\operatorname{div}\Sigma_h\subset V_h$, the discrete constraint kernels lie in the continuous divergence kernel, on which~\eqref{eq:dev-div-global} gives coercivity uniformly in $h$.
Stability therefore reduces to whether the discrete spaces inherit the liftings~\eqref{eq:continuous-divergence-lifting} and~\eqref{eq:continuous-rotation-lifting}.

\subsection{Pseudostress formulation of Stokes}

The discrete inf--sup condition for~\eqref{eq:pseudostress-mixed} reads
\begin{equation}
\label{eq:pseudostress-infsup}
    \inf_{\substack{v_h\in V_h,\\ \|v_h\|_{L^2(\Omega)}=1}}
    \sup_{\substack{\tau_h\in\Sigma_h,\\ \|\tau_h\|_{H(\operatorname{div},\Omega)}=1}}
    (\operatorname{div}\tau_h,v_h)_{L^2(\Omega)}\ge\beta>0,
\end{equation}
where $\beta$ is independent of $h$.
Let $(\sigma_h,u_h)$ denote the conforming Galerkin approximation of $(\sigma,u)$.
Together with the kernel coercivity, this condition gives a quasi-optimal error estimate and hence convergence of the conforming mixed approximation~\cite[Theorem~5.2.2]{BBF:2013}:
\begin{equation*}
    \|\sigma-\sigma_h\|_{H(\operatorname{div},\Omega)}+\|u-u_h\|_{L^2(\Omega)}\lesssim\inf_{\tau_h\in\Sigma_h}\|\sigma-\tau_h\|_{H(\operatorname{div},\Omega)}+\inf_{v_h\in V_h}\|u-v_h\|_{L^2(\Omega)}.
\end{equation*}

When $\operatorname{div}\Sigma_h\subset V_h$, the inf--sup condition~\eqref{eq:pseudostress-infsup} is equivalent to the induced divergence map
\begin{equation}
\label{eq:divergence-quotient-isomorphism}
    \Sigma_h/\mathcal N(\operatorname{div})\xrightarrow{\ \operatorname{div}\ }V_h
\end{equation}
being a uniform isomorphism~\cite{XZ:2003}.
Here uniformity means that the map and its inverse are bounded independently of $h$, with the quotient norm induced by $H(\operatorname{div},\Omega)$ and the $L^2(\Omega)$-norm on $V_h$.
In terms of stresses, this amounts to a bounded lifting: for each $v_h\in V_h$, there exists $\tau_h\in\Sigma_h$ with $\operatorname{div}\tau_h=v_h$ and $\|\tau_h\|_{H(\operatorname{div},\Omega)}\lesssim\|v_h\|_{L^2(\Omega)}$.

We now show that both stress spaces inherit the continuous divergence lifting~\eqref{eq:continuous-divergence-lifting}.
Applying the commuting projections~\eqref{eq:commuting-projection-stability} to the lifting~\eqref{eq:continuous-divergence-lifting} with $v=v_h\in V_h$ gives $\tau_h=\Pi_h\tau\in\Sigma_h$ satisfying
\begin{equation*}
    \operatorname{div}\tau_h=\pi_hv_h=v_h,\quad
    \|\tau_h\|_{H(\operatorname{div},\Omega)}\lesssim\|\tau\|_{H(\operatorname{div},\Omega)}\lesssim\|v_h\|_{L^2(\Omega)}.
\end{equation*}
In summary, we have the following proposition.

\begin{proposition}
\label{Prop:PseudostressStability}
Let $\Sigma_h\subset\Sigma$ and $V_h\subset V$ satisfy $\operatorname{div}\Sigma_h\subset V_h$.
The discrete inf--sup condition~\eqref{eq:pseudostress-infsup} holds uniformly in $h$ if and only if the quotient map~\eqref{eq:divergence-quotient-isomorphism} is a uniform isomorphism.
Moreover, the lowest-order Brezzi--Douglas--Marini and Raviart--Thomas pairs both satisfy~\eqref{eq:pseudostress-infsup} uniformly in $h$.
\end{proposition}

\subsection{Linear elasticity with weakly imposed symmetry}

We ask whether these spaces inherit the continuous rotation lifting~\eqref{eq:continuous-rotation-lifting} together with the divergence lifting~\eqref{eq:continuous-divergence-lifting}.
For~\eqref{eq:weak-elasticity}, we require the joint inf--sup condition
\begin{equation}
\label{eq:elasticity-joint-infsup}
    \inf_{\substack{(v_h,s_h)\in V_h\times Q_h,\\ \|v_h\|_{L^2(\Omega)}^2+\|s_h\|_{L^2(\Omega)}^2=1}}
    \sup_{\substack{\tau_h\in\Sigma_h,\\ \|\tau_h\|_{H(\operatorname{div},\Omega)}=1}}
    \left\{
        (\operatorname{div}\tau_h,v_h)_{L^2(\Omega)}
        +(\operatorname{skw}_h\tau_h,s_h)_{L^2(\Omega)}
    \right\}\ge\beta>0,
\end{equation}
where $\beta$ is independent of $h$ and $\operatorname{skw}_h$ is defined in~\eqref{eq:discrete-skew-projection}.
Let $(\sigma_h,u_h,r_h)$ denote the conforming Galerkin approximation of $(\sigma,u,r)$.
Together with the kernel coercivity, this condition gives a quasi-optimal error estimate and hence convergence of the conforming mixed approximation~\cite[Theorem~5.2.2]{BBF:2013}:
\begin{equation}
\label{eq:elasticity-quasi-optimal}
\begin{aligned}
    &\|\sigma-\sigma_h\|_{H(\operatorname{div},\Omega)}+\|u-u_h\|_{L^2(\Omega)}+\|r-r_h\|_{L^2(\Omega)}\\
    &\quad\lesssim
    \inf_{\tau_h\in\Sigma_h}\|\sigma-\tau_h\|_{H(\operatorname{div},\Omega)}
    +\inf_{v_h\in V_h}\|u-v_h\|_{L^2(\Omega)}
    +\inf_{s_h\in Q_h}\|r-s_h\|_{L^2(\Omega)}.
\end{aligned}
\end{equation}
For fixed Lam\'e coefficients, the implicit constant is independent of $h$.

Suppose that the divergence inf--sup condition~\eqref{eq:pseudostress-infsup} holds uniformly in $h$.
The joint condition~\eqref{eq:elasticity-joint-infsup} then reduces to requiring that the quotient map
\begin{equation}
\label{eq:rotation-quotient-isomorphism}
    \mathcal N(\operatorname{div})/(\mathcal N(\operatorname{div})\cap\mathcal N(\operatorname{skw}_h))\xrightarrow{\ \operatorname{skw}_h\ }Q_h
\end{equation}
be a uniform isomorphism.
Since the $H(\operatorname{div},\Omega)$- and $L^2(\Omega)$-norms agree on $\mathcal N(\operatorname{div})$, the joint condition is equivalent to a bounded rotation lifting: for every $s_h\in Q_h$, there exists $\tau_h\in\mathcal N(\operatorname{div})$ satisfying
\begin{equation}
\label{eq:rotation-lifting}
    \operatorname{skw}_h\tau_h=s_h,\quad
    \|\tau_h\|_{L^2(\Omega)}\lesssim\|s_h\|_{L^2(\Omega)}.
\end{equation}

For the Brezzi--Douglas--Marini space, the exact sequence~\eqref{eq:BDM-exact-sequence} identifies the divergence-free stresses as normalized row-wise curls.
The joint bound was established in~\cite{AFW:2007}; a bounded lifting of piecewise constant rotations into the divergence kernel also follows from~\cite[Lemma~4.1]{Lee:2016}.
The cited lifting applies before trace normalization; by~\eqref{eq:trace-normalization-invariances}, applying $P_*$ preserves its divergence and projected skew part, and $P_*$ does not increase the $L^2(\Omega)$-norm.
Thus the stress space in~\eqref{eq:BDM-discrete-spaces} satisfies~\eqref{eq:rotation-lifting} with the rotation space in~\eqref{eq:rotation-space}.

For the lowest-order Raviart--Thomas space, the planar divergence kernel consists of normalized curls of continuous piecewise linear vector fields by~\eqref{eq:RT-exact-sequence}.
By~\eqref{eq:planar-curl-rotation}, for $d=2$, the rotation lifting~\eqref{eq:rotation-lifting} on $\Sigma_h^{\mathrm{RT}}$ is equivalent to a uniformly bounded right inverse of the elementwise mean of the divergence, from continuous piecewise linear vector fields without boundary conditions onto piecewise constants; singular vertices obstruct the surjectivity of this map~\cite[Proposition~2.1]{SV:1985}.
The following example exhibits a missed rotation on a planar mesh and on its tetrahedral analogue; for $d=3$, the interior edge plays the role of the singular vertex.

\begin{example}
\label[example]{Ex:RTElasticityFailure}
Let $\mathsf e_i$ be the standard coordinate vectors.
Take the diamond $\{\mathsf x:|x_1|+|x_2|<1\}$ for $d=2$ and the octahedron $\{\mathsf x:|x_1|+|x_2|+|x_3|<1\}$ for $d=3$.
The four simplices of each mesh are given by
\begin{equation}
\label{eq:RT-checkerboard-mesh}
    T_{a,b}=
    \begin{cases}
        \operatorname{conv}\{0,a\mathsf e_1,b\mathsf e_2\},&d=2\\
        \operatorname{conv}\{-\mathsf e_3,\mathsf e_3,a\mathsf e_1,b\mathsf e_2\},&d=3
    \end{cases},
    \quad a,b\in\{-1,1\}.
\end{equation}
Define the rotation $s_h\in Q_h$ by
\begin{equation}
\label{eq:RT-checkerboard-rotation}
    s_h|_{T_{a,b}}=ab(\mathsf e_2\mathsf e_1^{\mathsf T}-\mathsf e_1\mathsf e_2^{\mathsf T}).
\end{equation}
By \cref{Prop:RTKernels}, every divergence-free $\tau_h\in\Sigma_h^{\mathrm{RT}}$ is constant on each $T_{a,b}$.
Normal continuity across $x_1=0$ makes $(\tau_h|_{T_{a,b}})_{21}$ independent of $a$, and normal continuity across $x_2=0$ makes $(\tau_h|_{T_{a,b}})_{12}$ independent of $b$.
Since all four simplices in~\eqref{eq:RT-checkerboard-mesh} have the same volume, we have
\begin{equation*}
    (\operatorname{skw}_h\tau_h,s_h)_{L^2(\Omega)}
    = |T_{1,1}|\sum_{a,b\in\{-1,1\}}ab\bigl[(\tau_h|_{T_{a,b}})_{21}-(\tau_h|_{T_{a,b}})_{12}\bigr]=0.
\end{equation*}
Therefore the image of $\mathcal N(\operatorname{div})$ under $\operatorname{skw}_h$ is orthogonal to the nonzero $s_h$.
The map~\eqref{eq:rotation-quotient-isomorphism} is not onto, even though the divergence inf--sup condition~\eqref{eq:pseudostress-infsup} holds.
\end{example}

In summary, we have the following proposition.

\begin{proposition}
\label{Prop:RotationLifting}
Let $\Sigma_h\subset\Sigma$, $V_h\subset V$, and $Q_h\subset Q$ satisfy $\operatorname{div}\Sigma_h\subset V_h$, and assume that~\eqref{eq:pseudostress-infsup} holds uniformly in $h$.
The discrete joint inf--sup condition~\eqref{eq:elasticity-joint-infsup} holds uniformly in $h$ if and only if the quotient map~\eqref{eq:rotation-quotient-isomorphism} is a uniform isomorphism.
Moreover, the lowest-order Brezzi--Douglas--Marini triple satisfies~\eqref{eq:elasticity-joint-infsup} uniformly in $h$, whereas the lowest-order Raviart--Thomas triple may fail to satisfy it.
\end{proposition}

\section{Stable modifications of the Raviart--Thomas triple and locking-free approximation}
\label{Sec:EnrichmentLocking}

In \cref{Sec:Stability}, we have seen that the lowest-order Raviart--Thomas triple may fail to satisfy the joint inf--sup condition~\eqref{eq:elasticity-joint-infsup}.
In this section, we consider two strategies to overcome this difficulty: enriching the stress space and modifying the rotation space, which can also be combined.
We first revisit the order-one Raviart--Thomas~\cite{Lee:2016} and PEERS~\cite{ABD:1984,BBF:2013} triples and then introduce a new facet enrichment that retains the piecewise constant displacement and rotation spaces while preserving the deviatoric kernel of the Brezzi--Douglas--Marini space.
We characterize the discrete kernels of these three enriched stress spaces and establish the stability of the corresponding mixed discretizations.
Finally, we show that all three enriched triples, as well as the lowest-order Brezzi--Douglas--Marini triple, yield locking-free approximations in the nearly incompressible limit.

\subsection{Raising the Raviart--Thomas order}

Raising the Raviart--Thomas order enlarges the divergence kernel to that of the Brezzi--Douglas--Marini space, which can lift every piecewise constant rotation.
We therefore take the Raviart--Thomas space of order one, discontinuous piecewise linear displacements, and the piecewise constant rotation space $Q_h$ in~\eqref{eq:rotation-space}~\cite[Corollary~4.2]{Lee:2016}.
The enriched stress and displacement spaces are defined by
\begin{equation}
\label{eq:RT-enriched-spaces}
\begin{aligned}
    \operatorname{RT}_1(T;\mathbb R^{d\times d})
      &=\mathbb P_1(T;\mathbb R^{d\times d})\oplus\{\mathsf w(\mathsf x)\mathsf x^{\mathsf T}:\mathsf w\in\widetilde{\mathbb P}_1(T;\mathbb R^d)\},\\
    \widehat\Sigma_h^{\mathrm{RT},1}
      &=\{\tau\in H(\operatorname{div},\Omega;\mathbb R^{d\times d}):
         \tau|_T\in\operatorname{RT}_1(T;\mathbb R^{d\times d}),\ T\in\mathcal T_h\},\\
    \Sigma_h^{\mathrm{RT},1}
      &=P_*\widehat\Sigma_h^{\mathrm{RT},1},\quad
    V_h^1=\{v\in V:v|_T\in\mathbb P_1(T;\mathbb R^d),\ T\in\mathcal T_h\}, 
\end{aligned}
\end{equation}
where $\widetilde{\mathbb P}_1(T;\mathbb R^d)=\{\mathsf w\colon\mathsf x\mapsto\mathsf B\mathsf x:\ \mathsf B\in\mathbb R^{d\times d}\}$ is the space of homogeneous linear vector polynomials, so that $\mathbb P_1(T;\mathbb R^d)=\mathbb P_0(T;\mathbb R^d)\oplus\widetilde{\mathbb P}_1(T;\mathbb R^d)$.
The stress and displacement degrees of freedom are shown in \cref{Fig:ReferenceElements}(c) and \cref{Fig:MultiplierSpaces}(b), respectively.
In \cref{Prop:EnrichedRTKernels}, we characterize the divergence and deviatoric kernels of $\Sigma_h^{\mathrm{RT},1}$.

\begin{proposition}
\label{Prop:EnrichedRTKernels}
On the stress space $\Sigma_h^{\mathrm{RT},1}$ in~\eqref{eq:RT-enriched-spaces}, the divergence and deviatoric kernels are given by
\begin{align*}
    \mathcal N(\operatorname{div})&=P_*\operatorname{curl}\widehat U_h^{\mathrm{BDM}},\\
    \mathcal N(\operatorname{dev})&=\{P_*(q_h\mathsf I):q_h\in S_h^1\},
\end{align*}
where $\widehat U_h^{\mathrm{BDM}}$ and $S_h^1$ are defined in~\eqref{eq:curl-predecessor-spaces} and~\eqref{eq:scalar-vector-spaces}, respectively.
\end{proposition}

\begin{proof}
The homogeneous quadratic part of a local stress has the form $\mathsf w(\mathsf x)\mathsf x^{\mathsf T}$ with $\mathsf w\in\widetilde{\mathbb P}_1(T;\mathbb R^d)$.
Its divergence is $(d+1)\mathsf w$; hence a divergence-free stress is piecewise affine and belongs to $\Sigma_h^{\mathrm{BDM}}$.
If the stress is a scalar multiple of $\mathsf I$, the off-diagonal terms $(\mathsf w)_i x_j$, $i\ne j$, vanish, so again $\mathsf w=0$.
Since $\Sigma_h^{\mathrm{BDM}}\subset\Sigma_h^{\mathrm{RT},1}$, the divergence and deviatoric kernels coincide with those in \cref{Prop:BDMKernels}.
\end{proof}

The divergence maps $\Sigma_h^{\mathrm{RT},1}$ onto $V_h^1$ with a uniformly bounded right inverse~\cite{BBF:2013}.
By \cref{Prop:EnrichedRTKernels}, the triple $(\Sigma_h^{\mathrm{RT},1},V_h^1,Q_h)$ has the same divergence kernel and rotation space as the stable Brezzi--Douglas--Marini triple $(\Sigma_h^{\mathrm{BDM}},V_h,Q_h)$.
It therefore inherits its rotation lifting, and \cref{Prop:RotationLifting} gives the joint inf--sup condition.

\subsection{The PEERS element}

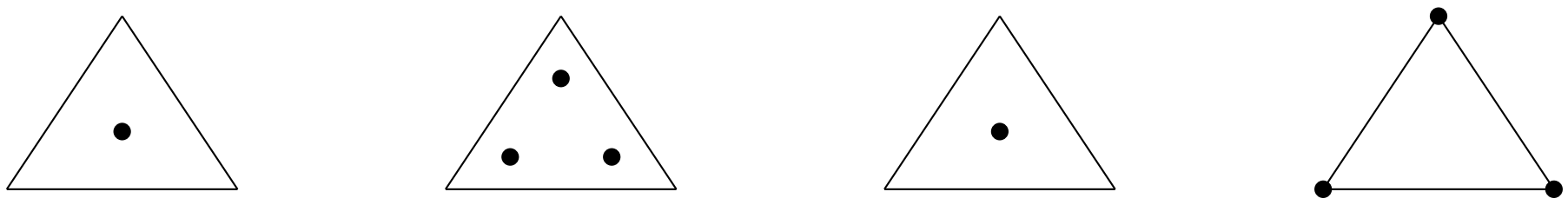
\begin{figure}
\centering
\begingroup
\setlength{\unitlength}{1pt}
\subfloat[$V_h$ in~\eqref{eq:scalar-vector-spaces}]{%
    \begin{minipage}{0.23\linewidth}
    \centering
    \begin{picture}(64,48)(-7,-4)
        \ReferenceTriangle
        \put(25,12.5){\circle*{3.8}}
    \end{picture}
    \end{minipage}%
}\hfill
\subfloat[$V_h^1$ in~\eqref{eq:RT-enriched-spaces}]{%
    \begin{minipage}{0.23\linewidth}
    \centering
    \begin{picture}(64,48)(-7,-4)
        \ReferenceTriangle
        \put(14,7){\circle*{3.8}}
        \put(36,7){\circle*{3.8}}
        \put(25,24){\circle*{3.8}}
    \end{picture}
    \end{minipage}%
}\hfill
\subfloat[$Q_h$ in~\eqref{eq:rotation-space}]{%
    \begin{minipage}{0.23\linewidth}
    \centering
    \begin{picture}(64,48)(-7,-4)
        \ReferenceTriangle
        \put(25,12.5){\circle*{3.8}}
    \end{picture}
    \end{minipage}%
}\hfill
\subfloat[$Q_h^{\mathrm{PEERS}}$ in~\eqref{eq:PEERS-spaces}]{%
    \begin{minipage}{0.23\linewidth}
    \centering
    \begin{picture}(64,48)(-7,-4)
        \ReferenceTriangle
        \put(0,0){\circle*{3.8}}
        \put(50,0){\circle*{3.8}}
        \put(25,37.5){\circle*{3.8}}
    \end{picture}
    \end{minipage}%
}
\endgroup
\caption{Degrees of freedom of the displacement or velocity and rotation spaces on a reference triangle.
The diagrams show one component of $V_h$ and $V_h^1$ and the scalar rotation for $Q_h$ and $Q_h^{\mathrm{PEERS}}$.
Dots denote values at unisolvent points; interior values are independent between elements, whereas vertex values in $Q_h^{\mathrm{PEERS}}$ are shared.}
\label{Fig:MultiplierSpaces}
\end{figure}

Another way to enlarge the divergence kernel is to add the curls of suitable element bubble functions to the stress space.
We consider the PEERS element on triangles~\cite{ABD:1984} and its tetrahedral version in~\cite[Example~9.4.2]{BBF:2013}.
For each simplex $T\in\mathcal T_h$, let $b_T$ be the product of its barycentric coordinates, extended by zero outside $T$.
The element bubble space is given by
\begin{equation*}
    \mathcal B_h=
    \begin{cases}
       \displaystyle\bigoplus_{T\in\mathcal T_h} b_T\mathbb R^2,&d=2\\
       \displaystyle\bigoplus_{T\in\mathcal T_h} b_T\mathbb R^{3\times3},&d=3
    \end{cases}.
\end{equation*}
We add the row-wise curls of these bubbles to the lowest-order Raviart--Thomas stress space and use continuous piecewise linear rotations:
\begin{equation}
\label{eq:PEERS-spaces}
\begin{gathered}
    \widehat\Sigma_h^{\mathrm{PEERS}}=\widehat\Sigma_h^{\mathrm{RT}}\oplus\operatorname{curl}\mathcal B_h,\quad
    \Sigma_h^{\mathrm{PEERS}}=P_*\widehat\Sigma_h^{\mathrm{PEERS}},\\
    V_h^{\mathrm{PEERS}}=V_h,\quad Q_h^{\mathrm{PEERS}}=(S_h^1)^{d\times d}\cap Q.
\end{gathered}
\end{equation}
The stress degrees of freedom are shown in \cref{Fig:ReferenceElements}(d).
The displacement and rotation spaces are compared in \cref{Fig:MultiplierSpaces}.
In \cref{Prop:PEERSKernels}, we characterize the divergence and deviatoric kernels of $\Sigma_h^{\mathrm{PEERS}}$.

\begin{proposition}
\label{Prop:PEERSKernels}
On the stress space $\Sigma_h^{\mathrm{PEERS}}$ in~\eqref{eq:PEERS-spaces}, the divergence and deviatoric kernels are given by
\begin{align*}
    \mathcal N(\operatorname{div})&=P_*\operatorname{curl}(\widehat U_h^{\mathrm{RT}}\oplus\mathcal B_h),\\
    \mathcal N(\operatorname{dev})&=\{0\},
\end{align*}
where $\widehat U_h^{\mathrm{RT}}$ is defined in~\eqref{eq:curl-predecessor-spaces}.
\end{proposition}

\begin{proof}
Each bubble curl has zero divergence and zero normal trace on every facet of its simplex.
The Raviart--Thomas part of a PEERS stress with zero divergence also has zero divergence, so the characterization of $\mathcal N(\operatorname{div})$ follows from~\eqref{eq:RT-exact-sequence}.
If $q_h\mathsf I\in\Sigma_h^{\mathrm{PEERS}}$, then $\nabla q_h$ is constant on each simplex and $q_h\mathsf n$ is constant on each facet.
Thus $q_h$ is affine on each simplex and constant on its facets, so $q_h$ is constant on the simplex.
Normal continuity and the zero-mean trace condition give $q_h=0$.
\end{proof}

The bubble curls are divergence-free, so the divergence image and its bounded lifting are the same as for the lowest-order Raviart--Thomas pair.
They do not help with rotations, however, as long as the rotation space is $Q_h$: their element averages vanish, so their images under $\operatorname{skw}_h$ are zero.
In particular, the bubble enrichment alone cannot lift the missed rotation~\eqref{eq:RT-checkerboard-rotation}.
PEERS therefore also replaces $Q_h$ by the continuous piecewise linear space $Q_h^{\mathrm{PEERS}}$ in~\eqref{eq:PEERS-spaces}.
This changes the moments defining $\operatorname{skw}_h$, so that the bubble curls contribute to its image.
In \cref{Prop:PEERSLifting}, we show that every rotation in $Q_h^{\mathrm{PEERS}}$ admits a uniformly bounded divergence-free stress lifting, which, together with the divergence lifting of the lowest-order Raviart--Thomas pair, yields the joint inf--sup condition.

\begin{proposition}
\label{Prop:PEERSLifting}
Let $\operatorname{skw}_h$ be defined by~\eqref{eq:discrete-skew-projection} with $Q_h^{\mathrm{PEERS}}$ in place of $Q_h$.
For every $s_h\in Q_h^{\mathrm{PEERS}}$, there exists $\tau_h\in\Sigma_h^{\mathrm{PEERS}}$ satisfying
\begin{equation*}
    \operatorname{div}\tau_h=0,\quad
    \operatorname{skw}_h\tau_h=s_h,\quad
    \|\tau_h\|_{L^2(\Omega)}\lesssim\|s_h\|_{L^2(\Omega)},
\end{equation*}
where the implicit constant depends only on $\Omega$ and the shape regularity of $\mathcal T_h$.
Consequently, the PEERS triple $(\Sigma_h^{\mathrm{PEERS}},V_h,Q_h^{\mathrm{PEERS}})$ satisfies the joint inf--sup condition~\eqref{eq:elasticity-joint-infsup} uniformly in $h$.
\end{proposition}

\begin{proof}
A constant rotation is lifted by the constant stress equal to that rotation.
Suppose that $s_h\in Q_h^{\mathrm{PEERS}}$ has zero mean.
We apply the inf--sup stability of the MINI element~\cite{ABF:1984,BBF:2013} to $2(s_h)_{21}$ for $d=2$ and to $2(s_h)_{32}$, $2(s_h)_{13}$, and $2(s_h)_{21}$ for $d=3$.
Since each independent entry of a skew-symmetric matrix contributes twice to the Frobenius product, we obtain a vector field $z_h$ for $d=2$ or a matrix field $z_h$ for $d=3$ satisfying $|z_h|_{H^1(\Omega)}\lesssim\|s_h\|_{L^2(\Omega)}$ and
\begin{equation*}
    (s_h,s)_{L^2(\Omega)}
    =\begin{cases}
       (\operatorname{div}z_h,s_{21})_{L^2(\Omega)},&d=2,\\
       (\operatorname{div}z_h,(s_{32},s_{13},s_{21})^{\mathsf T})_{L^2(\Omega)},&d=3,
    \end{cases}
    \quad s\in Q_h^{\mathrm{PEERS}}.
\end{equation*}
Each component of $z_h$ is the sum of a continuous piecewise linear function and element bubbles.
We define the stress by
\begin{equation*}
    \tau_h=\begin{cases}
    P_*\operatorname{curl}z_h,&d=2,\\
    P_*\operatorname{curl}\left(z_h^{\mathsf T}-\frac{1}{2}(\operatorname{tr}z_h)\mathsf I\right),&d=3.
    \end{cases}
\end{equation*}
In both cases, the curl of the continuous piecewise linear part is piecewise constant with continuous normal traces, and the curl of the bubble part belongs to $\operatorname{curl}\mathcal B_h$.
Hence $\tau_h\in\mathcal N(\operatorname{div})$ by \cref{Prop:PEERSKernels}, and $\|\tau_h\|_{L^2(\Omega)}\lesssim\|s_h\|_{L^2(\Omega)}$.
By~\eqref{eq:planar-curl-rotation} and~\eqref{eq:spatial-curl-rotation}, respectively, we have $\operatorname{skw}_h\tau_h=s_h$.
The joint inf--sup condition now follows from \cref{Prop:RotationLifting}.
\end{proof}

\begin{remark}
\label[remark]{Rem:CoarseRotation}
One can also keep $\Sigma_h^{\mathrm{RT}}$ and $V_h$ and use continuous piecewise linear rotations on a coarser triangulation $\mathcal T_H$~(cf.~\cite{BCDG:2016}).
For nested quasi-uniform meshes, let $\tau_H$ be the stress in \cref{Prop:PEERSLifting} corresponding to $s_H\in Q_H^{\mathrm{PEERS}}$.
Its interpolant $\tau_h=P_*I_h^{\mathrm{RT}}\tau_H$ is divergence-free, and interpolation and inverse estimates~\cite{BBF:2013,BS:2008} give
\begin{equation*}
    \|\tau_H-\tau_h\|_{L^2(\Omega)}
    \lesssim\frac hH\|s_H\|_{L^2(\Omega)},\quad
    (\operatorname{skw}\tau_h,s_H)_{L^2(\Omega)}
    \ge\left(1-C\frac hH\right)\|s_H\|_{L^2(\Omega)}^2.
\end{equation*}
Hence the joint inf--sup condition holds for $h/H$ sufficiently small by \cref{Prop:RotationLifting}.
For $d=2$, one uniform refinement suffices by~\eqref{eq:planar-curl-rotation} and the stability of the $P_1$-iso-$P_2$/$P_1$ pair~\cite{BP:1979}.
\end{remark}

\subsection{A facet enrichment of the lowest-order Raviart--Thomas space}
\label{Subsec:FacetEnrichment}

We now seek to recover the rotation lifting~\eqref{eq:rotation-lifting} while retaining the piecewise constant displacement and rotation spaces $V_h$ and $Q_h$ in~\eqref{eq:scalar-vector-spaces} and~\eqref{eq:rotation-space}, respectively.
In view of \cref{Prop:BDMKernels,Prop:RTKernels}, we also require the enriched space to contain $q_h\mathsf I$ for every $q_h\in S_h^1$ before trace normalization.

Let $\mathcal F_h$ be the set of facets of $\mathcal T_h$, and let $\mathsf n_F$ be a fixed unit normal to $F\in\mathcal F_h$, outward on $\partial\Omega$.
On $F$, the tractions of the lowest-order Raviart--Thomas fields span $\mathbb P_0(F;\mathbb R^d)$, while those of $q_h\mathsf I$ span $\mathbb P_1(F)\mathsf n_F$.
The smallest traction space containing both is therefore
\begin{equation*}
    \mathbb P_0(F;\mathbb R^d)+\mathbb P_1(F)\mathsf n_F,
\end{equation*}
which has dimension $2d-1$ since the intersection is $\operatorname{span}\{\mathsf n_F\}$.
Accordingly, we retain the linear normal component of the Brezzi--Douglas--Marini traction and restrict its tangential component to constants.
This restriction differs from the reduction of the polynomial degree of the entire traction in~\cite{LS:2024}.
We define the facet-enriched Raviart--Thomas space by
\begin{equation}
\label{eq:facet-enriched-spaces}
\begin{aligned}
    \widehat\Sigma_h^{\mathrm E}
    &=\{\tau_h\in\widehat\Sigma_h^{\mathrm{BDM}}:
      (\mathsf I-\mathsf n_F\mathsf n_F^{\mathsf T})\tau_h \mathsf n_F\in\mathbb P_0(F;\mathbb R^d),\ F\in\mathcal F_h\},\\
    \Sigma_h^{\mathrm E}&=P_*\widehat\Sigma_h^{\mathrm E}.
\end{aligned}
\end{equation}

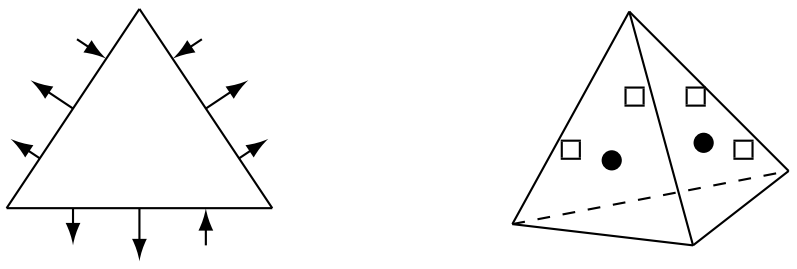
\begin{figure}
\centering
\begingroup
\normalcolor
\setlength{\unitlength}{1pt}
\subfloat[$d=2$ in~\eqref{eq:facet-enriched-spaces}]{%
    \begin{minipage}{0.23\linewidth}
    \centering
    \begin{picture}(80,60)(-15,-15)
        \ReferenceTriangle\ReferenceConstantTrace
        \put(12.5,0){\vector(0,-1){7}}%
        \put(37.5,-7){\vector(0,1){7}}%
        \put(6.25,9.375){\vector(-3,2){5.5}}%
        \put(13.25,31.79){\vector(3,-2){5.5}}%
        \put(43.75,9.375){\vector(3,2){5.5}}%
        \put(36.75,31.79){\vector(-3,-2){5.5}}%
    \end{picture}
    \end{minipage}%
}\quad
\subfloat[$d=3$ in~\eqref{eq:facet-enriched-spaces}]{%
    \begin{minipage}{0.23\linewidth}
    \centering
    \begin{picture}(80,60)(-15,-12)
        \Line(0,0)(34,-4)\Line(34,-4)(52,10)\Line(52,10)(22,40)\Line(22,40)(0,0)\Line(34,-4)(22,40)
        \Line(0.00,0.00)(2.36,0.45)\Line(4.73,0.91)(7.09,1.36)\Line(9.45,1.82)(11.82,2.27)\Line(14.18,2.73)(16.55,3.18)\Line(18.91,3.64)(21.27,4.09)\Line(23.64,4.55)(26.00,5.00)\Line(28.36,5.45)(30.73,5.91)\Line(33.09,6.36)(35.45,6.82)\Line(37.82,7.27)(40.18,7.73)\Line(42.55,8.18)(44.91,8.64)\Line(47.27,9.09)(49.64,9.55)
        \put(18.7,12){\circle*{3.8}}%
        \put(36,15.3){\circle*{3.8}}%
        \put(9.5,12.5){\framebox(3,3){}}\put(21.5,22.5){\framebox(3,3){}}%
        \put(42,12.5){\framebox(3,3){}}\put(33,22.5){\framebox(3,3){}}%
    \end{picture}
    \end{minipage}%
}
\endgroup
\caption{Degrees of freedom of the facet-enriched stress space.
The central arrow on each edge and the dot on each face denote the $d$ components of the first moment in~\eqref{eq:facet-moments}.
Each pair of short arrows in~(a) or square in~(b) denotes one additional degree of freedom from the second moment.
Only the two front faces of the tetrahedron are marked.}
\label{Fig:FacetElement}
\end{figure}

For $F\in\mathcal F_h$, let $\mathsf c_F$ and $h_F$ denote its centroid and diameter, respectively.
We denote the simplices sharing $F$ by $T_F^+$ and $T_F^-$, with $\mathsf n_F$ pointing out of $T_F^+$, and omit $T_F^-$ if $F\subset\partial\Omega$.
The following lemma identifies the functions added to the lowest-order Raviart--Thomas space and their degrees of freedom, illustrated in \cref{Fig:FacetElement}.

\begin{lemma}
\label{Lem:FacetFields}
The space $\widehat\Sigma_h^{\mathrm E}$ in~\eqref{eq:facet-enriched-spaces} has the following properties.
\begin{enumerate}[(a),beginpenalty=10000]
\item The following moments are unisolvent on each simplex $T$:
\begin{equation}
\label{eq:facet-moments}
    \int_F\tau_h \mathsf n_F\,ds,\quad
    \int_F(\mathsf n_F\cdot\tau_h \mathsf n_F)(\mathsf x-\mathsf c_F)\,ds,\quad F\subset\partial T.
\end{equation}
The two moments have $d$ and $d-1$ independent components, respectively.
\item For $\mathsf g\in\mathbb R^d$ with $\mathsf g\cdot \mathsf n_F=0$, let $\eta_{F,\mathsf g}$ have second moment $\mathsf g$ on $F$ in~\eqref{eq:facet-moments} and all other degrees of freedom zero.
Then $\operatorname{div}\eta_{F,\mathsf g}=0$, $\operatorname{supp}\eta_{F,\mathsf g}\subset\overline{T_F^+\cup T_F^-}$, and
\begin{equation}
\label{eq:face-field-moments}
    \int_{T_F^\pm}\eta_{F,\mathsf g}\,dx=\pm \mathsf n_F\mathsf g^{\mathsf T},\quad
    \|\eta_{F,\mathsf g}\|_{L^2(\Omega)}\eqsim h_F^{-\frac{d}{2}}\|\mathsf g\|_{\ell^2}.
\end{equation}
\item The space admits the direct sum decomposition
\begin{equation*}
    \widehat\Sigma_h^{\mathrm E}=\widehat\Sigma_h^{\mathrm{RT}}
       \oplus\operatorname{span}\{\eta_{F,\mathsf g}:F\in\mathcal F_h,\ \mathsf g\cdot \mathsf n_F=0\}.
\end{equation*}
For $d=2$, the functions associated with an edge $F=[\mathsf a,\mathsf b]$ are multiples of $\operatorname{curl}(\lambda_{\mathsf a}\lambda_{\mathsf b}\mathsf n_F)$, where $\lambda_{\mathsf a}$ and $\lambda_{\mathsf b}$ are the continuous piecewise linear nodal basis functions at its endpoints.
\end{enumerate}
\end{lemma}

\begin{proof}
The Brezzi--Douglas--Marini degrees of freedom determine the affine tractions independently on the facets of $T$~\cite{BBF:2013}.
Under the restriction in~\eqref{eq:facet-enriched-spaces}, the first moment in~\eqref{eq:facet-moments} determines the constant tangential component and the mean normal component.
The components of $\mathsf x-\mathsf c_F$ span the linear polynomials of zero mean on $F$, so the second moment determines the remaining part of the normal component.
This proves~(a) and the support property in~(b).

Since $\operatorname{div}\eta_{F,\mathsf g}$ is constant on each simplex and all its facet fluxes vanish, the divergence theorem gives $\operatorname{div}\eta_{F,\mathsf g}=0$.
Writing $\eta_{F,\mathsf g}\mathsf n_F=q_F \mathsf n_F$ on $F$, we obtain by integration by parts
\begin{equation*}
    \int_{T_F^\pm}\eta_{F,\mathsf g}\,dx
    =\pm \mathsf n_F\int_F q_F(\mathsf x-\mathsf c_F)^{\mathsf T}\,ds
    =\pm \mathsf n_F\mathsf g^{\mathsf T}.
\end{equation*}
Scaling the zero-mean linear polynomial $q_F$ on $F$ and the affine field on $T_F^\pm$ gives
\begin{equation*}
    \|\mathsf g\|_{\ell^2}\eqsim h_F^{\frac{d+1}{2}}\|q_F\|_{L^2(F)},\quad
    \|\eta_{F,\mathsf g}\|_{L^2(T_F^\pm)}\eqsim h_F^{\frac{1}{2}}\|q_F\|_{L^2(F)},
\end{equation*}
which proves~\eqref{eq:face-field-moments}.
The lowest-order Raviart--Thomas fields have constant tractions determined by the first moments in~\eqref{eq:facet-moments}, proving the direct sum in~(c).
For $d=2$, the traction of $\operatorname{curl}(\lambda_{\mathsf a}\lambda_{\mathsf b}\mathsf n_F)$ vanishes on all other edges and equals, up to sign, $\mathsf n_F$ times the tangential derivative of $\lambda_{\mathsf a}\lambda_{\mathsf b}$ on $F$.
This derivative is a nonzero linear polynomial of zero mean, which proves the last assertion.
\end{proof}

The added functions change the divergence kernel without changing the divergence image.
Moreover, the discrete deviatoric kernel coincides with that of the Brezzi--Douglas--Marini space; see \cref{Prop:FacetKernels}.

\begin{proposition}
\label{Prop:FacetKernels}
The divergence maps $\Sigma_h^{\mathrm E}$ in~\eqref{eq:facet-enriched-spaces} onto $V_h$ in~\eqref{eq:scalar-vector-spaces} with a uniformly bounded right inverse.
The divergence and deviatoric kernels are given by
\begin{align*}
    \mathcal N(\operatorname{div})
    &=P_*\left(\operatorname{curl}\widehat U_h^{\mathrm{RT}}
        \oplus\operatorname{span}\{\eta_{F,\mathsf g}:F\in\mathcal F_h,\ \mathsf g\cdot \mathsf n_F=0\}\right),\\
    \mathcal N(\operatorname{dev})
    &=\{P_*(q_h\mathsf I):q_h\in S_h^1\},
\end{align*}
where $\widehat U_h^{\mathrm{RT}}$ and $\eta_{F,\mathsf g}$ are defined in~\eqref{eq:curl-predecessor-spaces} and \cref{Lem:FacetFields}, respectively.
\end{proposition}

\begin{proof}
By \cref{Lem:FacetFields}, the divergence of a stress equals that of its Raviart--Thomas component.
The first two assertions follow from \cref{Prop:PseudostressStability} and the exact sequence~\eqref{eq:RT-exact-sequence}.
Since $q_h\mathsf I$ has zero tangential traction on each facet, the last assertion follows from $S_h^1\mathsf I\subset\widehat\Sigma_h^{\mathrm E}\subset\widehat\Sigma_h^{\mathrm{BDM}}$ and \cref{Prop:BDMKernels}.
\end{proof}

Unlike the element bubble curls in PEERS, the added functions in \cref{Lem:FacetFields} have nonzero skew averages on the adjacent simplices for $\mathsf g\ne0$, by~\eqref{eq:face-field-moments}.
We next show that the enriched divergence kernel can represent all piecewise constant rotations.

\begin{theorem}
\label{Thm:FacetStability}
Let $\mathcal T_h$ be shape regular and quasi-uniform.
For every $s_h\in Q_h$ in~\eqref{eq:rotation-space}, there exists $\tau_h\in\Sigma_h^{\mathrm E}$ in~\eqref{eq:facet-enriched-spaces} satisfying
\begin{equation*}
    \operatorname{div}\tau_h=0,\quad
    \operatorname{skw}_h\tau_h=s_h,\quad
    \|\tau_h\|_{L^2(\Omega)}\lesssim\|s_h\|_{L^2(\Omega)}.
\end{equation*}
Consequently, the triple $(\Sigma_h^{\mathrm E},V_h,Q_h)$ satisfies the joint inf--sup condition~\eqref{eq:elasticity-joint-infsup} uniformly in $h$.
\end{theorem}

\begin{proof}
Fix $s_h\in Q_h$.
By the equivalence between the inf--sup condition and the existence of a bounded right inverse~\cite{XZ:2003}, it suffices to prove
\begin{equation}
\label{eq:facet-rotation-bound}
    \|s_h\|_{L^2(\Omega)}\lesssim M(s_h),\quad
    M(s_h)=\sup_{\substack{\tau_h\in\Sigma_h^{\mathrm E},\\ \operatorname{div}\tau_h=0}}
    \frac{(\tau_h,s_h)_{L^2(\Omega)}}{\|\tau_h\|_{L^2(\Omega)}}.
\end{equation}
We first use the functions in \cref{Lem:FacetFields}(b) to estimate the jumps of $s_h \mathsf n_F$.
On each interior facet $F$, let $[s_h]_F=s_h|_{T_F^+}-s_h|_{T_F^-}$ and set $\mathsf g_F=-h_F|F|[s_h]_F\mathsf n_F$.
Since $s_h$ is skew-symmetric, $\mathsf g_F\cdot \mathsf n_F=0$.
For $\eta_h=P_*\sum_F\eta_{F,\mathsf g_F}$, we have $\operatorname{div}\eta_h=0$, and~\eqref{eq:face-field-moments} and bounded overlap give
\begin{equation*}
    \|\eta_h\|_{L^2(\Omega)}^2
    \lesssim\sum_F h_F\|[s_h]_F\mathsf n_F\|_{L^2(F)}^2
    =(\eta_h,s_h)_{L^2(\Omega)}
    \le M(s_h)\|\eta_h\|_{L^2(\Omega)},
\end{equation*}
where the sums run over the interior facets.

Let $\rho_h\in\widehat\Sigma_h^{\mathrm{RT}}$ have normal trace equal to the average of the two traces of $s_h \mathsf n_F$ on each interior facet and to $s_h \mathsf n_F$ on each boundary facet.
Since $s_h$ is constant on each simplex, scaling, quasi-uniformity, and the inverse estimate~\cite{BBF:2013,BS:2008} yield
\begin{equation}
\label{eq:facet-averaging}
    \|s_h-\rho_h\|_{L^2(\Omega)}^2+h^2\|\operatorname{div}\rho_h\|_{L^2(\Omega)}^2
    \lesssim\sum_F h_F\|[s_h]_F\mathsf n_F\|_{L^2(F)}^2
    \lesssim M(s_h)^2.
\end{equation}
To remove the divergence of $\rho_h$, let $\hat u\in H_0^1(\Omega;\mathbb R^d)$ solve $-\Delta\hat u=-\operatorname{div}\rho_h$ in $\Omega$.
By elliptic regularity on convex domains~\cite[Theorem~3.2.1.2]{Grisvard:1985}, $\|\hat u\|_{H^2(\Omega)}\lesssim\|\operatorname{div}\rho_h\|_{L^2(\Omega)}$.
The commuting property of the lowest-order Raviart--Thomas interpolant $I_h^{\mathrm{RT}}$ gives
\begin{equation*}
    \xi_h=P_*(\rho_h-I_h^{\mathrm{RT}}\nabla\hat u)
    \in\Sigma_h^{\mathrm{RT}}\subset\Sigma_h^{\mathrm E},\quad
    \operatorname{div}\xi_h=0.
\end{equation*}
Since $\hat u$ vanishes on $\partial\Omega$, we have $P_*(s_h-\nabla\hat u)=s_h-\nabla\hat u$ by~\eqref{eq:trace-normalization}.
The interpolation estimate~\cite{BBF:2013} and~\eqref{eq:facet-averaging} therefore give
\begin{equation}
\label{eq:facet-rotation-interpolation}
    \|s_h-\nabla\hat u-\xi_h\|_{L^2(\Omega)}
    \lesssim\|s_h-\rho_h\|_{L^2(\Omega)}+h\|\hat u\|_{H^2(\Omega)}
    \lesssim M(s_h).
\end{equation}
Integration by parts gives $(\xi_h,\nabla\hat u)_{L^2(\Omega)}=0$.
Hence, by~\eqref{eq:facet-rotation-interpolation},
\begin{equation*}
    \|\xi_h\|_{L^2(\Omega)}^2
    =(\xi_h,s_h)_{L^2(\Omega)}+(\xi_h,\xi_h-s_h+\nabla\hat u)_{L^2(\Omega)}
    \lesssim M(s_h)\|\xi_h\|_{L^2(\Omega)}.
\end{equation*}
Finally, choose $\tau\in\Sigma$ as in~\eqref{eq:continuous-rotation-lifting} with $\operatorname{skw}\tau=s_h$ and $\operatorname{div}\tau=0$.
Using~\eqref{eq:facet-rotation-interpolation} once more, we obtain
\begin{equation*}
    \|s_h\|_{L^2(\Omega)}^2
    =(\tau,s_h-\nabla\hat u)_{L^2(\Omega)}
    \lesssim\|s_h\|_{L^2(\Omega)}\left(M(s_h)+\|\xi_h\|_{L^2(\Omega)}\right)
    \lesssim\|s_h\|_{L^2(\Omega)}M(s_h).
\end{equation*}
This proves~\eqref{eq:facet-rotation-bound}, and \cref{Prop:RotationLifting,Prop:FacetKernels} give the joint inf--sup condition.
\end{proof}

Denoting cardinality by $\#$, we find that the facet-enriched triple has $(2d-1)\#\mathcal F_h+\frac{d(d+1)}{2}\#\mathcal T_h-1$ unknowns after trace normalization.
It uses $(d-1)^2$ fewer stress unknowns per facet than the lowest-order Brezzi--Douglas--Marini triple, with the same displacement and rotation spaces.
Let $\mathcal V_h$ be the vertex set.
Counting the degrees of freedom in~\eqref{eq:PEERS-spaces} and~\eqref{eq:facet-moments}, we find that the number of unknowns in PEERS exceeds that of the facet-enriched triple by
\begin{equation*}
    \begin{cases}
      \#\mathcal V_h-\#\mathcal F_h+\#\mathcal T_h=1,&d=2,\\
      3\#\mathcal V_h-2\#\mathcal F_h+6\#\mathcal T_h
        =3\#\mathcal V_h+2\#\mathcal T_h-\#\mathcal F_h^\partial>0,&d=3.
    \end{cases}
\end{equation*}
Here $\mathcal F_h^\partial$ and $\mathcal V_h^\partial$ denote the sets of boundary facets and boundary vertices, respectively.
We used Euler's formula in two dimensions and $\#\mathcal F_h^\partial=2\#\mathcal V_h^\partial-4$ for the boundary faces and vertices in three dimensions.

\subsection{Locking-free error estimates}

The stability results of \cref{Sec:Stability} and of this section do not involve $\lambda$.
The constraint liftings depend only on the finite element spaces, and the kernel coercivity noted at the beginning of \cref{Sec:Stability} holds uniformly in $\lambda$.
Indeed, by conformity, the estimate~\eqref{eq:dev-div-global} and the compliance formulas~\eqref{eq:elasticity-compliance} and~\eqref{eq:limiting-compliance} give
\begin{equation}
\label{eq:elasticity-kernel-coercivity}
    \|\tau_h\|_{H(\operatorname{div},\Omega)}^2=\|\tau_h\|_{L^2(\Omega)}^2\lesssim
    \|\operatorname{dev}\tau_h\|_{L^2(\Omega)}^2\le2\mu(\mathcal A_{\lambda,\mu}\tau_h,\tau_h)_{L^2(\Omega)},
\end{equation}
for $\tau_h\in\mathcal N(\operatorname{div})$, $\mu>0$, and $0\le\lambda\le\infty$, with an implicit constant independent of $h$, $\lambda$, and $\mu$. Conversely, the joint inf--sup condition is necessary for stability at any $\lambda$, as seen by testing the mixed form with trial functions $(0,v_h,s_h)$.
In particular, the lowest-order Raviart--Thomas system is singular for every $0\le\lambda\le\infty$ on the meshes of \cref{Ex:RTElasticityFailure}.
Indeed, by \cref{Ex:RTElasticityFailure}, the functional $\tau_h\mapsto-(\operatorname{skw}_h\tau_h,s_h)_{L^2(\Omega)}$ with $s_h$ in~\eqref{eq:RT-checkerboard-rotation} vanishes on $\mathcal N(\operatorname{div})$.
Hence it equals $\tau_h\mapsto(\operatorname{div}\tau_h,v_h)_{L^2(\Omega)}$ for some $v_h\in V_h$, and $(0,v_h,s_h)$ is a nonzero element of the kernel of the system.

\begin{proposition}
\label{Prop:ElasticityLocking}
Fix $\mu>0$. For $0\le\lambda\le\infty$, let $(\sigma,u,r)$
solve~\eqref{eq:weak-elasticity}, with the limiting
compliance~\eqref{eq:limiting-compliance} at $\lambda=\infty$.
Let $(\sigma_h,u_h,r_h)$ be its conforming Galerkin approximation
using one of the following triples:
\begin{equation*}
    (\Sigma_h^{\mathrm{BDM}},V_h,Q_h), \quad
    (\Sigma_h^{\mathrm{RT},1},V_h^1,Q_h), \quad
    (\Sigma_h^{\mathrm{PEERS}}, V_h,Q_h^{\mathrm{PEERS}}), \quad
    (\Sigma_h^{\mathrm E},V_h,Q_h).
\end{equation*}
For the facet-enriched triple, assume the mesh conditions of
\cref{Thm:FacetStability}.
Then the quasi-optimal error estimate~\eqref{eq:elasticity-quasi-optimal}
holds with a constant independent of $h$ and $\lambda$.
\end{proposition}

\begin{proof}
By \cref{Prop:RotationLifting,Prop:EnrichedRTKernels}, the first two
triples admit the same bounded rotation lifting.
For PEERS and the facet enrichment, the corresponding liftings are
given by \cref{Prop:PEERSLifting,Thm:FacetStability}, respectively.
Together with the bounded divergence liftings, these give the joint
inf--sup condition uniformly in $h$ and independently of $\lambda$.
On $\mathcal N(\operatorname{div})\cap\mathcal N(\operatorname{skw}_h)$,
\eqref{eq:elasticity-kernel-coercivity} gives coercivity uniformly in
$h$ and $\lambda$ for fixed $\mu$. The $L^2(\Omega)$ operator norm of
$\mathcal A_{\lambda,\mu}$ is at most $1/(2\mu)$.
The mixed Galerkin estimate~\cite{BBF:2013} therefore gives
\eqref{eq:elasticity-quasi-optimal} with a constant independent of
$h$ and $\lambda$.
\end{proof}

In particular, PEERS is locking-free although its discrete deviatoric kernel is trivial by \cref{Prop:PEERSKernels}.
Unlike the Brezzi--Douglas--Marini, order-one Raviart--Thomas, and facet-enriched triples, PEERS cannot represent nonzero stresses in the limiting compliance kernel exactly.
The joint inf--sup condition depends only on the bounded divergence lifting and on whether rotations can be lifted within the discrete divergence kernel, as shown in \cref{Prop:RotationLifting}.
Coercivity of the limiting compliance on the joint constraint kernel follows from the continuous deviatoric--divergence estimate~\eqref{eq:dev-div-global} by conformity and does not require the discrete deviatoric kernel to approximate the continuous one.

\section{Augmented mixed systems and a common stress problem}
\label{Sec:CommonStress}

The preceding sections have examined how the discrete divergence and symmetry kernels affect mixed stability and how deviatoric coercivity yields locking-free approximation.
In the remainder of the paper, we investigate how the discrete deviatoric kernel affects the effectiveness of the multigrid smoother and hence the robustness of multigrid convergence.

We first present augmented Lagrangian systems and block diagonal preconditioners for weakly symmetric elasticity~\eqref{eq:weak-elasticity} and pseudostress Stokes~\eqref{eq:pseudostress-mixed}.
We show that constructing an optimal preconditioner for either augmented system reduces to solving a common SPD stress problem.
Throughout this section, implicit constants are independent of $h$ and of the physical and augmentation parameters in the ranges stated in each result.

\subsection{Augmented elasticity system}

Let $(\Sigma_h,V_h,Q_h)$ be one of the stable triples in \cref{Prop:ElasticityLocking}, and let $f_h$ be the $L^2(\Omega)$-projection of $f$ onto $V_h$.
We use an augmented Lagrangian formulation~\cite{FG:1983} in which only the force equilibrium equation~\eqref{eq:elasticity-equilibrium} is augmented.
The stress operator $A_{\mathrm{el}}\colon\Sigma_h\to\Sigma_h$ is defined, for $\eta>0$, by
\begin{equation}
\label{eq:elasticity-augmented-form}
    (A_{\mathrm{el}}\sigma_h,\tau_h)_{L^2(\Omega)}
    =(\mathcal A_{\lambda,\mu}\sigma_h,\tau_h)_{L^2(\Omega)}
      +\eta(\operatorname{div}\sigma_h,\operatorname{div}\tau_h)_{L^2(\Omega)},
    \quad\sigma_h,\tau_h\in\Sigma_h.
\end{equation}
The augmented discrete problem is written as
\begin{equation}
\label{eq:elasticity-augmented-system}
    \begin{bmatrix}
    A_{\mathrm{el}}&\operatorname{div}^t&\operatorname{skw}_h^t\\
    \operatorname{div}&0&0\\
    \operatorname{skw}_h&0&0
    \end{bmatrix}
    \begin{bmatrix}\sigma_h\\u_h\\r_h\end{bmatrix}
    =\begin{bmatrix}\eta\operatorname{div}^tf_h\\f_h\\0\end{bmatrix}.
\end{equation}
System~\eqref{eq:elasticity-augmented-system} has the same solution as the conforming discretization of~\eqref{eq:weak-elasticity}.

We present block diagonal preconditioning for~\eqref{eq:elasticity-augmented-system}, following the strategy of~\cite{BLMW:2017}.
Eliminating the stress from~\eqref{eq:elasticity-augmented-system} gives the Schur complement on $V_h\times Q_h$:
\begin{equation}
\label{eq:elasticity-multiplier-schur}
    S_\eta=
    \begin{bmatrix}\operatorname{div}\\\operatorname{skw}_h\end{bmatrix}
    A_{\mathrm{el}}^{-1}
    \begin{bmatrix}\operatorname{div}^t&\operatorname{skw}_h^t\end{bmatrix}.
\end{equation}
The following proposition establishes a useful property of $S_{\eta}$.

\begin{proposition}
\label{Prop:ElasticitySchur}
For each stable triple in \cref{Prop:ElasticityLocking}, the Schur complement~\eqref{eq:elasticity-multiplier-schur} satisfies
\begin{equation*}
    (S_\eta(v_h,s_h),(v_h,s_h))_{L^2(\Omega)}
    \eqsim\eta^{-1}\|v_h\|_{L^2(\Omega)}^2+2\mu\|s_h\|_{L^2(\Omega)}^2,
    \quad(v_h,s_h)\in V_h\times Q_h,
\end{equation*}
uniformly in $h$, $\mu>0$, $0\le\lambda\le\infty$, and $\eta\ge(2\mu)^{-1}$.
\end{proposition}

\begin{proof}
The minimum energy characterization of a Schur complement inverse~(see, e.g.,~\cite[Lemma~2.1]{Park:2025}) gives
\begin{equation}
\label{eq:elasticity-schur-inverse}
    (S_\eta^{-1}(v_h,s_h),(v_h,s_h))_{L^2(\Omega)}
    =\inf_{\substack{\tau_h\in\Sigma_h,\\ \operatorname{div}\tau_h=v_h,\ \operatorname{skw}_h\tau_h=s_h}}
       (A_{\mathrm{el}}\tau_h,\tau_h)_{L^2(\Omega)}.
\end{equation}
For every admissible $\tau_h$, the compliance formula~\eqref{eq:elasticity-compliance} and the $L^2(\Omega)$-contractivity of the projected skew operator give
\begin{equation}
\label{eq:elasticity-schur-energy-lower}
\scalebox{0.95}{$\displaystyle
    (A_{\mathrm{el}}\tau_h,\tau_h)_{L^2(\Omega)}
    \ge\eta\|v_h\|_{L^2(\Omega)}^2  + \frac1{2\mu} \|\operatorname{dev}\tau_h\|_{L^2(\Omega)}^2
    \ge\eta\|v_h\|_{L^2(\Omega)}^2
       +\frac1{2\mu}\|s_h\|_{L^2(\Omega)}^2.
$}
\end{equation}
Here we used $\operatorname{skw}_h\tau_h=s_h$ and $\operatorname{skw}\tau_h=\operatorname{skw}(\operatorname{dev}\tau_h)$.
Conversely, the joint lifting in \cref{Prop:RotationLifting} provides an admissible stress satisfying
\begin{equation}
\label{eq:elasticity-schur-lifting}
    \|\tau_h\|_{H(\operatorname{div},\Omega)}^2
    \lesssim\|v_h\|_{L^2(\Omega)}^2+\|s_h\|_{L^2(\Omega)}^2.
\end{equation}
Using~\eqref{eq:elasticity-schur-lifting} and the upper bound $\mathcal A_{\lambda,\mu}\le(2\mu)^{-1}I$ from~\eqref{eq:elasticity-compliance}, we obtain
\begin{equation}
\label{eq:elasticity-schur-energy-upper}
\begin{aligned}
    (A_{\mathrm{el}}\tau_h,\tau_h)_{L^2(\Omega)}
    &\le\eta\|v_h\|_{L^2(\Omega)}^2
       +\frac1{2\mu}\|\tau_h\|_{L^2(\Omega)}^2\\
    &\lesssim\left(\eta+\frac1{2\mu}\right)\|v_h\|_{L^2(\Omega)}^2
       +\frac1{2\mu}\|s_h\|_{L^2(\Omega)}^2\\
    &\lesssim\eta\|v_h\|_{L^2(\Omega)}^2
       +\frac1{2\mu}\|s_h\|_{L^2(\Omega)}^2,
\end{aligned}
\end{equation}
where the last inequality uses $\eta\ge(2\mu)^{-1}$.
By~\eqref{eq:elasticity-schur-inverse}, the bounds~\eqref{eq:elasticity-schur-energy-lower} and~\eqref{eq:elasticity-schur-energy-upper} give a spectral equivalence for $S_\eta^{-1}$, whose inversion proves the assertion.
\end{proof}

Combining \cref{Prop:ElasticitySchur} with the block diagonal preconditioning estimates of~\cite{BLMW:2017,MW:2011} gives the following theorem.

\begin{theorem}
\label{Thm:ElasticityBlockPreconditioner}
Let $(\Sigma_h,V_h,Q_h)$ be a stable triple from \cref{Prop:ElasticityLocking}, and let $A_{\mathrm{el}}$ be the stress operator defined in~\eqref{eq:elasticity-augmented-form}.
The block diagonal preconditioner
\begin{equation*}
    P_{\mathrm{el}}
    =\operatorname{diag}\left(A_{\mathrm{el}}^{-1},\eta I_{V_h},\frac1{2\mu}I_{Q_h}\right)
\end{equation*}
for~\eqref{eq:elasticity-augmented-system} gives a preconditioned spectrum in $[-C,-c]\cup[c,C]$, where $I_{V_h}$ and $I_{Q_h}$ denote the identity operators on $V_h$ and $Q_h$, respectively.
Here $c,C>0$ are independent of $h$, $\mu$, $\lambda$, and $\eta$ for $\mu>0$, $0\le\lambda\le\infty$, and $\eta\ge(2\mu)^{-1}$.
\end{theorem}

\subsection{Augmented pseudostress Stokes system}

Let $(\Sigma_h,V_h)$ be any pair satisfying \cref{Prop:PseudostressStability}.
For $\gamma>0$, we define the augmented stress operator $A_\gamma\colon\Sigma_h\to\Sigma_h$ by
\begin{equation}
\label{eq:Stokes-augmented-form}
    (A_\gamma\sigma_h,\tau_h)_{L^2(\Omega)}
    =(\operatorname{dev}\sigma_h,\operatorname{dev}\tau_h)_{L^2(\Omega)}
      +\gamma(\operatorname{div}\sigma_h,\operatorname{div}\tau_h)_{L^2(\Omega)},
    \quad\sigma_h,\tau_h\in\Sigma_h.
\end{equation}
Let $f_h$ be the $L^2(\Omega)$-projection of $f$ onto $V_h$.
Augmenting the divergence equation in~\eqref{eq:pseudostress-mixed} gives the discrete system
\begin{equation}
\label{eq:pseudostress-augmented-system}
    \begin{bmatrix}A_\gamma&\operatorname{div}^t\\\operatorname{div}&0\end{bmatrix}
    \begin{bmatrix}\sigma_h\\u_h\end{bmatrix}
    =\begin{bmatrix}\gamma\operatorname{div}^tf_h\\f_h\end{bmatrix}.
\end{equation}
System~\eqref{eq:pseudostress-augmented-system} has the same solution as the conforming discretization of~\eqref{eq:pseudostress-mixed}.

The following estimate follows in the same manner as \cref{Prop:ElasticitySchur}, using the bounded divergence lifting in \cref{Prop:PseudostressStability} and $\gamma\ge1$.

\begin{proposition}
\label{Prop:StokesSchur}
For each pair satisfying the assumptions of \cref{Prop:PseudostressStability}, the Schur complement formed with the augmented stress operator~\eqref{eq:Stokes-augmented-form} satisfies
\begin{equation*}
    (\operatorname{div}A_\gamma^{-1}\operatorname{div}^tv_h,v_h)_{L^2(\Omega)}
    \eqsim\gamma^{-1}\|v_h\|_{L^2(\Omega)}^2,\quad v_h\in V_h,
\end{equation*}
uniformly in $h$ and $\gamma\ge1$.
\end{proposition}

Applying the block diagonal preconditioning estimates of~\cite{MW:2011} with \cref{Prop:StokesSchur} gives the following theorem.

\begin{theorem}
\label{Thm:StokesBlockPreconditioner}
Let $(\Sigma_h,V_h)$ satisfy the assumptions of \cref{Prop:PseudostressStability}, and let $A_\gamma$ be the stress operator defined in~\eqref{eq:Stokes-augmented-form}.
The block diagonal preconditioner
\begin{equation*}
    P_{\mathrm{Stokes}}=\operatorname{diag}(A_\gamma^{-1},\gamma I_{V_h})
\end{equation*}
for~\eqref{eq:pseudostress-augmented-system} gives a preconditioned spectrum in $[-C,-c]\cup[c,C]$, where $I_{V_h}$ denotes the identity operator on $V_h$.
Here $c,C>0$ are independent of $h$ and $\gamma\ge1$.
\end{theorem}

\begin{remark}
\label[remark]{Rem:PracticalBlockPreconditioners}
The spectral bounds in \cref{Thm:ElasticityBlockPreconditioner,Thm:StokesBlockPreconditioner} remain uniform if the inverse stress blocks are replaced by uniformly spectrally equivalent SPD approximations~\cite{HPW:2026,MW:2011}.
Let $\mathsf A_{\mathrm{el}}$ and $\mathsf A_\gamma$ be the Galerkin matrices of the bilinear forms in~\eqref{eq:elasticity-augmented-form} and~\eqref{eq:Stokes-augmented-form}, respectively, and let $\mathsf M_V$ and $\mathsf M_Q$ be the $L^2(\Omega)$-mass matrices on $V_h$ and $Q_h$, respectively.
In coefficient form, the corresponding preconditioners for the Galerkin matrices of~\eqref{eq:elasticity-augmented-system} and~\eqref{eq:pseudostress-augmented-system} are given by
\begin{equation*}
    \mathsf P_{\mathrm{el}}=\operatorname{diag}\left(\mathsf A_{\mathrm{el}}^{-1},\eta\mathsf M_V^{-1},\frac1{2\mu}\mathsf M_Q^{-1}\right),\quad
    \mathsf P_{\mathrm{Stokes}}=\operatorname{diag}(\mathsf A_\gamma^{-1},\gamma\mathsf M_V^{-1}).
\end{equation*}
For the multiplier spaces used here, the mass matrices can also be replaced by uniformly spectrally equivalent positive diagonal matrices obtained by mass lumping~\cite{HPW:2026}.
The resulting block preconditioners remain SPD and can be used with MINRES.
\end{remark}

\subsection{The common stress problem}

The operator $A_\gamma$ defined in~\eqref{eq:Stokes-augmented-form} has the energy norm
\begin{equation}
\label{eq:pseudostress-discrete-problem}
    \|\tau_h\|_{A_\gamma}^2=\|\operatorname{dev}\tau_h\|_{L^2(\Omega)}^2+\gamma\|\operatorname{div}\tau_h\|_{L^2(\Omega)}^2,\quad \tau_h\in\Sigma_h,\quad\gamma>0.
\end{equation}
The trivial intersection in~\eqref{eq:continuous-kernel-relations} makes $A_\gamma$ SPD on every conforming stress space.

For elasticity, set $\gamma=2\mu\eta\ge1$.
The compliance formula~\eqref{eq:elasticity-compliance}, the augmented form~\eqref{eq:elasticity-augmented-form}, and the deviatoric--divergence estimate~\eqref{eq:dev-div-global} give the uniform spectral equivalence
\begin{equation}
\label{eq:elasticity-common-equivalence}
    \|\tau_h\|_{A_\gamma}^2
    \le2\mu(A_{\mathrm{el}}\tau_h,\tau_h)_{L^2(\Omega)}
    \lesssim\|\tau_h\|_{A_\gamma}^2,
    \quad\tau_h\in\Sigma_h,\quad0\le\lambda\le\infty.
\end{equation}
In view of \cref{Rem:PracticalBlockPreconditioners}, both block preconditioners require a uniformly spectrally equivalent SPD approximation of $A_\gamma^{-1}$.
We thus consider the common stress problem
\begin{equation}
\label{eq:common-stress-problem}
    A_\gamma\sigma_h=f_h,\quad f_h\in\Sigma_h,
\end{equation}
and analyze its multigrid solver for every $\gamma>0$.
Note that $A_\gamma$ discretizes the sum of the deviatoric and divergence forms, both of which are singular on $\Sigma$.

\section{Subspace correction methods for sums of two singular operators}
\label{Sec:SubspaceCorrection}

In this section, we summarize subspace correction methods~\cite{Xu:1992} and their convergence characterizations~\cite{XZ:2002}, and derive parameter-uniform estimates for a sum of two singular operators.

\subsection{Subspace correction methods}

Let $V$ be a finite-dimensional real vector space equipped with an inner product $(\cdot,\cdot)$, and let $A\colon V\to V$ be SPD.
As a model problem, we consider the linear system
\begin{equation}
\label{eq:spd-linear-problem}
    Au=f,\quad f\in V.
\end{equation}
We assume that the following space decomposition holds:
\begin{equation}
\label{eq:space-decomposition}
    V=\sum_{j=1}^JV_j.
\end{equation}
Let $Q_j\colon V\to V_j$ and $P_j\colon V\to V_j$ be the orthogonal projections with respect to $(\cdot,\cdot)$ and $(\cdot,\cdot)_A$, respectively.
We define $A_j\colon V_j\to V_j$ by $A_jv_j=Q_jAv_j$ for $v_j\in V_j$.
The local correction on $V_j$ gives the update
\begin{equation*}
    u^{\mathrm{new}}=u^{\mathrm{old}}+A_j^{-1}Q_j(f-Au^{\mathrm{old}}).
\end{equation*}

Adding the local corrections in parallel gives the SPD preconditioner
\begin{equation}
\label{eq:PSC-operator}
    B_{\mathrm{PSC}}=\sum_{j=1}^JA_j^{-1}Q_j\colon V\to V.
\end{equation}
We recall the variational characterization of this preconditioner from~\cite{Brenner:2013,XZ:2002}.

\begin{proposition}
\label{Prop:PSC}
The parallel subspace correction preconditioner $B_{\mathrm{PSC}}\colon V\to V$ defined in~\eqref{eq:PSC-operator} satisfies
\begin{equation*}
    (B_{\mathrm{PSC}}^{-1}v,v)
    =\inf_{\substack{v_j\in V_j,\\ \sum_jv_j=v}}
       \sum_{j=1}^J\|v_j\|_A^2,\quad v\in V.
\end{equation*}
\end{proposition}

The successive subspace correction operator $B_{\mathrm{SSC}}\colon V\to V$ is defined by
\begin{equation}
\label{eq:SSC-operator}
    I-B_{\mathrm{SSC}}A=(I-P_J)\cdots(I-P_1).
\end{equation}
The convergence rate is characterized by the Xu--Zikatanov identity~\cite{XZ:2002}, stated in \cref{Prop:XZ}.

\begin{proposition}[Xu--Zikatanov identity]
\label{Prop:XZ}
The successive subspace correction operator $B_{\mathrm{SSC}}\colon V\to V$ defined in~\eqref{eq:SSC-operator} satisfies
\begin{equation*}
    \|I-B_{\mathrm{SSC}}A\|_A^2=1-\frac1{c},\quad
    c=\sup_{\substack{v\in V,\\ \|v\|_A=1}}
       \inf_{\substack{v_j\in V_j,\\ \sum_jv_j=v}}
       \sum_{i=1}^J\|P_iv_i^{\succeq}\|_A^2,
\end{equation*}
where the ordered tails $v_i^{\succeq}$ are defined in~\eqref{eq:abstract-ordered-tails}.
\end{proposition}

Note that the projected ordered tails in \cref{Prop:XZ} satisfy the following bounds by the argument in~\cite[proof of Lemma~4.6]{XZ:2017}:
\begin{equation}
\label{eq:local-energy-tail-bound}
    \max\left\{\frac{1}{4}\sum_{j=1}^J\|v_j\|_A^2,\ \|v\|_A^2\right\}
    \le\sum_{j=1}^J\|P_jv_j^{\succeq}\|_A^2,\quad v=\sum_{j=1}^Jv_j,\quad v_j\in V_j.
\end{equation}

\subsection{Estimates under kernel decomposition}

We assume that the operator $A$ in~\eqref{eq:spd-linear-problem} is given by
\begin{equation}
\label{eq:singular-sum-operator}
    A=A_1+\gamma A_2,\quad\gamma>0,
\end{equation}
where $A_1,A_2\colon V\to V$ are semi-SPD operators satisfying
\begin{equation}
\label{eq:singular-sum-kernel-intersection}
    \mathcal N(A_1)\cap\mathcal N(A_2)=\{0\}.
\end{equation}
To obtain estimates independent of $\gamma$, we distinguish the two kernels and their common complement.
We define the global and local null spaces by
\begin{equation}
\label{kernels}
    \mathcal N_m=\mathcal N(A_m),\quad
    \mathcal N_{m,j}=V_j\cap\mathcal N_m,
    \quad m=1,2.
\end{equation}
We impose the following kernel decomposition assumption~\cite{LP:2025,LWXZ:2007,WZ:2014}.

\begin{assumption}
\label[assumption]{Ass:KernelDecomposition}
The space decomposition~\eqref{eq:space-decomposition} and kernels~\eqref{kernels} satisfy
\begin{equation}
\label{eq:kernel-decompositions}
    \mathcal N_1=\sum_{j=1}^J\mathcal N_{1,j},\quad
    \mathcal N_2=\sum_{j=1}^J\mathcal N_{2,j}.
\end{equation}
\end{assumption}

Let $W$ be the $(A_1+A_2)$-orthogonal complement of $\mathcal N_1+\mathcal N_2$.
Since $\mathcal N_1\cap\mathcal N_2=\{0\}$, each $v\in V$ admits a unique decomposition of the form
\begin{equation}
\label{eq:singular-sum-decomposition}
    v=w+\phi_1+\phi_2,\quad w\in W,\quad
    \phi_1\in\mathcal N_1,\quad\phi_2\in\mathcal N_2.
\end{equation}
This decomposition is $A$-orthogonal for every $\gamma>0$ and satisfies (cf.~\cite[Lemma~4.5]{LWXZ:2007})
\begin{equation}
\label{eq:singular-sum-energy}
    \|v\|_A^2
    =|w|_{A_1}^2+\gamma|w|_{A_2}^2
      +\gamma|\phi_1|_{A_2}^2+|\phi_2|_{A_1}^2.
\end{equation}
Both seminorms are norms on $W$, and $|\cdot|_{A_2}$ and $|\cdot|_{A_1}$ are norms on $\mathcal N_1$ and $\mathcal N_2$, respectively.
For $m=1,2$, let $P_{m,j}\colon V\to V_j$ be an $A_m$-orthogonal projection onto $V_j$, unique modulo $\mathcal N_{m,j}$.
Thus $|P_{m,j}v|_{A_m}$ is well defined.

We first give the estimate for the parallel method.
Its proof follows an argument similar to that in~\cite{LP:2025} and is provided in \cref{App:SubspaceCorrection}.

\begin{theorem}
\label{Thm:PSC}
Let $A$ be given by~\eqref{eq:singular-sum-operator}, with $A_1,A_2$ satisfying~\eqref{eq:singular-sum-kernel-intersection}.
Under \cref{Ass:KernelDecomposition}, the parallel subspace correction preconditioner $B_{\mathrm{PSC}}\colon V\to V$ defined in~\eqref{eq:PSC-operator} satisfies
\begin{equation*}
    \lambda_{\min}(B_{\mathrm{PSC}}A)
    \ge\frac{1}{2\max\{C_1,C_2,C_3\}},\quad
    \lambda_{\max}(B_{\mathrm{PSC}}A)
    \le2\max\{\mu_1,\mu_2,\mu_3\},
\end{equation*}
where the constants are defined by
\begin{equation*}
\scalebox{0.87}{$\displaystyle
\begin{aligned}
    C_1
    &=\sup_{w\in W}
      \inf_{\substack{w_j\in V_j,\\ \sum_jw_j=w}}\max_{m=1,2}
      \frac{\sum_{j=1}^J|w_j|_{A_m}^2}{|w|_{A_m}^2},
    &\quad \mu_1
    &=\sup_{w\in W}\max_{m=1,2}
      \frac{\sum_{j=1}^J|P_{m,j}w|_{A_m}^2}{|w|_{A_m}^2},\\
    C_2
    &=\sup_{\phi_1\in\mathcal N_1}
      \inf_{\substack{\phi_{1,j}\in\mathcal N_{1,j},\\ \sum_j\phi_{1,j}=\phi_1}}
      \frac{\sum_{j=1}^J|\phi_{1,j}|_{A_2}^2}{|\phi_1|_{A_2}^2},
    &\quad \mu_2
    &=\sup_{\phi_1\in\mathcal N_1}
      \frac{\sum_{j=1}^J|P_{2,j}\phi_1|_{A_2}^2}{|\phi_1|_{A_2}^2},\\
    C_3
    &=\sup_{\phi_2\in\mathcal N_2}
      \inf_{\substack{\phi_{2,j}\in\mathcal N_{2,j},\\ \sum_j\phi_{2,j}=\phi_2}}
      \frac{\sum_{j=1}^J|\phi_{2,j}|_{A_1}^2}{|\phi_2|_{A_1}^2},
    &\quad \mu_3
    &=\sup_{\phi_2\in\mathcal N_2}
      \frac{\sum_{j=1}^J|P_{1,j}\phi_2|_{A_1}^2}{|\phi_2|_{A_1}^2}.
\end{aligned}
$}
\end{equation*}
\end{theorem}

The corresponding estimate for the successive method uses the projected ordered tails.
Its proof follows the ideas in~\cite{LWXZ:2007} and is provided in \cref{App:SubspaceCorrection}.

\begin{theorem}
\label{Thm:SSC}
Let $A$ be given by~\eqref{eq:singular-sum-operator}, with $A_1,A_2$ satisfying~\eqref{eq:singular-sum-kernel-intersection}.
Under \cref{Ass:KernelDecomposition}, the successive subspace correction operator $B_{\mathrm{SSC}}\colon V\to V$ defined in~\eqref{eq:SSC-operator} satisfies
\begin{equation*}
    \|I-B_{\mathrm{SSC}}A\|_A^2
    \le1-\frac{1}{2\max\{C_1,C_2,C_3\}},
\end{equation*}
where the constants are defined by
\begin{equation*}
\begin{aligned}
    C_1
    &=\sup_{w\in W}
      \inf_{\substack{w_j\in V_j,\\ \sum_jw_j=w}}\max_{m=1,2}
      \frac{\sum_{i=1}^J|P_{m,i}w_i^{\succeq}|_{A_m}^2}{|w|_{A_m}^2},\\
    C_2
    &=\sup_{\phi_1\in\mathcal N_1}
      \inf_{\substack{\phi_{1,j}\in\mathcal N_{1,j},\\ \sum_j\phi_{1,j}=\phi_1}}
      \frac{\sum_{i=1}^J|P_{2,i}\phi_{1,i}^{\succeq}|_{A_2}^2}{|\phi_1|_{A_2}^2},\\
    C_3
    &=\sup_{\phi_2\in\mathcal N_2}
      \inf_{\substack{\phi_{2,j}\in\mathcal N_{2,j},\\ \sum_j\phi_{2,j}=\phi_2}}
      \frac{\sum_{i=1}^J|P_{1,i}\phi_{2,i}^{\succeq}|_{A_1}^2}{|\phi_2|_{A_1}^2}.
\end{aligned}
\end{equation*}
\end{theorem}

\begin{remark}
\label[remark]{Rem:CommonDecomposition}
The maximum over $m=1,2$ is inside the infimum in the definition of $C_1$ in \cref{Thm:PSC,Thm:SSC}.
Thus the same decomposition $w=\sum_{j=1}^Jw_j$ must control both $|\cdot|_{A_1}$ and $|\cdot|_{A_2}$.
For the successive method, the estimates involve the projected ordered tails.
\end{remark}

\subsection{Necessity of the kernel decompositions}

The kernel decompositions~\eqref{eq:kernel-decompositions} are also necessary for either method to admit estimates independent of $\gamma$, as stated in \cref{Prop:KernelNecessity}.
The proof is given in \cref{App:SubspaceCorrection}.

\begin{proposition}
\label{Prop:KernelNecessity}
Let $A$ be given by~\eqref{eq:singular-sum-operator}, with $A_1,A_2$ satisfying~\eqref{eq:singular-sum-kernel-intersection}.
Let $B_{\mathrm{PSC}}$ and $B_{\mathrm{SSC}}$ be defined in~\eqref{eq:PSC-operator} and~\eqref{eq:SSC-operator}, respectively.
If the first equality in~\eqref{eq:kernel-decompositions} fails, then we have
\begin{equation*}
    \lambda_{\min}(B_{\mathrm{PSC}}A)\le C\gamma,\quad
    \|I-B_{\mathrm{SSC}}A\|_A^2\ge1-C\gamma.
\end{equation*}
If the second equality fails, the same estimates hold with $\gamma$ replaced by $\gamma^{-1}$.
The constant $C$ depends only on the fixed operators and spaces.
\end{proposition}

\section{Uniform convergence of multigrid methods}
\label{Sec:BDM}

Using the results in \cref{Sec:SubspaceCorrection}, we now investigate how the discrete deviatoric kernel affects multigrid convergence for the stress problem~\eqref{eq:common-stress-problem}.
We consider three discretizations: the Brezzi--Douglas--Marini space~\eqref{eq:BDM-discrete-spaces}, the order-one Raviart--Thomas space~\eqref{eq:RT-enriched-spaces}, and the facet-enriched space~\eqref{eq:facet-enriched-spaces}.
All three have the same discrete deviatoric kernel.
We prove uniform convergence in $\gamma$, $h$, and $J$ by constructing decompositions that preserve both kernels and control the two seminorms simultaneously.
Throughout this section, \cref{Sec:RT}, and \cref{App:OrderedTails}, implicit constants are independent of $\gamma>0$, the mesh size $h$, the number of levels $J$, and the level and patch indices.

\subsection{Multilevel patch corrections}
\label{Subsec:Multigrid}

Let $\mathcal T_1,\ldots,\mathcal T_J$ be a nested sequence of shape regular and quasi-uniform simplicial meshes of $\Omega$ with $\mathcal T_J=\mathcal T_h$.
We fix the coarsest triangulation $\mathcal T_1$.
Let $h_j$ be the mesh size of $\mathcal T_j$, so that $h=h_J$.
We assume that the shape regularity constants are uniform and that the mesh sizes satisfy
\begin{equation}
\label{eq:mesh-sizes}
    h_j\eqsim 2^{1-j}h_1,\quad 1\le j\le J.
\end{equation}

On each $\mathcal T_j$, $1\le j\le J$, we use the same element as on $\mathcal T_h$.
In the notation of~\eqref{eq:unnormalized-stress-spaces}, \eqref{eq:RT-enriched-spaces}, and~\eqref{eq:facet-enriched-spaces}, the level spaces are given by
\begin{equation}
\label{eq:stress-hierarchies}
    \widehat\Sigma_j=
    \begin{cases}
        \widehat\Sigma_j^{\mathrm{BDM}},&\Sigma_h=\Sigma_h^{\mathrm{BDM}},\\
        \widehat\Sigma_j^{\mathrm{RT},1},&\Sigma_h=\Sigma_h^{\mathrm{RT},1},\\
        \widehat\Sigma_j^{\mathrm E},&\Sigma_h=\Sigma_h^{\mathrm E}.
    \end{cases}
\end{equation}
The first two families are nested.
For the third family, the tangential traction need not be constant on a new facet of a refined simplex.
In this case, we transfer each level directly to $\mathcal T_h$ by matching the moments~\eqref{eq:facet-moments} on the fine facets.

For the facet enrichment, let $I_j$ be the interpolation operator defined by the moments~\eqref{eq:facet-moments} on $\mathcal T_j$:
\begin{equation}
\label{eq:facet-map}
    I_j\colon\widehat\Sigma_j^{\mathrm{BDM}}\to\widehat\Sigma_j^{\mathrm E},\quad 1\le j\le J.
\end{equation}
For the first two families, we set $I_j=I$ on $\widehat\Sigma_j$.
In all three cases, we write $I_h=I_J$.
The intergrid transfer from $\widehat\Sigma_j$ to $\widehat\Sigma_J$ is given by $I_h$ applied to the restriction of the level-$j$ field to the fine simplices.
For the facet enrichment, $I_h$ preserves the entire traction on each facet of $\mathcal T_j$, since its tangential part is constant and its normal part is linear there.
Thus the transfer is injective by \cref{Lem:FacetFields}.

Each $I_j$ preserves support on unions of simplices of $\mathcal T_j$ and reproduces $q_j\mathsf I$ for $q_j\in S_j^1$.
For $\tau\in\widehat\Sigma_j^{\mathrm{BDM}}$, the divergence theorem and scaling give
\begin{equation}
\label{eq:facet-map-bounds}
    \operatorname{div}I_j\tau=\operatorname{div}\tau,\quad
    \|I_j\tau\|_{L^2(T)}\lesssim\|\tau\|_{L^2(T)},\quad T\in\mathcal T_j.
\end{equation}
Indeed, both divergences are constant on $T$ and the mean traction on each facet is preserved.
For the order-one Raviart--Thomas family, \eqref{eq:facet-map-bounds} holds on all of $\widehat\Sigma_j$ since $I_j=I$.
We identify the normalized level spaces with their images in $\Sigma_h$ and write
\begin{equation}
\label{eq:multilevel-stress-spaces}
    \Sigma_j=P_*I_h\widehat\Sigma_j,\quad 1\le j\le J,\quad \Sigma_J=\Sigma_h.
\end{equation}

Let $\mathcal V_j=\{\mathsf x_{j,k}:1\le k\le n_j\}$ be the set of vertices of $\mathcal T_j$.
For $\mathsf x_{j,k}\in\mathcal V_j$, $\lambda_{j,k}\in S_j^1$ denotes the scalar continuous piecewise linear nodal basis function satisfying
\begin{equation}
\label{eq:BDM-nodal-basis}
    \lambda_{j,k}(\mathsf x_{j,\ell})=\delta_{k\ell},
    \quad 1\le \ell\le n_j.
\end{equation}

We use a multilevel decomposition into vertex patch spaces, as in~\cite{AFW:2000,LWC:2009,PH:2026}.
For $\mathsf x_{j,k}\in\mathcal V_j$, we define the vertex patch by
\[
    \Omega_{j,k}
    =
    \bigcup\{T\in\mathcal T_j:\mathsf x_{j,k}\in\partial T\}.
\]
We define the patch spaces by
\begin{equation}
\label{eq:multilevel-patch-spaces}
\begin{aligned}
    \widehat \Sigma_{j,k}
    &=\{\tau\in\widehat\Sigma_j:
       \operatorname{supp}\tau\subset\overline\Omega_{j,k}\},\\
    \Sigma_{j,k}&=P_*I_h\widehat \Sigma_{j,k}.
\end{aligned}
\end{equation}
The facet and element basis functions of each space in~\eqref{eq:stress-hierarchies} are supported on vertex patches.
At each level, the patch spaces~\eqref{eq:multilevel-patch-spaces} satisfy
\begin{equation}
\label{eq:level-patch-decomposition}
    \Sigma_j=\sum_{k=1}^{n_j}\Sigma_{j,k}.
\end{equation}
Since $\Sigma_J=\Sigma_h$ and $\Sigma_j\subset\Sigma_h$,~\eqref{eq:level-patch-decomposition} gives the multilevel space decomposition
\begin{equation}
\label{eq:BDM-space-decomposition}
    \Sigma_h=
    \sum_{j=1}^J \Sigma_j
    =
    \sum_{j=1}^J\sum_{k=1}^{n_j}\Sigma_{j,k}.
\end{equation}

For the stress problem~\eqref{eq:common-stress-problem}, we use one Gauss--Seidel sweep over the patch spaces~\eqref{eq:multilevel-patch-spaces} on each level as the smoother.
Thus the $/$-cycle corresponds to the successive subspace correction method~\eqref{eq:SSC-operator} applied to the space decomposition~\eqref{eq:BDM-space-decomposition} in the following order:
\begin{equation}
\label{eq:BDM-patch-order}
    (1,1),(1,2),\ldots,(1,n_1),
    (2,1),\ldots,(2,n_2),\ldots,(J,n_J).
\end{equation}
Let $P_{j,k}\colon\Sigma_h\to\Sigma_{j,k}$ be the $A_\gamma$-orthogonal projection onto $\Sigma_{j,k}$.
The resulting multigrid operator $B_{\mathrm{MG}}\colon\Sigma_h\to\Sigma_h$ satisfies
\begin{equation}
\label{eq:multigrid-operator}
    I-B_{\mathrm{MG}}A_\gamma
    =(I-P_{J,n_J})\cdots(I-P_{1,1}),
\end{equation}
where the product follows the order~\eqref{eq:BDM-patch-order}.

\subsection{Kernel decomposition}
\label{Subsec:BDMConvergence}

We first show that the patch spaces resolve both kernels in \cref{Prop:BDMKernels,Prop:EnrichedRTKernels,Prop:FacetKernels}.
For each patch space $\Sigma_{j,k}$, we write
\begin{equation}
\label{eq:patch-kernels}
    \mathcal N_{1,j,k}=\Sigma_{j,k}\cap\mathcal N(\operatorname{dev}),\quad
    \mathcal N_{2,j,k}=\Sigma_{j,k}\cap\mathcal N(\operatorname{div}).
\end{equation}
Using the scalar nodal basis $\lambda_{J,k}\in S_J^1$ in~\eqref{eq:BDM-nodal-basis}, we obtain the nodal decomposition
\begin{equation}
\label{eq:deviatoric-nodal-decomposition}
    P_*(q_h\mathsf I)=
    \sum_{k=1}^{n_J} q_h(\mathsf x_{J,k})P_*(\lambda_{J,k}\mathsf I),
    \quad
    q_h(\mathsf x_{J,k})P_*(\lambda_{J,k}\mathsf I)\in \mathcal N_{1,J,k}.
\end{equation}
Since the multilevel decomposition contains the finest-level patch spaces, the expansion~\eqref{eq:deviatoric-nodal-decomposition} yields the first kernel decomposition
\begin{equation}
\label{eq:BDM-kernel-decomposition-1}
    \mathcal N(\operatorname{dev})=
    \sum_{j=1}^J\sum_{k=1}^{n_j}\mathcal N_{1,j,k}.
\end{equation}

By \cref{Prop:BDMKernels,Prop:EnrichedRTKernels,Prop:FacetKernels}, every $\tau_h\in\mathcal N(\operatorname{div})$ belongs to $\Sigma_h^{\mathrm{BDM}}$ and satisfies $I_h\tau_h=\tau_h$.
Hence we can write $\tau_h=P_*\operatorname{curl}z_h$ with $z_h\in\widehat U_J^{\mathrm{BDM}}$.

For $d=2$, expand $z_h\in\widehat U_J^{\mathrm{BDM}}$ in the quadratic Lagrange basis and assign each basis function to a vertex patch containing its support.
For $d=3$, expand each row in the N\'ed\'elec basis and assign each basis function associated with an edge or face to a vertex of that edge or face.
These assignments give the decomposition
\begin{equation}
\label{eq:BDM-vector-decomposition}
    z_h=
    \sum_{k=1}^{n_J} z_{J,k},
    \quad
    \operatorname{supp}z_{J,k}\subset\overline\Omega_{J,k}.
\end{equation}
Applying $P_*I_h\operatorname{curl}$ to~\eqref{eq:BDM-vector-decomposition} and using~\eqref{eq:facet-map-bounds}, we obtain
\begin{equation}
\label{eq:divergence-patch-decomposition}
    \tau_h=
    \sum_{k=1}^{n_J}P_*I_h\operatorname{curl}z_{J,k},
    \quad
    P_*I_h\operatorname{curl}z_{J,k}\in \mathcal N_{2,J,k}.
\end{equation}
The decomposition~\eqref{eq:divergence-patch-decomposition} gives the second kernel decomposition
\begin{equation}
\label{eq:BDM-kernel-decomposition-2}
    \mathcal N(\operatorname{div})=
    \sum_{j=1}^J\sum_{k=1}^{n_j}\mathcal N_{2,j,k}.
\end{equation}
The identities~\eqref{eq:BDM-kernel-decomposition-1} and~\eqref{eq:BDM-kernel-decomposition-2} establish the two kernel decomposition conditions needed in the convergence analysis.

\subsection{Uniform convergence}
\label{Subsec:BDMEstimates}

We estimate the convergence rate of the multigrid operator~\eqref{eq:multigrid-operator} through the stability of the patch decompositions.
Let $\Sigma_{h,\perp}$ be the orthogonal complement of $\mathcal N(\operatorname{dev})+\mathcal N(\operatorname{div})$ in $\Sigma_h$ for the inner product induced by~\eqref{eq:pseudostress-discrete-problem} with $\gamma=1$.
Let $P_{1,j,k},P_{2,j,k}\colon\Sigma_h\to\Sigma_{j,k}$ be the seminorm projections associated with the deviatoric and divergence terms in~\eqref{eq:pseudostress-discrete-problem}, respectively, as in \cref{Sec:SubspaceCorrection}.
For a decomposition $\tau=\sum_{j=1}^J\sum_{k=1}^{n_j}\tau_{j,k}$, we define the projected seminorm sums by
\begin{equation}
\label{eq:stress-ordered-tails}
\begin{aligned}
    \mathcal E_1(\{\tau_{j,k}\})
    &=\sum_{j=1}^J\sum_{k=1}^{n_j}
       \|\operatorname{dev}P_{1,j,k}\tau_{j,k}^{\succeq}\|_{L^2(\Omega)}^2,\\
    \mathcal E_2(\{\tau_{j,k}\})
    &=\sum_{j=1}^J\sum_{k=1}^{n_j}
       \|\operatorname{div}P_{2,j,k}\tau_{j,k}^{\succeq}\|_{L^2(\Omega)}^2,
\end{aligned}
\end{equation}
where the ordered tails $\tau_{j,k}^{\succeq}$ are defined in~\eqref{eq:abstract-ordered-tails} using the patch order~\eqref{eq:BDM-patch-order}.
The constants $C_1,C_2,C_3$ in \cref{Thm:SSC} take the following form for the patch decomposition~\eqref{eq:BDM-space-decomposition}:
\begin{equation}
\label{eq:multigrid-decomposition-constants}
\begin{aligned}
    C_1
    &=\sup_{\tau\in \Sigma_{h,\perp}}
      \inf_{\sum_j\sum_k\tau_{j,k}=\tau}
      \max\left\{
      \frac{\mathcal E_1(\{\tau_{j,k}\})}{\|\operatorname{dev}\tau\|_{L^2(\Omega)}^2},
      \frac{\mathcal E_2(\{\tau_{j,k}\})}{\|\operatorname{div}\tau\|_{L^2(\Omega)}^2}\right\},\\
    C_2
    &=\sup_{\phi_1\in\mathcal N(\operatorname{dev})}
      \inf_{\sum_j\sum_k\phi_{1,j,k}=\phi_1}
      \frac{\mathcal E_2(\{\phi_{1,j,k}\})}{\|\operatorname{div}\phi_1\|_{L^2(\Omega)}^2},\\
    C_3
    &=\sup_{\phi_2\in\mathcal N(\operatorname{div})}
      \inf_{\sum_j\sum_k\phi_{2,j,k}=\phi_2}
      \frac{\mathcal E_1(\{\phi_{2,j,k}\})}{\|\operatorname{dev}\phi_2\|_{L^2(\Omega)}^2}.
\end{aligned}
\end{equation}
The components in these infima belong to $\Sigma_{j,k}$, $\mathcal N_{1,j,k}$, and $\mathcal N_{2,j,k}$, respectively.
Applying \cref{Thm:SSC} to the patch decomposition~\eqref{eq:BDM-space-decomposition}, whose kernel decompositions are verified in~\eqref{eq:BDM-kernel-decomposition-1} and~\eqref{eq:BDM-kernel-decomposition-2}, gives
\begin{equation}
\label{eq:multigrid-convergence-criterion}
    \|I-B_{\mathrm{MG}}A_\gamma\|_{A_\gamma}^2
    \le1-\frac{1}{2\max\{C_1,C_2,C_3\}}.
\end{equation}
It therefore suffices to bound the constants in~\eqref{eq:multigrid-decomposition-constants} uniformly.
The following lemma provides the patch decompositions used to estimate these constants.
Its proof is given in \cref{App:OrderedTails}.

\begin{lemma}
\label{Lem:OrderedTails}
Let $\Sigma_h$ be one of the three finest spaces in~\eqref{eq:stress-hierarchies}, and let $I_h$ be defined in~\eqref{eq:facet-map}.
For its patch spaces~\eqref{eq:multilevel-patch-spaces}, the following estimates hold.
\begin{enumerate}[(a),beginpenalty=10000]
\item For $\tau\in \Sigma_h$, there exists a decomposition $\tau=\sum_{j=1}^J\sum_{k=1}^{n_j}\tau_{j,k}$ with $\tau_{j,k}\in \Sigma_{j,k}$ satisfying
\begin{equation*}
    \mathcal E_1(\{\tau_{j,k}\})\lesssim\|\tau\|_{L^2(\Omega)}^2,
    \quad
    \mathcal E_2(\{\tau_{j,k}\})\lesssim h^{-2}\|\tau\|_{L^2(\Omega)}^2.
\end{equation*}
\item For $\chi\in P_*(S_J^1)^{d\times d}$, there exists a decomposition $P_*I_h\chi=\sum_{j=1}^J\sum_{k=1}^{n_j}\chi_{j,k}$ with $\chi_{j,k}\in \Sigma_{j,k}$ satisfying
\begin{equation*}
    \mathcal E_1(\{\chi_{j,k}\})\lesssim\|\chi\|_{L^2(\Omega)}^2,
    \quad
    \mathcal E_2(\{\chi_{j,k}\})\lesssim\|\chi\|_{H^1(\Omega)}^2.
\end{equation*}
\item For $q\in S_J^1$, there exists a decomposition $\phi_1=P_*(q\mathsf I)=\sum_{j=1}^J\sum_{k=1}^{n_j}\phi_{1,j,k}$ with $\phi_{1,j,k}\in \mathcal N_{1,j,k}$ satisfying
\begin{equation*}
    \mathcal E_2(\{\phi_{1,j,k}\})\lesssim\|\nabla q\|_{L^2(\Omega)}^2=\|\operatorname{div}\phi_1\|_{L^2(\Omega)}^2.
\end{equation*}
\item For $\phi_2\in\mathcal N(\operatorname{div})$, there exists a decomposition $\phi_2=\sum_{j=1}^J\sum_{k=1}^{n_j}\phi_{2,j,k}$ with $\phi_{2,j,k}\in \mathcal N_{2,j,k}$ satisfying
\begin{equation*}
    \mathcal E_1(\{\phi_{2,j,k}\})\lesssim\|\operatorname{dev}\phi_2\|_{L^2(\Omega)}^2.
\end{equation*}
\end{enumerate}
\end{lemma}

Parts (c) and (d) of \cref{Lem:OrderedTails} give
\begin{equation}
\label{eq:BDM-kernel-constants}
    C_2\lesssim1,\quad C_3\lesssim1.
\end{equation}

It remains to bound $C_1$ by constructing a common patch decomposition for the two seminorms, as required in \cref{Rem:CommonDecomposition}.
We first introduce two decompositions of stresses in $\Sigma_h$.
Their proofs are given in \cref{App:OrderedTails}.

\begin{lemma}
\label{Lem:TraceAveraging}
For every $\tau\in\Sigma_h$, there exists a decomposition
\begin{equation*}
    \tau=q_h\mathsf I+e_h,
\end{equation*}
where $q_h\in S_J^1$ has zero mean and $e_h\in\Sigma_h$.
These components satisfy the estimates
\begin{equation*}
\begin{gathered}
    \|e_h\|_{L^2(\Omega)}\lesssim\|\operatorname{dev}\tau\|_{L^2(\Omega)},\\
    |q_h|_{H^1(\Omega)}
    \lesssim\|\operatorname{div}\tau\|_{L^2(\Omega)}+h^{-1}\|\operatorname{dev}\tau\|_{L^2(\Omega)}.
\end{gathered}
\end{equation*}
\end{lemma}

\begin{lemma}
\label{Lem:StokesSplit}
For every $\tau\in\Sigma_h$, there exists a decomposition
\begin{equation*}
    \tau=\phi_{2,h}+P_*I_h\chi_h+q_h\mathsf I+e_h,
\end{equation*}
where $\phi_{2,h}\in\mathcal N(\operatorname{div})$, $\chi_h\in(S_J^1)^{d\times d}$ is trace-free, $q_h\in S_J^1$ has zero mean, and $e_h\in \Sigma_h$.
Here $I_h$ is defined in~\eqref{eq:facet-map}.
These components satisfy the estimates
\begin{equation*}
\begin{gathered}
    \|\operatorname{dev}\phi_{2,h}\|_{L^2(\Omega)}+\|\chi_h\|_{L^2(\Omega)}
    \lesssim\|\operatorname{dev}\tau\|_{L^2(\Omega)},\\
    \|\chi_h\|_{H^1(\Omega)}+|q_h|_{H^1(\Omega)}+h^{-1}\|e_h\|_{L^2(\Omega)}
    \lesssim\|\operatorname{div}\tau\|_{L^2(\Omega)}.
\end{gathered}
\end{equation*}
\end{lemma}

\begin{remark}
\label{Rem:BDMRegularDecomposition}
The second estimate in \cref{Lem:StokesSplit} has the structure of a discrete regular decomposition in $H(\operatorname{div})$~\cite{HX:2007}.
The additional property is that the same decomposition also satisfies the first estimate, which controls $\operatorname{dev}\phi_{2,h}$ and $\chi_h$ by $\operatorname{dev}\tau$.
\end{remark}

Combining \cref{Lem:OrderedTails,Lem:TraceAveraging,Lem:StokesSplit}, we obtain the following weighted estimate.

\begin{lemma}
\label{Lem:WeightedTails}
For every $\tau\in \Sigma_h$ and $t>0$, there exist $\tau_{j,k}\in \Sigma_{j,k}$ with $\tau=\sum_{j=1}^J\sum_{k=1}^{n_j}\tau_{j,k}$ satisfying
\begin{equation*}
    \mathcal E_1(\{\tau_{j,k}\})
    +t\mathcal E_2(\{\tau_{j,k}\})
    \lesssim\|\operatorname{dev}\tau\|_{L^2(\Omega)}^2
             +t\|\operatorname{div}\tau\|_{L^2(\Omega)}^2.
\end{equation*}
The hidden constant is independent of $t>0$.
\end{lemma}

\begin{proof}
\emph{The case $0<t\le h^2$.}
Use \cref{Lem:TraceAveraging} to write $\tau=q_h\mathsf I+e_h$.
Parts (a) and (c) of \cref{Lem:OrderedTails} decompose $e_h$ and $q_h\mathsf I$ into patch components.
The components of $q_h\mathsf I$ have zero deviatoric part.
Adding the two patch decompositions therefore gives
\begin{equation}
\label{eq:weighted-tails-small-weight}
\begin{aligned}
    \mathcal E_1+t\mathcal E_2
    &\lesssim\|e_h\|_{L^2(\Omega)}^2+th^{-2}\|e_h\|_{L^2(\Omega)}^2+t|q_h|_{H^1(\Omega)}^2\\
    &\lesssim(1+th^{-2})\|\operatorname{dev}\tau\|_{L^2(\Omega)}^2+t\|\operatorname{div}\tau\|_{L^2(\Omega)}^2\\
    &\lesssim\|\operatorname{dev}\tau\|_{L^2(\Omega)}^2+t\|\operatorname{div}\tau\|_{L^2(\Omega)}^2.
\end{aligned}
\end{equation}

\emph{The case $t\ge h^2$.}
Use the decomposition $\tau=\phi_{2,h}+P_*I_h\chi_h+q_h\mathsf I+e_h$ in \cref{Lem:StokesSplit}.
Apply parts (d), (b), (c), and (a) of \cref{Lem:OrderedTails} to these four terms, respectively.
The components of $\phi_{2,h}$ have zero divergence and those of $q_h\mathsf I$ have zero deviatoric part.
The combined patch decomposition satisfies
\begin{equation}
\label{eq:weighted-tails-large-weight}
\begin{aligned}
    \mathcal E_1+t\mathcal E_2
    &\lesssim\|\operatorname{dev}\phi_{2,h}\|_{L^2(\Omega)}^2+\|\chi_h\|_{L^2(\Omega)}^2\\
    &\quad +t\|\chi_h\|_{H^1(\Omega)}^2+t|q_h|_{H^1(\Omega)}^2
       +(1+th^{-2})\|e_h\|_{L^2(\Omega)}^2\\
    &\lesssim\|\operatorname{dev}\tau\|_{L^2(\Omega)}^2+(h^2+t)\|\operatorname{div}\tau\|_{L^2(\Omega)}^2\\
    &\lesssim\|\operatorname{dev}\tau\|_{L^2(\Omega)}^2+t\|\operatorname{div}\tau\|_{L^2(\Omega)}^2.
\end{aligned}
\end{equation}
The estimates~\eqref{eq:weighted-tails-small-weight} and~\eqref{eq:weighted-tails-large-weight} complete the proof.
\end{proof}

For $0\ne\tau\in\Sigma_{h,\perp}$, both seminorms $\|\operatorname{dev}\tau\|_{L^2(\Omega)}$ and $\|\operatorname{div}\tau\|_{L^2(\Omega)}$ are positive.
Applying \cref{Lem:WeightedTails} with $t=\frac{\|\operatorname{dev}\tau\|_{L^2(\Omega)}^2}{\|\operatorname{div}\tau\|_{L^2(\Omega)}^2}$ gives a common decomposition satisfying
\begin{equation}
\label{eq:balanced-patch-decomposition}
    \max\left\{\frac{\mathcal E_1(\{\tau_{j,k}\})}{\|\operatorname{dev}\tau\|_{L^2(\Omega)}^2},\frac{\mathcal E_2(\{\tau_{j,k}\})}{\|\operatorname{div}\tau\|_{L^2(\Omega)}^2}\right\}
    \le\frac{\mathcal E_1(\{\tau_{j,k}\})+t\mathcal E_2(\{\tau_{j,k}\})}{\|\operatorname{dev}\tau\|_{L^2(\Omega)}^2}
    \lesssim1.
\end{equation}
Taking the infimum and supremum in~\eqref{eq:balanced-patch-decomposition}, as in~\eqref{eq:multigrid-decomposition-constants}, yields
\begin{equation}
\label{eq:BDM-common-constant}
    C_1\lesssim1.
\end{equation}
The estimates~\eqref{eq:BDM-kernel-constants} and~\eqref{eq:BDM-common-constant}, together with~\eqref{eq:multigrid-convergence-criterion}, give the following uniform convergence result.

\begin{theorem}
\label{Thm:StressMultigrid}
Consider any of the three hierarchies in~\eqref{eq:stress-hierarchies} with the intergrid transfer~\eqref{eq:facet-map} and level spaces~\eqref{eq:multilevel-stress-spaces}.
On a shape regular, quasi-uniform hierarchy satisfying~\eqref{eq:mesh-sizes}, the multigrid operator~\eqref{eq:multigrid-operator} with patch spaces~\eqref{eq:multilevel-patch-spaces} satisfies
\begin{equation*}
    \|I-B_{\mathrm{MG}}A_\gamma\|_{A_\gamma}^2
    \le1-\frac{1}{2\max\{C_1,C_2,C_3\}}<1,
\end{equation*}
where the constants in~\eqref{eq:multigrid-decomposition-constants} are bounded independently of $\gamma>0$, the mesh size $h$, and the number of levels $J$.
\end{theorem}

\begin{remark}
\label{Rem:SymmetricStressMultigrid}
By \cref{Thm:StressMultigrid}, symmetrization of the multigrid method~\eqref{eq:multigrid-operator} gives an SPD preconditioner uniformly spectrally equivalent to $A_\gamma^{-1}$~\cite{XZ:2017}.
Together with~\eqref{eq:elasticity-common-equivalence}, \cref{Thm:ElasticityBlockPreconditioner,Thm:StokesBlockPreconditioner,Rem:PracticalBlockPreconditioners} then give optimal block preconditioners for the augmented elasticity and pseudostress Stokes systems~\eqref{eq:elasticity-augmented-system} and~\eqref{eq:pseudostress-augmented-system}.
\end{remark}

\section{Loss of uniform convergence of multigrid methods}
\label{Sec:RT}

In contrast to \cref{Sec:BDM}, we show that the same choice of smoother can lead to a loss of uniform multigrid convergence for the lowest-order Raviart--Thomas discretization~\eqref{eq:RT-spaces} and the PEERS discretization~\eqref{eq:PEERS-spaces} of the stress problem~\eqref{eq:common-stress-problem}.
Their discrete deviatoric kernels are trivial by \cref{Prop:RTKernels,Prop:PEERSKernels}.
We explain this phenomenon in terms of the difference between their discrete and continuous deviatoric kernels.
For simplicity of exposition, we consider the lowest-order Raviart--Thomas discretization on $\Omega=(0,1)^d$ with uniform Freudenthal triangulations $\mathcal T_1,\ldots,\mathcal T_J$ (see, e.g.,~\cite{JPX:2025}); the PEERS case is discussed in \cref{Rem:PEERSMultigrid}.
The Cartesian grid sizes are $h_j=2^{-j-1}$, $1\le j\le J$, and we set $h=h_J$.

On each $\mathcal T_j$, let $\widehat\Sigma_j$ be the lowest-order Raviart--Thomas space in~\eqref{eq:unnormalized-stress-spaces}, and set $\Sigma_j=P_*\widehat\Sigma_j$ and $\Sigma_h=\Sigma_J$.
Since these spaces are nested, we take $I_h=I$ in~\eqref{eq:multilevel-patch-spaces}.
We use these patch spaces and the multigrid method~\eqref{eq:multigrid-operator}, with the ordering~\eqref{eq:BDM-patch-order}.

In contrast to the discretizations in \cref{Sec:BDM}, the deviatoric form for the lowest-order Raviart--Thomas element is uniformly coercive on each unnormalized patch space~\eqref{eq:multilevel-patch-spaces}.
Indeed, the argument in \cref{Prop:RTKernels}, together with a scaling argument~\cite[Section~3.4]{TW:2005}, gives
\begin{equation}
\label{eq:obstruction-local-coercivity}
    \|\widehat\tau\|_{L^2(\Omega)}\lesssim\|\operatorname{dev}\widehat\tau\|_{L^2(\Omega)},\quad
    \widehat\tau\in\widehat\Sigma_{j,k},\quad 1\le j\le J,\quad 1\le k\le n_j.
\end{equation}

Taking $q=x_1-\frac12$ in the Raviart--Thomas approximation~\eqref{eq:trace-approximation}, we obtain the test stress
\begin{equation}
\label{eq:RT-explicit-mode}
    \tau_h=P_*I_h^{\mathrm{RT}}\left(\left(x_1-\frac12\right)\mathsf I\right).
\end{equation}
Direct integration gives
\begin{equation}
\label{eq:RT-test-norms}
    \|\tau_h\|_{L^2(\Omega)}^2=
    \begin{cases}\frac16,&d=2\\[1ex]\frac14-\frac{h^2}{27},&d=3\end{cases},
    \quad
    \|\operatorname{dev}\tau_h\|_{L^2(\Omega)}^2=
    \begin{cases}\frac{5h^2}{48},&d=2\\[1ex]\frac{7h^2}{81},&d=3\end{cases},
    \quad \operatorname{div}\tau_h=\mathsf e_1.
\end{equation}
These identities give the following lower bound for the multigrid contraction factor.

\begin{theorem}
\label{Thm:PatchNonrobustness}
For the lowest-order Raviart--Thomas space~\eqref{eq:RT-spaces} on the uniform Freudenthal meshes of $\Omega=(0,1)^d$, the multigrid method~\eqref{eq:multigrid-operator} with patch spaces~\eqref{eq:multilevel-patch-spaces} satisfies
\begin{equation*}
    \|I-B_{\mathrm{MG}}A_\gamma\|_{A_\gamma}^2
    \ge1-CJ(h^2+\gamma),
\end{equation*}
where $C$ is independent of $h,J,\gamma$.
In particular, the contraction factor approaches one along $\gamma=h^2$ and $J\to\infty$.
\end{theorem}

\begin{proof}
For any decomposition $\tau_h=\sum_{j=1}^J\sum_{k=1}^{n_j}\tau_{j,k}$ of the stress~\eqref{eq:RT-explicit-mode}, with $\tau_{j,k}\in\Sigma_{j,k}$, choose $\widehat\tau_{j,k}\in\widehat\Sigma_{j,k}$ such that $\tau_{j,k}=P_*\widehat\tau_{j,k}$.
The $L^2(\Omega)$-contractivity of $P_*$, bounded overlap, and \eqref{eq:obstruction-local-coercivity} give
\begin{multline}
\label{eq:obstruction-decomposition-lower-bound}
    \|\tau_h\|_{L^2(\Omega)}^2
    \le\left\|\sum_{j=1}^J\sum_{k=1}^{n_j}\widehat\tau_{j,k}\right\|_{L^2(\Omega)}^2
    \lesssim J\sum_{j=1}^J\sum_{k=1}^{n_j}\|\widehat\tau_{j,k}\|_{L^2(\Omega)}^2\\
    \lesssim J\sum_{j=1}^J\sum_{k=1}^{n_j}\|\operatorname{dev}\tau_{j,k}\|_{L^2(\Omega)}^2
    \le J\sum_{j=1}^J\sum_{k=1}^{n_j}\|\tau_{j,k}\|_{A_\gamma}^2.
\end{multline}
Combining~\eqref{eq:local-energy-tail-bound} and~\eqref{eq:obstruction-decomposition-lower-bound}, we obtain
\begin{equation}
\label{eq:obstruction-tail-lower-bound}
    \sum_{j=1}^J\sum_{k=1}^{n_j}\|P_{j,k}\tau_{j,k}^{\succeq}\|_{A_\gamma}^2
    \ge\frac14\sum_{j=1}^J\sum_{k=1}^{n_j}\|\tau_{j,k}\|_{A_\gamma}^2
    \gtrsim\frac{\|\tau_h\|_{L^2(\Omega)}^2}{J}.
\end{equation}
Applying \cref{Prop:XZ} to~\eqref{eq:obstruction-tail-lower-bound} and using~\eqref{eq:RT-test-norms}, we conclude that
\begin{equation*}
    \|I-B_{\mathrm{MG}}A_\gamma\|_{A_\gamma}^2
    \ge1-CJ\frac{\|\tau_h\|_{A_\gamma}^2}{\|\tau_h\|_{L^2(\Omega)}^2}
    \ge1-CJ(h^2+\gamma).
\end{equation*}
Taking $\gamma=h^2$ gives the asserted limit.
\end{proof}

The difference from the Brezzi--Douglas--Marini, order-one Raviart--Thomas, and facet-enriched methods lies in the representation of the continuous deviatoric kernel.
For those three spaces, the fields $P_*(q_h\mathsf I)$ admit the decomposition~\eqref{eq:deviatoric-nodal-decomposition} into components with zero deviatoric seminorm.
In the lowest-order Raviart--Thomas space, the approximation~\eqref{eq:RT-explicit-mode} has small global deviatoric energy by~\eqref{eq:RT-test-norms}, while~\eqref{eq:obstruction-local-coercivity} prevents its local components from retaining this small energy.
The loss of uniform convergence in \cref{Thm:PatchNonrobustness} thus reflects a limitation of the smoother under consideration.
For such discretizations, the design of robust multigrid methods calls for smoothers or coarse spaces that can effectively resolve the discrete near-kernel components.

\begin{remark}
\label[remark]{Rem:RTLimits}
\Cref{Thm:SSC} gives a contraction factor uniformly less than one for $\gamma>0$ on each fixed hierarchy.
\Cref{Thm:PatchNonrobustness} concerns the joint limit $J(h^2+\gamma)\to0$.
This result does not assert deterioration under mesh refinement with fixed $\gamma>0$ and is consistent with the two-dimensional estimates in~\cite{CW:2007}.
It also does not establish failure in the augmentation range $\gamma\ge1$ of \cref{Thm:ElasticityBlockPreconditioner,Thm:StokesBlockPreconditioner}.
\end{remark}

\begin{remark}
\label[remark]{Rem:PEERSMultigrid}
Although the PEERS spaces~\eqref{eq:PEERS-spaces} are not nested, a natural intergrid transfer can be defined by matching facet fluxes and moments against bubble curls.
With this transfer and Galerkin coarse operators, the multigrid method satisfies the same lower bound as in \cref{Thm:PatchNonrobustness}, by the same argument.
Further details are given in \cref{App:PatchObstruction}.
\end{remark}

\section{Conclusion}
\label{Sec:Conclusion}
Our analysis shows that the representation of the continuous deviatoric kernel affects the effectiveness of multigrid smoothers and hence the robustness of multigrid convergence.
For the Brezzi--Douglas--Marini, order-one Raviart--Thomas, and facet-enriched methods, stable decompositions of the discrete kernels and their complement preserve the deviatoric and divergence energies and yield convergence uniform in the stress parameter, mesh size, and number of levels.
For the lowest-order Raviart--Thomas method and the specified PEERS method, approximations of fields in the continuous deviatoric kernel have small global energy that their local components cannot retain.
This yields contraction factors approaching one in a joint mesh and parameter limit.
The PEERS example demonstrates that the design of a locking-free finite element discretization and that of a robust multigrid solver may require different considerations.

The comparison of global approximation properties provides a unified interpretation of established stability and locking-free results for weakly symmetric elasticity and pseudostress Stokes.
Both lowest-order stress spaces admit bounded divergence liftings, while the additional rotation lifting distinguishes their elasticity triples.
Appropriate stress and multiplier spaces recover joint stability, and conformity transfers the deviatoric coercivity needed for locking-free approximation.
The multigrid results show that these global properties alone do not guarantee the effectiveness of the smoother.

The facet enrichment illustrates how a mixed finite element can be designed to yield both locking-free approximation and robust multigrid convergence with the smoother considered here.
The additional moments allow divergence-free stresses to represent piecewise constant rotations and retain the continuous piecewise linear multiples of $\mathsf I$.
Using this element on every level with the intergrid transfer~\eqref{eq:facet-map}, we obtain the same uniform multigrid estimate as for the Brezzi--Douglas--Marini element with $(d-1)^2$ fewer stress unknowns per facet.

Future work includes extending the analysis to locally refined meshes and domains with reduced Stokes regularity.
Another direction is the design of local corrections that resolve the discrete near-kernel components responsible for the loss of uniform convergence.

\Cref{Tab:StabilityAndMultigrid} summarizes the results for the five choices of stress and multiplier spaces.

\begin{table}
\caption{Global stability and convergence of the multigrid methods analyzed in this paper.
The multiplier spaces are those of \cref{Sec:Stability,Sec:EnrichmentLocking}.
The multigrid column concerns joint uniformity in $h$, $J$, and every $\gamma>0$ for the smoother in \cref{Subsec:Multigrid} and the intergrid transfers specified for the respective discretizations.}
\label{Tab:StabilityAndMultigrid}
\centering
\small
\begin{tabular}{lccc}
\toprule
Stress family & \makecell{Pseudostress\\stability} & \makecell{Elasticity stability\\and locking freedom} & \makecell{Uniform\\multigrid}\\
\midrule
\makecell[l]{Lowest-order\\Raviart--Thomas\\\eqref{eq:RT-spaces}} & \makecell{Yes\\\cref{Prop:PseudostressStability}} & \makecell{Fails in general\\\cref{Ex:RTElasticityFailure}} & \makecell{No\\\cref{Thm:PatchNonrobustness}}\\
\makecell[l]{PEERS\\\eqref{eq:PEERS-spaces}} & \makecell{Yes\\\cref{Prop:PseudostressStability}} & \makecell{Yes\\\cref{Prop:ElasticityLocking}} & \makecell{No\\\cref{Rem:PEERSMultigrid}}\\
\makecell[l]{Lowest-order\\Brezzi--Douglas--Marini\\\eqref{eq:BDM-discrete-spaces}} & \makecell{Yes\\\cref{Prop:PseudostressStability}} & \makecell{Yes\\\cref{Prop:ElasticityLocking}} & \makecell{Yes\\\cref{Thm:StressMultigrid}}\\
\makecell[l]{Raviart--Thomas\\of order one\\\eqref{eq:RT-enriched-spaces}} & \makecell{Yes\\\cref{Prop:PseudostressStability}} & \makecell{Yes\\\cref{Prop:ElasticityLocking}} & \makecell{Yes\\\cref{Thm:StressMultigrid}}\\
\makecell[l]{Facet-enriched\\Raviart--Thomas\\\eqref{eq:facet-enriched-spaces}} & \makecell{Yes\\\cref{Prop:FacetKernels}} & \makecell{Yes\\\cref{Prop:ElasticityLocking}} & \makecell{Yes\\\cref{Thm:StressMultigrid}}\\
\bottomrule
\end{tabular}
\end{table}

\section*{Acknowledgement}
The authors wish to thank Professor Zhiqiang Cai for his valuable discussions.

\appendix
\section{Proofs of the abstract convergence results}
\label[appendix]{App:SubspaceCorrection}
In this appendix, we prove \cref{Thm:PSC,Thm:SSC,Prop:KernelNecessity}, which constitute our main observations on subspace correction methods for sums of two singular operators.

We first establish a comparison between the local projections $P_j$, $P_{1,j}$, and $P_{2,j}$ introduced in \cref{Sec:SubspaceCorrection}:
\begin{equation}
\label{eq:projection-comparison}
    \|P_jv\|_A^2
    \le |P_{1,j}v|_{A_1}^2+\gamma|P_{2,j}v|_{A_2}^2.
\end{equation}
Indeed, the $A$-orthogonality of $P_j$ and the $A_m$-orthogonality of $P_{m,j}$, together with the Cauchy--Schwarz inequality, give
\begin{equation*}
\begin{aligned}
    \|P_jv\|_A^2
    =(A_1P_{1,j}v,P_jv)+\gamma(A_2P_{2,j}v,P_jv)
    \le
    \left(|P_{1,j}v|_{A_1}^2+\gamma|P_{2,j}v|_{A_2}^2\right)^{\frac{1}{2}}
    \|P_jv\|_A,
\end{aligned}
\end{equation*}
which proves~\eqref{eq:projection-comparison}; see also~\cite[Lemma~4.1]{LWXZ:2007}.

We now prove \cref{Thm:PSC}, which gives $\gamma$-uniform spectral bounds for the parallel subspace correction preconditioner~\eqref{eq:PSC-operator}.

\begin{proof}[Proof of \cref{Thm:PSC}]
The constants are finite because the spaces are finite dimensional.
Let $v=w+\phi_1+\phi_2$ be the decomposition in~\eqref{eq:singular-sum-decomposition}.
Choose decompositions
\begin{equation}
\label{eq:component-decompositions}
    w=\sum_{j=1}^Jw_j,\quad
    \phi_1=\sum_{j=1}^J\phi_{1,j},\quad
    \phi_2=\sum_{j=1}^J\phi_{2,j},
\end{equation}
with $w_j\in V_j$ and $\phi_{m,j}\in\mathcal N_{m,j}$, $m=1,2$, whose costs are arbitrarily close to the infima defining $C_1,C_2,C_3$.
Write $v_j=w_j+\phi_{1,j}+\phi_{2,j}$, so that $v=\sum_{j=1}^Jv_j$.
Since $A_1\phi_{1,j}=0$ and $A_2\phi_{2,j}=0$, we have
\begin{equation}
\label{eq:PSC-local-energy-split}
\begin{aligned}
    \sum_{j=1}^J\|v_j\|_A^2
    &=\sum_{j=1}^J|w_j+\phi_{2,j}|_{A_1}^2
      +\gamma\sum_{j=1}^J|w_j+\phi_{1,j}|_{A_2}^2\\
    &\le2\sum_{j=1}^J
      \left(|w_j|_{A_1}^2+|\phi_{2,j}|_{A_1}^2
      +\gamma|w_j|_{A_2}^2+\gamma|\phi_{1,j}|_{A_2}^2\right).
\end{aligned}
\end{equation}
Taking the infimum in~\eqref{eq:PSC-local-energy-split} and letting the approximation errors tend to zero gives
\begin{equation}
\label{eq:PSC-stable-decomposition}
\begin{aligned}
    \inf_{\substack{v_j\in V_j,\\ \sum_jv_j=v}}\sum_{j=1}^J\|v_j\|_A^2
    &\le2C_1\left(|w|_{A_1}^2+\gamma|w|_{A_2}^2\right)
      +2\gamma C_2|\phi_1|_{A_2}^2+2C_3|\phi_2|_{A_1}^2\\
    &\le2\max\{C_1,C_2,C_3\}\|v\|_A^2,
\end{aligned}
\end{equation}
where the last inequality follows from~\eqref{eq:singular-sum-energy}.
The lower eigenvalue bound follows from~\eqref{eq:PSC-stable-decomposition} and \cref{Prop:PSC}.

For the upper estimate,~\eqref{eq:projection-comparison} and the kernel properties give the bound
\begin{equation}
\label{eq:PSC-upper-energy-bound}
\begin{aligned}
    (B_{\mathrm{PSC}}Av,v)_A
    &=\sum_{j=1}^J\|P_jv\|_A^2\\
    &\le\sum_{j=1}^J|P_{1,j}(w+\phi_2)|_{A_1}^2
      +\gamma\sum_{j=1}^J|P_{2,j}(w+\phi_1)|_{A_2}^2\\
    &\le2\mu_1\left(|w|_{A_1}^2+\gamma|w|_{A_2}^2\right)
      +2\gamma\mu_2|\phi_1|_{A_2}^2+2\mu_3|\phi_2|_{A_1}^2\\
    &\le2\max\{\mu_1,\mu_2,\mu_3\}\|v\|_A^2.
\end{aligned}
\end{equation}
Taking the supremum of the Rayleigh quotient in~\eqref{eq:PSC-upper-energy-bound} proves the upper bound.
\end{proof}

We next prove \cref{Thm:SSC}, which establishes $\gamma$-uniform convergence of the successive subspace correction method~\eqref{eq:SSC-operator}.

\begin{proof}[Proof of \cref{Thm:SSC}]
As in the proof of \cref{Thm:PSC}, the constants are finite.
Let $v=w+\phi_1+\phi_2$ be the decomposition in~\eqref{eq:singular-sum-decomposition}.
Choose decompositions as in~\eqref{eq:component-decompositions} whose costs are arbitrarily close to the infima defining $C_1,C_2,C_3$ in \cref{Thm:SSC}.
Set $v_j=w_j+\phi_{1,j}+\phi_{2,j}$.
The tails $\phi_{1,i}^{\succeq}$ and $\phi_{2,i}^{\succeq}$ belong to $\mathcal N_1$ and $\mathcal N_2$, respectively.
Hence~\eqref{eq:projection-comparison} gives the local tail estimate
\begin{equation}
\label{eq:SSC-local-tail-bound}
\begin{aligned}
    \|P_iv_i^{\succeq}\|_A^2
    &\le|P_{1,i}(w_i^{\succeq}+\phi_{2,i}^{\succeq})|_{A_1}^2
      +\gamma|P_{2,i}(w_i^{\succeq}+\phi_{1,i}^{\succeq})|_{A_2}^2\\
    &\le2|P_{1,i}w_i^{\succeq}|_{A_1}^2
      +2|P_{1,i}\phi_{2,i}^{\succeq}|_{A_1}^2
      +2\gamma|P_{2,i}w_i^{\succeq}|_{A_2}^2
      +2\gamma|P_{2,i}\phi_{1,i}^{\succeq}|_{A_2}^2.
\end{aligned}
\end{equation}
Summing~\eqref{eq:SSC-local-tail-bound} over $i$, taking the infimum, and letting the approximation errors tend to zero gives
\begin{equation}
\label{eq:SSC-tail-decomposition}
\begin{aligned}
    \inf_{\substack{v_j\in V_j,\\ \sum_jv_j=v}}
      \sum_{i=1}^J\|P_iv_i^{\succeq}\|_A^2
    &\le2C_1\left(|w|_{A_1}^2+\gamma|w|_{A_2}^2\right)
      +2\gamma C_2|\phi_1|_{A_2}^2+2C_3|\phi_2|_{A_1}^2\\
    &\le2\max\{C_1,C_2,C_3\}\|v\|_A^2.
\end{aligned}
\end{equation}
Combining~\eqref{eq:SSC-tail-decomposition} and \cref{Prop:XZ} yields the desired result.
\end{proof}

Finally, we prove \cref{Prop:KernelNecessity}, which demonstrates that the kernel decomposition condition~\eqref{eq:kernel-decompositions} is essential.

\begin{proof}[Proof of \cref{Prop:KernelNecessity}]
Suppose that $\phi\in\mathcal N_1$ does not belong to $\sum_{j=1}^J\mathcal N_{1,j}$.
The choice of $\phi$ and finite dimensionality imply
\begin{equation}
\label{eq:kernel-obstruction-cost}
    c_\phi=\inf_{\substack{v_j\in V_j,\\ \sum_jv_j=\phi}}
          \sum_{j=1}^J|v_j|_{A_1}^2>0.
\end{equation}
Since $\phi\in\mathcal N_1$, we have $\|\phi\|_A^2=\gamma|\phi|_{A_2}^2$.
Combining~\eqref{eq:kernel-obstruction-cost} with \cref{Prop:PSC,Prop:XZ} and~\eqref{eq:local-energy-tail-bound}, we obtain
\begin{equation*}
    \lambda_{\min}(B_{\mathrm{PSC}}A)\le\frac{\gamma|\phi|_{A_2}^2}{c_\phi},\quad
    \|I-B_{\mathrm{SSC}}A\|_A^2\ge1-\frac{4\gamma|\phi|_{A_2}^2}{c_\phi}.
\end{equation*}
If the second kernel decomposition fails, apply the same argument after interchanging $A_1,A_2$ and replacing $A$ by $\gamma^{-1}A$.
\end{proof}

\section{Technical estimates for multilevel decompositions}
\label[appendix]{App:OrderedTails}
In this appendix, we present proofs of the technical estimates in \cref{Lem:OrderedTails,Lem:TraceAveraging,Lem:StokesSplit} used in the multigrid analysis of the stress problem~\eqref{eq:common-stress-problem}.
We first present the well-known multilevel norm equivalence~\cite{BY:1993,Oswald:1990,XQ:1994} in a form suited to our analysis.

\begin{lemma}
\label{Lem:MultilevelNorm}
For $k=1,2$, let $Q_j\colon S_J^k\to S_j^k$ be the $L^2(\Omega)$-orthogonal projection and set $Q_0=0$.
Then we have
\begin{equation*}
    \sum_{j=1}^Jh_j^{-2}\|(Q_j-Q_{j-1})v\|_{L^2(\Omega)}^2
    \eqsim\|v\|_{H^1(\Omega)}^2,\quad v\in S_J^k.
\end{equation*}
Here $S_j^k$ is the scalar finite element space in~\eqref{eq:scalar-vector-spaces} on $\mathcal T_j$, with mesh sizes satisfying~\eqref{eq:mesh-sizes}.
The same estimate holds componentwise and for tensors with zero-mean trace.
\end{lemma}

For the facet enrichment, we first decompose the stress in the Brezzi--Douglas--Marini spaces and then apply $I_i$ on $\mathcal T_i$ followed by the intergrid transfer $I_h$ in~\eqref{eq:facet-map}.
For a common treatment of the three families, we write
\begin{equation}
\label{eq:comparison-spaces}
    \widetilde\Sigma_i=
    \begin{cases}
        \widehat\Sigma_i^{\mathrm{BDM}},&\Sigma_h=\Sigma_h^{\mathrm{BDM}}\text{ or }\Sigma_h^{\mathrm E},\\
        \widehat\Sigma_i^{\mathrm{RT},1},&\Sigma_h=\Sigma_h^{\mathrm{RT},1}.
    \end{cases}
\end{equation}
These spaces are nested, and $P_*I_hI_i$ maps $\widetilde\Sigma_i$ onto $\Sigma_i$ in~\eqref{eq:multilevel-stress-spaces}.

We record two estimates for the facet enrichment.
For $j<i$, $T\in\mathcal T_j$, $\tau\in\widehat\Sigma_j^{\mathrm E}$, and $d_i\in\widetilde\Sigma_i$, we have
\begin{subequations}
\begin{align}
    \|\operatorname{dev}(I_h\tau-\tau)\|_{L^2(T)}
    &\lesssim\frac{h}{h_j}\|\operatorname{dev}\tau\|_{L^2(T)},\label{eq:transfer-test}\\
    |(I_hI_i d_i-d_i,\operatorname{dev}\tau)_{L^2(T)}|
    &\lesssim\left(\frac{h_i}{h_j}\right)^{\frac{1}{2}}
    \|d_i\|_{L^2(T)}\|\operatorname{dev}\tau\|_{L^2(T)}.\label{eq:transfer-trial}
\end{align}
\end{subequations}
On $T$, $I_h$ fixes $\frac1d(\operatorname{tr}\tau)\mathsf I$ and all constant matrices.
Subtracting the mean of $\operatorname{dev}\tau$ on each fine simplex and using~\eqref{eq:facet-map-bounds}, we obtain
\begin{equation*}
    \|I_h\tau-\tau\|_{L^2(T)}
    \lesssim h\|\nabla\operatorname{dev}\tau\|_{L^2(T)}
    \lesssim\frac{h}{h_j}\|\operatorname{dev}\tau\|_{L^2(T)},
\end{equation*}
which proves~\eqref{eq:transfer-test}.

For~\eqref{eq:transfer-trial}, set $e=I_hI_i d_i-d_i$ and let $\chi$ be the elementwise mean of $\operatorname{dev}\tau$ on the simplices of $\mathcal T_i$ in $T$.
By~\eqref{eq:facet-map-bounds}, $\operatorname{div}e=0$.
Since $I_h$ preserves the traction of $I_i d_i$ on each facet $F$ of $\mathcal T_i$, $e \mathsf n_F$ is affine with zero mean on $F$.
Integrating by parts against $\chi\mathsf x$ on each simplex gives
\begin{equation*}
    (e,\chi)_{L^2(T)}
    =\sum_{F\subset\overline T}\int_F(e \mathsf n_F)\cdot[\chi]_F(\mathsf x-\mathsf c_F)\,ds,
\end{equation*}
where the sum runs over the facets of $\mathcal T_i$ in $\overline T$, and $[\chi]_F$ is the jump across $F$ after extending $\chi$ by zero outside $T$.
The inverse trace estimate for $I_i d_i-d_i$ and the approximation and trace estimates for $\chi$~\cite{BS:2008} yield
\begin{equation*}
\begin{aligned}
    \sum_F h_i\|e \mathsf n_F\|_{L^2(F)}^2&\lesssim\|d_i\|_{L^2(T)}^2,\\
    \|\operatorname{dev}\tau-\chi\|_{L^2(T)}^2+\sum_F h_i\|[\chi]_F\|_{L^2(F)}^2
    &\lesssim h_i^2\|\nabla\operatorname{dev}\tau\|_{L^2(T)}^2+h_i\|\operatorname{dev}\tau\|_{L^2(\partial T)}^2\\
    &\lesssim\frac{h_i}{h_j}\|\operatorname{dev}\tau\|_{L^2(T)}^2.
\end{aligned}
\end{equation*}
Splitting $\operatorname{dev}\tau=(\operatorname{dev}\tau-\chi)+\chi$ and applying the Cauchy--Schwarz inequality to the volume and facet integrals prove~\eqref{eq:transfer-trial}.

Following~\cite{LWC:2009}, in \cref{Lem:Interactions} we estimate interactions between levels.

\begin{lemma}
\label{Lem:Interactions}
Let $1\le j<i\le J$.
For the level and patch spaces~\eqref{eq:multilevel-stress-spaces} and~\eqref{eq:multilevel-patch-spaces}, the following estimates hold.
\begin{enumerate}[(a),beginpenalty=10000]
\item If $d_i\in\widetilde\Sigma_i$ is $L^2(\Omega)$-orthogonal to the trace-free tensors in $(S_{i-1}^1)^{d\times d}$, then
\begin{equation*}
    \sum_{k=1}^{n_j}\|\operatorname{dev}P_{1,j,k}P_*I_hI_id_i\|_{L^2(\Omega)}^2
    \lesssim\frac{h_i}{h_j}\|d_i\|_{L^2(\Omega)}^2.
\end{equation*}
\item For $d_i\in\widetilde\Sigma_i$, we have
\begin{equation*}
    \sum_{k=1}^{n_j}\|\operatorname{div}P_{2,j,k}P_*I_hI_id_i\|_{L^2(\Omega)}^2
    \lesssim\frac{h_i}{h_j}h_i^{-2}\|d_i\|_{L^2(\Omega)}^2.
\end{equation*}
\item For $z_i\in\widehat U_i^{\mathrm{BDM}}$, we have
\begin{equation*}
    \sum_{k=1}^{n_j}\|\operatorname{dev}P_{1,j,k}P_*I_hI_i\operatorname{curl}z_i\|_{L^2(\Omega)}^2
    \lesssim\frac{h_i}{h_j}h_i^{-2}\|z_i\|_{L^2(\Omega)}^2.
\end{equation*}
\end{enumerate}
Here $\widetilde\Sigma_i$ and $I_i$ are defined in~\eqref{eq:comparison-spaces} and~\eqref{eq:facet-map}, respectively.
The spaces $S_{i-1}^1$ and $\widehat U_i^{\mathrm{BDM}}$ are defined in~\eqref{eq:scalar-vector-spaces} and~\eqref{eq:curl-predecessor-spaces} on $\mathcal T_{i-1}$ and $\mathcal T_i$, respectively, and the mesh sizes satisfy~\eqref{eq:mesh-sizes}.
The operators $P_{1,j,k}$ and $P_{2,j,k}$ are the seminorm projections onto $\Sigma_{j,k}$ associated with the deviatoric and divergence forms, respectively.
\end{lemma}

\begin{proof}
Let $\Omega_{j,k}^+$ be the interior of the union of the simplices of $\mathcal T_j$ sharing a vertex with a simplex in $\overline\Omega_{j,k}$.
These enlarged patches have uniformly bounded overlap.
Fix $\tau\in\widehat\Sigma_{j,k}$, so that $P_*I_h\tau$ is a test function in $\Sigma_{j,k}$.
For parts (a) and (c), we may assume that $\frac{h}{h_j}$ is sufficiently small.
Otherwise $\frac{h_i}{h_j}\gtrsim1$, and both bounds follow from~\eqref{eq:facet-map-bounds}, bounded overlap, and the inverse estimate for $\operatorname{curl}z_i$ in part (c).
By~\eqref{eq:transfer-test}, we have $\|\operatorname{dev}\tau\|_{L^2(\Omega)}\lesssim\|\operatorname{dev}I_h\tau\|_{L^2(\Omega)}$.
Adding and subtracting $(I_hI_i d_i,\operatorname{dev}\tau)_{L^2(\Omega)}$ and using~\eqref{eq:transfer-test}, \eqref{eq:transfer-trial}, and $h\le h_i$, we obtain
\begin{equation}
\label{eq:transfer-pairing}
\begin{aligned}
    &|(I_hI_i d_i,\operatorname{dev}I_h\tau)_{L^2(\Omega)}
       -(d_i,\operatorname{dev}\tau)_{L^2(\Omega)}|\\
    &\quad\lesssim\left(\frac{h_i}{h_j}\right)^{\frac{1}{2}}
       \|d_i\|_{L^2(\Omega_{j,k})}\|\operatorname{dev}I_h\tau\|_{L^2(\Omega)}.
\end{aligned}
\end{equation}
For the first two families in~\eqref{eq:stress-hierarchies}, the left-hand side of~\eqref{eq:transfer-pairing} vanishes.

Both $\operatorname{dev}\tau$ and $\operatorname{div}\tau$ are supported in $\overline\Omega_{j,k}$.
Interpolating $\operatorname{dev}\tau$ by elementwise linears on $\mathcal T_{i-1}$ and averaging the vertex values gives a trace-free tensor $\chi\in(S_{i-1}^1)^{d\times d}$ with $\operatorname{supp}(\operatorname{dev}\tau-\chi)\subset\overline\Omega_{j,k}^+$.
The interpolation and inverse estimates~\cite{BS:2008} and the averaging estimate~\cite[Lemma~4.3]{EG:2017} give
\begin{equation}
\label{eq:trace-free-coarse-approximation}
\begin{aligned}
    \|\operatorname{dev}\tau-\chi\|_{L^2(\Omega)}^2
    &\lesssim h_{i-1}^2\sum_{T\in\mathcal T_j}
       \|\nabla\operatorname{dev}\tau\|_{L^2(T)}^2
       +h_{i-1}\sum_F
       \|[\operatorname{dev}\tau]_F\|_{L^2(F)}^2\\
    &\lesssim\left[\left(\frac{h_{i-1}}{h_j}\right)^2
       +\frac{h_{i-1}}{h_j}\right]\|\operatorname{dev}\tau\|_{L^2(\Omega)}^2
    \lesssim\frac{h_i}{h_j}\|\operatorname{dev}\tau\|_{L^2(\Omega)}^2,
\end{aligned}
\end{equation}
where the facet sum runs over the interior facets of $\mathcal T_j$ and $[\cdot]_F$ denotes the jump.
Here the elementwise interpolant has jumps only across these facets, and its restriction to each facet is $L^2(F)$-stable on polynomials of degree at most two.
Orthogonality and~\eqref{eq:trace-free-coarse-approximation} yield
\begin{equation*}
    |(\operatorname{dev}d_i,\operatorname{dev}\tau)_{L^2(\Omega)}|
    =|(d_i,\operatorname{dev}\tau-\chi)_{L^2(\Omega)}|
    \lesssim\left(\frac{h_i}{h_j}\right)^{\frac{1}{2}}\|d_i\|_{L^2(\Omega_{j,k}^+)}\|\operatorname{dev}\tau\|_{L^2(\Omega)}.
\end{equation*}
By~\eqref{eq:transfer-pairing}, the same bound holds for $(I_hI_i d_i,\operatorname{dev}I_h\tau)_{L^2(\Omega)}$ with $\|\operatorname{dev}I_h\tau\|_{L^2(\Omega)}$ on the right.
Taking the supremum over tests of unit deviatoric seminorm, squaring, and summing over $k$ prove part (a) by bounded overlap.

For part (b), both divergences are unchanged by~\eqref{eq:facet-map-bounds}.
Let $\mathsf n_T$ be the outward unit normal to $T$.
For each $T\in\mathcal T_j$, integration by parts on its fine simplices gives
\begin{equation}
\label{eq:interaction-divergence-parts}
    (\operatorname{div}d_i,\operatorname{div}\tau)_{L^2(T)}
    =\int_{\partial T}(d_i \mathsf n_T)\cdot\operatorname{div}\tau\,ds
       -(d_i,\nabla\operatorname{div}\tau)_{L^2(T)}.
\end{equation}
The fine-grid inverse trace estimate and the coarse-grid inverse estimates~\cite{BS:2008} give
\begin{equation}
\label{eq:interaction-trace-estimates}
    \|d_i\|_{L^2(\partial T)}^2\lesssim h_i^{-1}\|d_i\|_{L^2(T)}^2,\quad
    h_j^2\|\nabla\operatorname{div}\tau\|_{L^2(T)}^2+h_j\|\operatorname{div}\tau\|_{L^2(\partial T)}^2\lesssim\|\operatorname{div}\tau\|_{L^2(T)}^2.
\end{equation}
Summing~\eqref{eq:interaction-divergence-parts} over $T\in\mathcal T_j$ and applying~\eqref{eq:interaction-trace-estimates} gives
\begin{equation*}
\begin{aligned}
    |(\operatorname{div}d_i,\operatorname{div}\tau)_{L^2(\Omega)}|
    &\lesssim\bigl(h_j^{-1}+h_i^{-\frac{1}{2}}h_j^{-\frac{1}{2}}\bigr)
       \|d_i\|_{L^2(\Omega_{j,k})}\|\operatorname{div}\tau\|_{L^2(\Omega)}\\
    &\lesssim\left(\frac{h_i}{h_j}\right)^{\frac{1}{2}}h_i^{-1}
       \|d_i\|_{L^2(\Omega_{j,k}^+)}\|\operatorname{div}\tau\|_{L^2(\Omega)}.
\end{aligned}
\end{equation*}
Here we used the Cauchy--Schwarz inequality and $h_i\lesssim h_j$, as in the strengthened Cauchy--Schwarz argument of~\cite[Lemma~6]{LWC:2009}.
Taking the supremum over $\tau$ with unit divergence seminorm, squaring, and summing over $k$ with bounded overlap proves part (b).
Part (c) follows by the same elementwise integration by parts and inverse trace estimates as in part (b), using the continuity of $z_i$ for $d=2$ and its tangential continuity for $d=3$.
In~\eqref{eq:transfer-pairing}, we take $d_i=\operatorname{curl}z_i$ and use $\|\operatorname{curl}z_i\|_{L^2(\Omega_{j,k})}\lesssim h_i^{-1}\|z_i\|_{L^2(\Omega_{j,k})}$ by the inverse estimate.
\end{proof}

We next combine these estimates with the basis decompositions on each level, using the summation argument in~\cite[Lemmas~6.3--6.4]{JPX:2025}.

\begin{lemma}
\label{Lem:DetailTails}
For the level and patch spaces~\eqref{eq:multilevel-stress-spaces} and~\eqref{eq:multilevel-patch-spaces}, the following estimates hold.
\begin{enumerate}[(a),beginpenalty=10000]
\item Let $d_j\in\widetilde\Sigma_j$, $1\le j\le J$, and assume that $d_j$ is $L^2(\Omega)$-orthogonal to the trace-free tensors in $(S_{j-1}^1)^{d\times d}$ for $2\le j\le J$.
There exist $d_{j,k}\in\Sigma_{j,k}$ with $P_*I_hI_jd_j=\sum_{k=1}^{n_j}d_{j,k}$ satisfying
\begin{equation*}
    \mathcal E_1(\{d_{j,k}\})\lesssim\sum_{j=1}^J\|d_j\|_{L^2(\Omega)}^2,\quad
    \mathcal E_2(\{d_{j,k}\})\lesssim\sum_{j=1}^Jh_j^{-2}\|d_j\|_{L^2(\Omega)}^2.
\end{equation*}
If $d_j=P_*(q_j\mathsf I)$ with $q_j\in S_j^1$, the components may be chosen in $\mathcal N_{1,j,k}$.
\item Let $z_j\in\widehat U_j^{\mathrm{BDM}}$, $1\le j\le J$.
There exist $z_{j,k}\in\widehat U_j^{\mathrm{BDM}}$ with $\operatorname{supp}z_{j,k}\subset\overline\Omega_{j,k}$ and $z_j=\sum_{k=1}^{n_j}z_{j,k}$ such that $\phi_{2,j,k}=P_*I_hI_j\operatorname{curl}z_{j,k}$ satisfies
\begin{equation*}
    \mathcal E_1(\{\phi_{2,j,k}\})\lesssim\sum_{j=1}^Jh_j^{-2}\|z_j\|_{L^2(\Omega)}^2.
\end{equation*}
\end{enumerate}
Here $\widetilde\Sigma_j$ and $I_j$ are defined in~\eqref{eq:comparison-spaces} and~\eqref{eq:facet-map}, respectively.
The spaces $S_j^1$ and $\widehat U_j^{\mathrm{BDM}}$ are defined in~\eqref{eq:scalar-vector-spaces} and~\eqref{eq:curl-predecessor-spaces} on $\mathcal T_j$, respectively.
The local kernels $\mathcal N_{1,j,k}$ are defined in~\eqref{eq:patch-kernels}, and $\mathcal E_1$ and $\mathcal E_2$ are defined in~\eqref{eq:stress-ordered-tails}.
The mesh sizes satisfy~\eqref{eq:mesh-sizes}.
\end{lemma}

\begin{proof}
\emph{Part (a).}
Assign each basis function of $\widetilde\Sigma_j$ to a vertex patch containing its support, including the element interior basis functions for the order-one Raviart--Thomas family (cf.~\eqref{eq:BDM-vector-decomposition}).
Reference element norm equivalence and inverse estimates~\cite{BBF:2013,BS:2008} give components $d_{j,k}=P_*I_hI_j\widehat d_{j,k}$ satisfying
\begin{equation}
\label{eq:detail-local-components}
    P_*I_hI_jd_j=\sum_{k=1}^{n_j}d_{j,k},\quad
    \sum_{k=1}^{n_j}\left(\|\widehat d_{j,k}\|_{L^2(\Omega)}^2+h_j^2\|\operatorname{div}\widehat d_{j,k}\|_{L^2(\Omega)}^2\right)\lesssim\|d_j\|_{L^2(\Omega)}^2.
\end{equation}
By~\eqref{eq:facet-map-bounds},~\eqref{eq:detail-local-components}, and bounded overlap, the same-level tails satisfy
\begin{equation}
\label{eq:detail-same-level-bounds}
\begin{aligned}
    \sum_{k=1}^{n_j}\left\|\operatorname{dev}P_{1,j,k}\sum_{\ell=k}^{n_j}d_{j,\ell}\right\|_{L^2(\Omega)}^2
    &\lesssim\|d_j\|_{L^2(\Omega)}^2,\\
    \sum_{k=1}^{n_j}\left\|\operatorname{div}P_{2,j,k}\sum_{\ell=k}^{n_j}d_{j,\ell}\right\|_{L^2(\Omega)}^2
    &\lesssim h_j^{-2}\|d_j\|_{L^2(\Omega)}^2.
\end{aligned}
\end{equation}
Combining~\eqref{eq:detail-same-level-bounds} and \cref{Lem:Interactions} gives
\begin{equation}
\label{eq:detail-level-tail-bounds}
\begin{aligned}
    \left(\sum_{k=1}^{n_j}\|\operatorname{dev}P_{1,j,k}d_{j,k}^{\succeq}\|_{L^2(\Omega)}^2\right)^{\frac{1}{2}}
    &\lesssim\sum_{i=j}^J2^{-\frac{i-j}{2}}\|d_i\|_{L^2(\Omega)},\\
    \left(\sum_{k=1}^{n_j}\|\operatorname{div}P_{2,j,k}d_{j,k}^{\succeq}\|_{L^2(\Omega)}^2\right)^{\frac{1}{2}}
    &\lesssim\sum_{i=j}^J2^{-\frac{i-j}{2}}h_i^{-1}\|d_i\|_{L^2(\Omega)}.
\end{aligned}
\end{equation}
Applying the weighted Cauchy--Schwarz argument in~\cite[Lemma~6.9]{JPX:2025} to~\eqref{eq:detail-level-tail-bounds} proves the two bounds.
For $d_j=P_*(q_j\mathsf I)$, choose $q_j$ with zero mean.
The nodal decomposition~\eqref{eq:deviatoric-nodal-decomposition} on level $j$ then gives components in $\mathcal N_{1,j,k}$ with the same local estimates.

\emph{Part (b).}
Use the basis assignment in~\eqref{eq:BDM-vector-decomposition} on level $j$ and the local estimates for the curl basis functions~\cite{AFW:2006,BBF:2013}.
The argument of part (a) then applies with curl replacing divergence in~\eqref{eq:detail-local-components} and with \cref{Lem:Interactions}(c).
\end{proof}

We now prove the multilevel decomposition estimates in \cref{Lem:OrderedTails}.
We treat the two kernels first, since the interpolation error in parts (a) and (b) belongs to the divergence kernel.

\begin{proof}[Proof of \cref{Lem:OrderedTails}]
\emph{Part (c).}
Subtract the mean of $q$ and apply \cref{Lem:DetailTails} to $d_j=P_*((Q_j-Q_{j-1})q\mathsf I)$, using the projections in \cref{Lem:MultilevelNorm}.
By \cref{Lem:MultilevelNorm} and~\eqref{eq:trace-divergence-control}, the resulting components satisfy
\begin{equation*}
    \mathcal E_2(\{\phi_{1,j,k}\})\lesssim\sum_{j=1}^Jh_j^{-2}\|(Q_j-Q_{j-1})q\|_{L^2(\Omega)}^2
    \lesssim\|\nabla q\|_{L^2(\Omega)}^2=\|\operatorname{div}\phi_1\|_{L^2(\Omega)}^2.
\end{equation*}

\emph{Part (d).}
The regularized Poincar\'e operator on the convex domain $\Omega$~\cite[Proposition~4.1]{CM:2010} gives $z\in H^1(\Omega;\mathbb R^2)$ for $d=2$ or $z\in H^1(\Omega;\mathbb R^{3\times3})$ for $d=3$ satisfying
\begin{equation}
\label{eq:ordered-regular-curl-lifting}
    \operatorname{curl}z=\phi_2,\quad
    \|z\|_{H^1(\Omega)}\lesssim\|\phi_2\|_{L^2(\Omega)}\lesssim\|\operatorname{dev}\phi_2\|_{L^2(\Omega)},
\end{equation}
where the last inequality follows from~\eqref{eq:dev-div-global}.
Let $\Pi_h^{\mathrm{curl}}$ and $\Pi_h^{\mathrm{div}}$ be the $L^2(\Omega)$-bounded commuting projections onto $\widehat U_J^{\mathrm{BDM}}$ and $\widehat\Sigma_h^{\mathrm{BDM}}$, respectively; see~\cite[Theorem~5.6]{AFW:2006} and~\cite{CW:2008}.
By \cref{Prop:BDMKernels,Prop:EnrichedRTKernels,Prop:FacetKernels}, $\phi_2\in\widehat\Sigma_h^{\mathrm{BDM}}$ for all three families, so
\begin{equation}
\label{eq:ordered-commuting-curl}
    \operatorname{curl}\Pi_h^{\mathrm{curl}}z=\Pi_h^{\mathrm{div}}\phi_2=\phi_2.
\end{equation}
Let $Q_j$ be the componentwise $L^2(\Omega)$-projection onto continuous piecewise linears on $\mathcal T_j$, with $Q_0=0$, and set
\begin{equation*}
    z_j=(Q_j-Q_{j-1})z,\quad 1\le j<J,\quad
    z_J=(Q_J-Q_{J-1})z+\Pi_h^{\mathrm{curl}}(z-Q_Jz).
\end{equation*}
Then $z_j\in\widehat U_j^{\mathrm{BDM}}$ and $\sum_{j=1}^Jz_j=\Pi_h^{\mathrm{curl}}z$.
The $H^1(\Omega)$-stability and approximation property of $Q_J$~\cite{BX:1991,CT:1987}, together with \cref{Lem:MultilevelNorm} and $Q_jQ_J=Q_j$, give
\begin{equation}
\label{eq:ordered-curl-level-bound}
    \sum_{j=1}^Jh_j^{-2}\|z_j\|_{L^2(\Omega)}^2
    \lesssim\|Q_Jz\|_{H^1(\Omega)}^2+h^{-2}\|z-Q_Jz\|_{L^2(\Omega)}^2
    \lesssim\|z\|_{H^1(\Omega)}^2.
\end{equation}
For $j<J$, $\operatorname{curl}z_j$ is piecewise constant, so $I_j\operatorname{curl}z_j=\operatorname{curl}z_j$.
Since $I_h$ is a projection and $I_h\phi_2=\phi_2$, we obtain from~\eqref{eq:ordered-commuting-curl} that
\begin{equation*}
    \sum_{j=1}^JP_*I_hI_j\operatorname{curl}z_j
    =P_*I_h\operatorname{curl}\Pi_h^{\mathrm{curl}}z=\phi_2.
\end{equation*}

Applying \cref{Lem:DetailTails}(b) and using~\eqref{eq:ordered-regular-curl-lifting} and~\eqref{eq:ordered-curl-level-bound}, we obtain the required decomposition and estimate for $\phi_2$.

\emph{Parts (a) and (b).}
Take $X_j=P_*\widetilde\Sigma_j$ or $X_j=P_*(S_j^1)^{d\times d}$, respectively.
Let $Q_j\colon X_J\to X_j$ be the $L^2(\Omega)$-orthogonal projection, set $Q_0=0$, and write $d_j=(Q_j-Q_{j-1})\rho$, with $\rho=\tau$ or $\rho=\chi$.
These functions satisfy the orthogonality condition in \cref{Lem:DetailTails} and
\begin{equation*}
    \rho=\sum_{j=1}^Jd_j,\quad\sum_{j=1}^J\|d_j\|_{L^2(\Omega)}^2=\|\rho\|_{L^2(\Omega)}^2.
\end{equation*}
Since $h_j\gtrsim h$ and by \cref{Lem:MultilevelNorm}, respectively, we obtain
\begin{equation*}
\begin{aligned}
    \sum_{j=1}^Jh_j^{-2}\|(Q_j-Q_{j-1})\tau\|_{L^2(\Omega)}^2
    &\lesssim h^{-2}\|\tau\|_{L^2(\Omega)}^2,\\
    \sum_{j=1}^Jh_j^{-2}\|(Q_j-Q_{j-1})\chi\|_{L^2(\Omega)}^2
    &\lesssim\|\chi\|_{H^1(\Omega)}^2.
\end{aligned}
\end{equation*}
By \cref{Lem:DetailTails}(a), the components $d_{j,k}$ satisfy the required estimates, but their sum need not equal $P_*I_h\rho$ for the facet enrichment.
The difference is divergence-free by~\eqref{eq:facet-map-bounds}:
\begin{equation*}
    \phi_2=P_*I_h\rho-\sum_{j=1}^J\sum_{k=1}^{n_j}d_{j,k}
    =P_*I_h\sum_{j=1}^J(d_j-I_jd_j)
    \in\mathcal N(\operatorname{div}).
\end{equation*}
Applying~\eqref{eq:local-energy-tail-bound} on the quotient by $\mathcal N(\operatorname{dev})$ and using \cref{Lem:DetailTails}(a), we obtain
\begin{equation*}
    \|\operatorname{dev}\phi_2\|_{L^2(\Omega)}
    \lesssim\|\rho\|_{L^2(\Omega)}+\mathcal E_1(\{d_{j,k}\})^{\frac{1}{2}}
    \lesssim\|\rho\|_{L^2(\Omega)}.
\end{equation*}
Adding the components of $\phi_2$ from part (d) to $d_{j,k}$ leaves $\mathcal E_2$ unchanged and proves both estimates.
\end{proof}

We next prove the trace averaging decomposition in \cref{Lem:TraceAveraging}.

\begin{proof}[Proof of \cref{Lem:TraceAveraging}]
Write $q=\frac1d\operatorname{tr}\tau$ and let $q_1|_T$ be the $L^2(T)$-projection of $q$ onto $\mathbb P_1(T)$ for each $T\in\mathcal T_h$.
Normal continuity and the local deviatoric kernels in \cref{Prop:BDMKernels,Prop:EnrichedRTKernels,Prop:FacetKernels} give
\begin{equation}
\label{eq:trace-averaging-jump-relation}
    [q]_F\mathsf n_F=-[\operatorname{dev}\tau]_F\mathsf n_F,\quad
    \|q-q_1\|_{L^2(T)}\lesssim\|\operatorname{dev}\tau\|_{L^2(T)},
\end{equation}
for each interior facet $F$ and each simplex $T$.
For the second estimate, $q_1=q$ for the Brezzi--Douglas--Marini family~\eqref{eq:local-BDM-space} and its subspace~\eqref{eq:facet-enriched-spaces}; for the order-one Raviart--Thomas family~\eqref{eq:RT-enriched-spaces}, the map $\tau\mapsto q-q_1$ vanishes on the local kernel $\mathbb P_1(T)\mathsf I$, so reference element norm equivalence applies.
Let $O_hq_1\in S_J^1$ be the vertex average of $q_1$ and set $q_h=O_hq_1-\frac1{|\Omega|}\int_\Omega O_hq_1\,dx$ and $e_h=\tau-q_h\mathsf I$.
Since $q$ has zero mean, the averaging estimate~\cite[Lemma~4.3]{EG:2017}, the inverse trace estimate~\cite{BS:2008}, and~\eqref{eq:trace-averaging-jump-relation} give
\begin{equation}
\label{eq:trace-averaging-scalar-error}
\begin{aligned}
    \|q-q_h\|_{L^2(\Omega)}^2
    &\lesssim\|q-q_1\|_{L^2(\Omega)}^2+\sum_Fh\|[q_1]_F\|_{L^2(F)}^2\\
    &\lesssim\|q-q_1\|_{L^2(\Omega)}^2+\sum_Fh\|[q]_F\|_{L^2(F)}^2\\
    &\lesssim\|\operatorname{dev}\tau\|_{L^2(\Omega)}^2,
\end{aligned}
\end{equation}
where the sum runs over the interior facets.
Since $e_h=\operatorname{dev}\tau+(q-q_h)\mathsf I$, \eqref{eq:trace-averaging-scalar-error} gives
\begin{equation*}
    \|e_h\|_{L^2(\Omega)}^2=\|\operatorname{dev}\tau\|_{L^2(\Omega)}^2+d\|q-q_h\|_{L^2(\Omega)}^2
    \lesssim\|\operatorname{dev}\tau\|_{L^2(\Omega)}^2.
\end{equation*}
The inverse estimate then yields
\begin{equation*}
    |q_h|_{H^1(\Omega)}\le\|\operatorname{div}\tau\|_{L^2(\Omega)}+\|\operatorname{div}e_h\|_{L^2(\Omega)}
    \lesssim\|\operatorname{div}\tau\|_{L^2(\Omega)}+h^{-1}\|\operatorname{dev}\tau\|_{L^2(\Omega)}.
\end{equation*}
This completes the proof.
\end{proof}

Finally, we prove the Stokes decomposition in \cref{Lem:StokesSplit}.

\begin{proof}[Proof of \cref{Lem:StokesSplit}]
Let $(\hat u,\hat p)$ solve the Dirichlet Stokes problem
\begin{equation*}
\begin{alignedat}{2}
    -\Delta \hat u+\nabla \hat p&=\operatorname{div}\tau &&\quad\text{in }\Omega\\
    \operatorname{div}\hat u&=0 &&\quad\text{in }\Omega\\
    \hat u&=0 &&\quad\text{on }\partial\Omega.
\end{alignedat}
\end{equation*}
The pressure is normalized by $\int_\Omega\hat p\,dx=0$.
Taking the $L^2(\Omega)$-inner product of the first equation with $\hat u$ and integrating by parts, we obtain
\begin{equation*}
    \|\nabla\hat u\|_{L^2(\Omega)}^2=-(\tau,\nabla\hat u)_{L^2(\Omega)}=-(\operatorname{dev}\tau,\nabla\hat u)_{L^2(\Omega)}\le\|\operatorname{dev}\tau\|_{L^2(\Omega)}\|\nabla\hat u\|_{L^2(\Omega)}.
\end{equation*}
Together with Stokes regularity on convex polygons~\cite{KO:1976} and polyhedra~\cite[Theorem~9.20]{Dauge:1989}, this yields
\begin{equation}
\label{eq:Stokes-split-continuous-bounds}
    \|\nabla \hat u\|_{L^2(\Omega)}\le\|\operatorname{dev}\tau\|_{L^2(\Omega)},\quad
    \|\hat u\|_{H^2(\Omega)}+\|\hat p\|_{H^1(\Omega)}\lesssim\|\operatorname{div}\tau\|_{L^2(\Omega)}.
\end{equation}
The field $\xi=\tau+\nabla \hat u-\hat p\mathsf I$ satisfies $\operatorname{div}\xi=0$ and $\int_\Omega\operatorname{tr}\xi\,dx=0$, so~\eqref{eq:dev-div-global} and~\eqref{eq:Stokes-split-continuous-bounds} imply
\begin{equation}
\label{eq:Stokes-split-divergence-free-bound}
    \|\xi\|_{L^2(\Omega)}\lesssim\|\operatorname{dev}\xi\|_{L^2(\Omega)}\lesssim\|\operatorname{dev}\tau\|_{L^2(\Omega)}.
\end{equation}

Let $\Pi_h^{\mathrm{div}}$ be an $L^2(\Omega)$-bounded commuting projection onto $\widetilde\Sigma_J$ in~\eqref{eq:comparison-spaces} as in~\cite[Theorem~5.6]{AFW:2006} and~\cite{CW:2008}, and let $Q_J$ be the componentwise $L^2(\Omega)$-projection onto continuous piecewise linears.
Define
\begin{equation*}
\begin{gathered}
    \phi_{2,h}=P_*I_h\Pi_h^{\mathrm{div}}\xi,\quad \chi_h=-Q_J\nabla \hat u,\quad q_h=Q_J\hat p,\\
    e_h=P_*I_h\Pi_h^{\mathrm{div}}\bigl(-\nabla \hat u-\chi_h+(\hat p-q_h)\mathsf I\bigr).
\end{gathered}
\end{equation*}
Commutativity gives $\phi_{2,h}\in\mathcal N(\operatorname{div})$; moreover, $\chi_h$ is trace-free and $q_h$ has zero mean.
Since $\Pi_h^{\mathrm{div}}$ reproduces $\tau$, $\chi_h$, and $q_h\mathsf I$ and $I_h$ fixes $\tau$ and $q_h\mathsf I$, we have
\begin{equation*}
    \phi_{2,h}+P_*I_h\chi_h+q_h\mathsf I+e_h
    =P_*I_h\Pi_h^{\mathrm{div}}(\xi-\nabla\hat u+\hat p\mathsf I)
    =P_*I_h\Pi_h^{\mathrm{div}}\tau=\tau.
\end{equation*}
By~\eqref{eq:facet-map-bounds},~\eqref{eq:Stokes-split-continuous-bounds}, \eqref{eq:Stokes-split-divergence-free-bound}, and the $L^2(\Omega)$-bounds for the two projections, we obtain
\begin{equation*}
    \|\operatorname{dev}\phi_{2,h}\|_{L^2(\Omega)}+\|\chi_h\|_{L^2(\Omega)}\lesssim\|\operatorname{dev}\tau\|_{L^2(\Omega)}.
\end{equation*}
The $H^1(\Omega)$-stability and approximation property of $Q_J$~\cite{BX:1991,CT:1987}, followed by~\eqref{eq:facet-map-bounds} and~\eqref{eq:Stokes-split-continuous-bounds}, give the other estimate:
\begin{equation*}
    \|\chi_h\|_{H^1(\Omega)}+|q_h|_{H^1(\Omega)}+h^{-1}\|e_h\|_{L^2(\Omega)}
    \lesssim\|\hat u\|_{H^2(\Omega)}+\|\hat p\|_{H^1(\Omega)}\lesssim\|\operatorname{div}\tau\|_{L^2(\Omega)}.
\end{equation*}
This completes the proof.
\end{proof}

\section{Multigrid for the PEERS discretization}
\label[appendix]{App:PatchObstruction}
In this appendix, we provide details of the multigrid method for PEERS elements discussed in \cref{Rem:PEERSMultigrid}.
On the domain and hierarchy of \cref{Sec:RT}, let $\widehat\Sigma_j$ be the unnormalized PEERS space in~\eqref{eq:PEERS-spaces} on $\mathcal T_j$, and let $\widehat\Sigma_{j,k}$ be defined by the support condition in~\eqref{eq:multilevel-patch-spaces}.
Since the PEERS spaces are not nested, an intergrid transfer is needed to define the coarse corrections on the finest level.
For $1\le j<J$, we define the intergrid transfer $\mathcal I_j^{j+1}\colon\widehat\Sigma_j\to\widehat\Sigma_{j+1}$ by
\begin{equation}
\label{eq:PEERS-transfer-dofs}
    \int_F(\mathcal I_j^{j+1}\tau)\mathsf n_F\,ds=\int_F\tau \mathsf n_F\,ds,
    \quad (\mathcal I_j^{j+1}\tau,\eta)_{L^2(T)}=(\tau,\eta)_{L^2(T)},
\end{equation}
for every $T\in\mathcal T_{j+1}$, every facet $F$ of $T$, and every $\eta\in\operatorname{curl}\mathcal B_{j+1}$ supported in $\overline T$.
One can verify that the intergrid transfer~\eqref{eq:PEERS-transfer-dofs} is well defined and injective, reproduces $\widehat\Sigma_j^{\mathrm{RT}}$, preserves support on unions of simplices of $\mathcal T_j$ and normal traces on their facets, and satisfies
\begin{equation}
\label{eq:PEERS-transfer-properties}
    \operatorname{div}\mathcal I_j^{j+1}\tau=\operatorname{div}\tau,
    \quad P_*\mathcal I_j^{j+1}\tau=\mathcal I_j^{j+1}P_*\tau,
    \quad \tau\in\widehat\Sigma_j.
\end{equation}
We omit the proof of these properties.

We define the composite intergrid transfer $\mathcal I_j^J\colon\widehat\Sigma_j\to\widehat\Sigma_J$ by
\begin{equation}
\label{eq:PEERS-composite-transfer}
    \mathcal I_j^J=\mathcal I_{J-1}^{J}\cdots\mathcal I_j^{j+1},\quad 1\le j<J,\quad \mathcal I_J^J=I.
\end{equation}
As in~\eqref{eq:multilevel-stress-spaces} and~\eqref{eq:multilevel-patch-spaces}, we identify the level and patch spaces with their images in $\Sigma_h$:
\begin{equation}
\label{eq:nonrobust-patch-decomposition}
    \Sigma_j=P_*\mathcal I_j^J\widehat\Sigma_j,\quad
    \Sigma_{j,k}=P_*\mathcal I_j^J\widehat\Sigma_{j,k},\quad
    \Sigma_h=\Sigma_J=\sum_{j=1}^J\sum_{k=1}^{n_j}\Sigma_{j,k},
\end{equation}
where the last equality follows from the finest-level decomposition~\eqref{eq:level-patch-decomposition}.

We define the Galerkin forms associated with the intergrid transfer~\eqref{eq:PEERS-composite-transfer} by
\begin{equation}
\label{eq:nonrobust-Galerkin-form}
    a_{\gamma,j}(\sigma,\tau)
    =(A_\gamma\mathcal I_j^J\sigma,\mathcal I_j^J\tau)_{L^2(\Omega)},\quad \sigma,\tau\in P_*\widehat\Sigma_j.
\end{equation}
These forms are SPD by injectivity and~\eqref{eq:PEERS-transfer-properties}.
Using~\eqref{eq:nonrobust-Galerkin-form} with adjoint restriction and the ordering~\eqref{eq:BDM-patch-order} gives~\eqref{eq:multigrid-operator}, with $P_{j,k}$ now the $A_\gamma$-orthogonal projection onto $\Sigma_{j,k}$.

For the PEERS correction spaces~\eqref{eq:nonrobust-patch-decomposition}, one can also establish the following local deviatoric coercivity estimate, analogous to~\eqref{eq:obstruction-local-coercivity}:
\begin{equation}
\label{eq:PEERS-local-coercivity}
    \|\widehat\tau\|_{L^2(\Omega)}\lesssim\|\operatorname{dev}\widehat\tau\|_{L^2(\Omega)},\quad
    \widehat\tau\in \mathcal I_j^J\widehat\Sigma_{j,k},\quad 1\le j\le J,\quad 1\le k\le n_j.
\end{equation}

We now explain why the PEERS multigrid method has the same loss of uniform convergence as the lowest-order Raviart--Thomas method in \cref{Thm:PatchNonrobustness}.
The PEERS space~\eqref{eq:PEERS-spaces} contains the test stress~\eqref{eq:RT-explicit-mode}.
Support preservation and~\eqref{eq:PEERS-local-coercivity} give~\eqref{eq:obstruction-decomposition-lower-bound} and~\eqref{eq:obstruction-tail-lower-bound} for the correction spaces~\eqref{eq:nonrobust-patch-decomposition}.
The remaining argument in the proof of \cref{Thm:PatchNonrobustness} yields the same contraction estimate, so the contraction factor approaches one along $\gamma=h^2$ and $J\to\infty$.

\bibliographystyle{siamplain}
\bibliography{refs_singular_sum}

\end{document}